\documentclass[11pt]{article}
\usepackage{mathrsfs}
\usepackage{amsmath}
\usepackage{amsthm}
\usepackage{amssymb}
\usepackage{amsfonts}
\usepackage{color,xcolor}
\usepackage{graphicx}
\usepackage{geometry}
\usepackage{manfnt}
\usepackage[pagewise]{lineno}
\usepackage[colorlinks,linkcolor=blue,citecolor=blue,urlcolor=blue]{hyperref}
\usepackage{tikz}
\usepackage{caption}
\newtheorem{theorem}{Theorem}[section]
\newtheorem{corollary}[theorem]{Corollary}
\newtheorem{lemma}[theorem]{Lemma}
\newtheorem{proposition}[theorem]{Proposition}

\newtheorem{remark}[theorem]{Remark}
\newtheorem{example}[theorem]{Example}
\numberwithin{equation}{section}

\def\leq{\leqslant}

\begin{document}

\title{\bf An abstract Picard principle with
fractional-factorial convergence and applications
to stochastic equations}
\author{Jinlong Wei$^a$, Junhao Hu$^b$, Guangying Lv$^c$ and Chenggui Yuan$^d$\thanks{Corresponding author: {\small \tt C.Yuan@swansea.ac.uk} }
\\ {\small \it $^a$School of Statistics and Mathematics, Zhongnan University of Economics}\\
{\small \it  and Law, Wuhan 430073, China}  
\\ {\small \it $^b$School of Mathematics and Statistics, South-Central Minzu University} \\ {\small \it Wuhan 430074, China} 
\\ {\small \it $^c$College of Mathematics and Statistics,
Nanjing University of Information}
\\ {\small \it  Science and Technology, Nanjing 210044, China}
\\ {\small \it $^d$Department of Mathematics, Swansea University, Bay Campus} \\ {\small \it Swansea SA1 8EN, United Kingdom} }

\date{}
\maketitle
\noindent{\hrulefill}
\vskip0mm
\noindent{\bf Abstract}
We establish an abstract Picard principle for nonlinear
maps on nonempty closed invariant subsets of Banach
spaces of continuous processes. Local linear estimates
on time partitions yield bounds of the form
$\Lambda^n/(n!)^\theta$ for the Lipschitz constant of
the $n$th iterate, where $\theta>0$ is determined by
the local estimates and $\Lambda>0$ is independent
of $n$. These bounds yield a unique fixed point and
quantitative Picard convergence from every initial
approximation in the invariant class. We also develop
a version for maps with memory. Using Brownian averaging
and stochastic sewing, we apply these principles to
stochastic differential equations with additive Brownian
noise and fractional stochastic Volterra equations,
with possibly unbounded drifts that are H\"older
continuous in space and integrable in time.
In both settings, direct Picard iteration provides
a constructive proof of strong well-posedness,
quantitative error bounds, and almost sure uniform
convergence in time. For the Volterra equation,
we establish the sharpness of the well-posedness
threshold within the parameter range $\mu+\alpha>1$,
up to the critical case, by constructing counterexamples
in which Picard iterations from different initial
approximations converge to distinct strong solutions
with the same initial value and the same driving
Brownian motion.

\vskip0mm
\noindent{\hrulefill}

\section{Introduction}\label{sec1}\setcounter{equation}{0}
Consider the following elementary ordinary differential equation (ODE)
\begin{equation}\label{1.1}
x_t=\int_0^t \sqrt{(x_s)_+}ds,\qquad x_0=0,
\end{equation}
where $(z)_+=\max\{z,0\}$. Its drift is $1/2$-H\"older continuous,
but not Lipschitz continuous at the origin. For every waiting time
$a\ge0$,
\[
x^{[a]}_t=
\begin{cases}
\ \ 0, & 0\le t\le a,\\[1mm]
\frac{(t-a)^2}{4}, & t>a,
\end{cases}
\]
solves \eqref{1.1}. Thus the same initial condition admits
infinitely many solutions, as illustrated in
Figure~\ref{fig:ode-solutions}.

\begin{figure}[htbp]
\centering
\begin{tikzpicture}[
    x=2.15cm,
    y=3.05cm,
    >=stealth,
    every node/.style={font=\scriptsize}
]
  \draw[->]
    (0,0) -- (2.25,0)
    node[right] {$t$};
  \draw[->]
    (0,0) -- (0,1.10)
    node[above] {$x_t$};

  \draw[
      very thick,
      blue,
      domain=0:2,
      samples=100
  ]
    plot (\x,{(\x)^2/4});

  \draw[
      thick,
      teal!75!black,
      domain=0.55:2,
      samples=90
  ]
    plot (\x,{(\x-0.55)^2/4});

  \draw[
      thick,
      orange!90!black,
      domain=1.1:2,
      samples=75
  ]
    plot (\x,{(\x-1.1)^2/4});

  \node[blue,right]
    at (2.03,1) {$a=0$};
  \node[teal!75!black,right]
    at (2.03,0.525625) {$a=0.55$};
  \node[orange!90!black,right]
    at (2.03,0.2025) {$a=1.1$};

  \node[below=3pt]
    at (0.95,0) {$x\equiv0$};
  \node[below left]
    at (0,0) {$0$};
  \draw (2,0) -- (2,-0.02)
    node[below] {$2$};
\end{tikzpicture}

\caption{Different solutions of the H\"older-drift ODE
\eqref{1.1} with the same initial value $x_0=0$.}
\label{fig:ode-solutions}

\caption*{\footnotesize\textbf{Note.}
The nonzero solutions shown are
$x^{[a]}_t=(t-a)_+^2/4$ with $a=0,\,0.55,\,1.1$.
The parameter $a$ is the waiting time before the solution
leaves zero. The zero solution coincides with the
horizontal axis.}
\end{figure}

This nonuniqueness also appears in Picard iteration. Define
\[
(\mathcal Qf)(t)=\int_0^t\sqrt{(f(s))_+}ds,
\qquad f^{(n+1)}=\mathcal Qf^{(n)}.
\]
Starting from $f^{(0)}\equiv0$, every iterate is zero.
Starting from $f^{(0)}(t)=t^2$, we have
\[
f^{(n)}(t)=c_nt^2,\qquad c_0=1,
\qquad c_{n+1}=\frac{\sqrt{c_n}}2.
\]
Since $c_n\to1/4$, the second sequence converges uniformly
on every bounded time interval to $t^2/4$.
Although both initial approximations vanish at zero,
their Picard limits are different solutions of the same
equation; see Figure~\ref{fig:ode-picard}.

\begin{figure}[htbp]
\centering
\begin{tikzpicture}[
    x=2.8cm,
    y=1.3cm,
    >=stealth,
    every node/.style={font=\scriptsize}
]
  \begin{scope}
    \draw[->]
      (0,0) -- (1.80,0)
      node[right] {$t$};
    \draw[->]
      (0,0) -- (0,2.60)
      node[above] {$f^{(n)}(t)$};

    \draw[very thick,red!75!black]
      (0,0) -- (1.5,0);

    \node[red!75!black,above=3pt]
      at (0.75,0) {$f^{(n)}\equiv0$};

    \node[align=center]
      at (0.80,2.55) {$f^{(0)}\equiv0$};

    \node[below left]
      at (0,0) {$0$};
    \draw (1.5,0) -- (1.5,-0.035)
      node[below] {$1.5$};
  \end{scope}

  \begin{scope}[shift={(6.5cm,0)}]
    \draw[->]
      (0,0) -- (1.80,0)
      node[right] {$t$};
    \draw[->]
      (0,0) -- (0,2.60)
      node[above] {$f^{(n)}(t)$};

    \draw[
        gray!70!black,
        densely dotted,
        thick,
        domain=0:1.5,
        samples=100
    ]
      plot (\x,{(\x)^2});

    \draw[
        orange!85!black,
        thick,
        domain=0:1.5,
        samples=100
    ]
      plot (\x,{(\x)^2/2});

    \draw[
        teal!75!black,
        thick,
        domain=0:1.5,
        samples=100
    ]
      plot (\x,{(\x)^2/(2*sqrt(2))});

    \draw[
        very thick,
        blue,
        domain=0:1.5,
        samples=100
    ]
      plot (\x,{(\x)^2/4});

    \node[gray!70!black,right]
      at (1.53,2.25) {$n=0$};
    \node[orange!85!black,right]
      at (1.53,1.125) {$n=1$};
    \node[teal!75!black,right]
      at (1.53,0.795495) {$n=2$};
    \node[blue,right]
      at (1.53,0.5625) {$n\to\infty:\ t^2/4$};

    \node[align=center]
      at (0.80,2.55) {$f^{(0)}(t)=t^2$};

    \node[below left]
      at (0,0) {$0$};
    \draw (1.5,0) -- (1.5,-0.035)
      node[below] {$1.5$};
  \end{scope}
\end{tikzpicture}

\caption{Picard iteration for the H\"older-drift ODE
\eqref{1.1} from two initial approximations.}
\label{fig:ode-picard}

\caption*{\footnotesize\textbf{Note.}
Left: starting from $f^{(0)}\equiv0$, every iterate is zero.
Right: starting from $f^{(0)}(t)=t^2$, the curves show
$n=0,1,2$ and the limit $t^2/4$.
Both Picard limits satisfy the same initial condition
$x_0=0$.}
\end{figure}

\smallskip
For \eqref{1.1}, the obstruction is clear: the drift does not
distinguish between a solution that stays at zero and one that
leaves zero immediately. Accordingly, Picard iteration may converge
to different solutions depending on the initial approximation. This
picture changes when Brownian noise is added. Even for an irregular
drift, the resulting stochastic differential equation (SDE) may admit a unique strong solution. It is
therefore natural to ask whether the regularizing effect of Brownian
motion also acts on Picard iteration: \emph{do different initial
approximations converge to the same solution, and can this convergence
be quantified?}

\smallskip
We study this question in the context of the following SDE
\begin{equation}\label{1.2}
X_t=x+\int_0^t b(s,X_s)ds+B_t,\qquad t\in[0,T],
\end{equation}
where $x\in \mathbb{R}^d$, the drift $b:[0,T]\times\mathbb{R}^d\to\mathbb{R}^d$ is Borel measurable, and $B$ is a $d$-dimensional standard Brownian motion on a given filtered
probability space $(\Omega,\mathcal{F},\mathbb{P},\{\mathcal{F}_t\}_{0\le t\le T})$ satisfying the usual conditions. The restoration of
well-posedness by Brownian noise is a fundamental instance of
regularization by noise, beginning with the classical works of
Zvonkin~\cite{Zvo} and Veretennikov~\cite{Ver}. Krylov and R\"ockner~\cite{KR} established strong well-posedness for
singular time-dependent drifts satisfying a subcritical
Ladyzhenskaya--Prodi--Serrin (LPS) integrability condition. The critical LPS
regime was subsequently studied from different perspectives: Beck,
Flandoli, Gubinelli and Maurelli~\cite{BFGM} studied the case of initial data with diffuse
laws, Nam~\cite{Nam} employed a Lorentz-space refinement of the
temporal integrability condition, and R\"ockner and Zhao~\cite{RZ} obtained further
well-posedness results at the critical level. Further developments include results for singular
drifts with nondegenerate Sobolev diffusion coefficients~\cite{Zha05},
as well as results for $L_d$ drifts and related Markov processes
\cite{KM,Kry21-2,Kry21-3}. Beyond strong well-posedness, regularization by noise can also
improve the dependence of solutions on initial data and the
regularity of the associated stochastic flows; see, for instance,
\cite{Att,FF1,FGP,FGP2,GG,MNP,TDW,WHY,XX,ZY,Zha10,Zha11}.

\smallskip
While these results concern the properties of solutions,
the convergence of successive approximations represents
a related but distinct aspect of stochastic regularization.
Under classical Lipschitz assumptions, Picard iteration provides
a standard construction of strong solutions of SDEs,
dating back to It\^o~\cite{Ito46}. Its convergence under weaker regularity
assumptions was investigated by Yamada~\cite{Yamada81} and
Taniguchi~\cite{Taniguchi92}. Bahlali, Mezerdi and
Ouknine~\cite{BMO98} further studied the relationship between
pathwise uniqueness and convergence of successive approximations,
establishing convergence criteria under suitable continuity
assumptions. More recently, Wei, Hu, Lv and
Yuan~\cite[Theorem 1.5]{WHLY} proved convergence of the direct
Picard iteration for SDEs with additive Brownian noise and bounded
Lebesgue--H\"older drifts, starting from the initial approximation
$X^{(0)}_t=x+B_t$. This result shows that Picard iteration
can remain convergent beyond the Lipschitz regime.
However, it does not provide a quantitative convergence rate
or establish convergence from arbitrary admissible initial
approximations.

\smallskip
A central difficulty arises from the low spatial regularity
of the drift. For a H\"older continuous drift, a direct
estimate of the difference between two Picard images
generally yields only a H\"older-type bound, rather than
the linear estimate needed to control successive iterations. Brownian averaging provides
a way to overcome this difficulty. The underlying mechanism
is closely related to regularization through integration
along irregular paths~\cite{Cat16,CG16}.
In the present setting, this averaging effect allows us
to recover a suitable local linear estimate for the Picard map.

\smallskip
To exploit such local estimates, we establish an
abstract Picard principle for a map $\mathcal T$ on a
nonempty closed invariant subset $\mathfrak A$ of a Banach
space $\mathbb B_m$ of continuous stochastic processes.
Under the local assumptions formulated in
Section~\ref{sec2}, a linear estimate with a gain of order
$N^{-\theta}$ on partitions into $N$ time intervals yields
\begin{equation}\label{1.3}
\|\mathcal T^n\varphi-\mathcal T^n\psi\|_{\mathbb B_m}
\le
\frac{\Lambda^n}{(n!)^\theta}
\|\varphi-\psi\|_{\mathbb B_m},
\qquad \varphi,\psi\in\mathfrak A,\quad n\ge1,
\end{equation}
where $\theta>0$ is determined by the local estimates
and the constant $\Lambda>0$ is independent of $n$.
Since $\sum_{n=1}^\infty\Lambda^n/(n!)^\theta<\infty$,
these bounds imply that the Picard sequence converges
from every initial approximation in $\mathfrak A$
to a unique fixed point in $\mathfrak A$, with a
quantitative error estimate in $\mathbb B_m$.
This summability condition underlies Weissinger's
iterated contraction principle~\cite{Weissinger52}.
Our contribution is to derive these bounds from the
local estimates and identify their factorial exponent.
We also establish a version in which the local estimates
include contributions from preceding time intervals.

\smallskip
Our first application concerns \eqref{1.2} with
$b\in L^q([0,T];\mathcal C^\alpha(\mathbb R^d;\mathbb R^d))$,
where $\alpha\in(0,1)$ and
$q\in(2/(1+\alpha),\infty]$.
Here $\mathcal C^\alpha$ denotes globally H\"older
continuous functions without a boundedness requirement.
Strong well-posedness in this parameter range follows,
for bounded drifts, from the results of Galeati and
Gerencs\'er~\cite{GG} on fractional Brownian SDEs, and,
for possibly unbounded drifts, from the It\^o--Tanaka
approach of Wei, Hu and Yuan~\cite{WHY}.
Now, we construct the solution through direct Picard iteration
and obtain quantitative approximation bounds.
Writing $X=B+\varphi$, we study the reduced Picard map
$\mathcal P$ on a nonempty closed invariant subset of
$\mathbb X_m$. Brownian heat semigroup estimates and
shifted stochastic sewing provide the local linear
estimates; related sewing techniques appear in
\cite{BDG21,DGL,Le20,Le23,LL}.
The abstract principle gives \eqref{1.3} for this map
in $\mathbb X_m$ with $\theta=(1+\alpha)/2$.
It yields quantitative Picard error estimates and
almost sure uniform convergence in time to the unique
strong solution. The factorial exponent is independent
of $q$ within the stated range, although the norm and
the constant $\Lambda$ may depend on $q$.
Moreover, as $\alpha\uparrow1$, this exponent approaches the
classical factorial exponent one.

\smallskip
Beyond classical SDEs, stochastic Volterra equations
provide a natural framework for stochastic systems
with memory. Their well-posedness has been extensively
studied under various assumptions on the kernels
and coefficients; see, for instance,
\cite{ACLP21,BM80,CLP,PP90,Protter85,Wang,ZhangV}.
Of particular interest are recent developments
concerning low-regularity coefficients and
regularization by noise.
Pr\"omel and Scheffels~\cite{PS23,PS25} established
strong well-posedness results for certain
one-dimensional stochastic Volterra equations
with H\"older continuous diffusion coefficients.
Hamaguchi~\cite{Hamaguchi} established weak
well-posedness for stochastic Volterra equations
with completely monotone kernels and uniformly
continuous drifts under nondegenerate noise.
These developments provide important insights
into well-posedness beyond classical Lipschitz
assumptions and motivate the study of quantitative
approximation methods in the presence of memory.

\smallskip
As a second application, we consider the fractional
stochastic Volterra equation
\begin{equation}\label{1.4}
X_t=x+
\frac1{\Gamma(\mu)}
\int_0^t(t-s)^{\mu-1}b(s,X_s)ds+B_t,
\qquad t\in[0,T],\quad \mu\in(0,1).
\end{equation}
The fractional kernel acts on the drift, while the
noise remains additive Brownian motion.
When taking an increment between two times, the
contribution of the drift before the earlier time
does not cancel, because the kernel depends on the
observation time. The local estimates must therefore
control this history term as well as the drift
accumulated over the current interval.

\smallskip
For \eqref{1.4}, we assume that
$b\in L^q([0,T];\mathcal C^\alpha(\mathbb R^d;\mathbb R^d))$,
where $\alpha\in(0,1)$, $q\in(1,\infty]$, and
$\mu-(1-\alpha)/2-1/q>0$ and $\mu+\alpha>1$,
with $1/q=0$ when $q=\infty$.
Stochastic sewing gives a linear estimate for the
primitive drift difference. A deterministic Volterra
transfer estimate then yields the corresponding bound
for the fractional drift integral, including the
history term. Retaining the local drift control in conditional
fluctuations and following the memory-dependent Picard
argument then gives \eqref{1.3} for the reduced map
$\mathcal V$ on a nonempty closed invariant subset of
$\mathbb Y_m$, with
$\theta=\vartheta_{\mu,\alpha,q}
=\mu-(1-\alpha)/2-1/q$.
This provides a constructive proof of strong
well-posedness for \eqref{1.4}, together with quantitative
Picard error estimates and almost sure uniform
convergence in time.

\smallskip
The index $\vartheta_{\mu,\alpha,q}$ arises naturally
from Brownian scaling and approaches $\mu-1/q$,
the critical well-posedness index for the deterministic
fractional Volterra equation with spatially Lipschitz
drifts, as $\alpha\uparrow1$.
When $\vartheta_{\mu,\alpha,q}<0$,
we construct a deterministic drift in
$L^q([0,1];\mathcal C_b^\alpha(\mathbb R))$ for which
\eqref{1.4}, with $x=0$, admits two distinct continuous
strong solutions driven by the same Brownian motion.
Two monotone Picard sequences converge to these
different solutions; see Proposition~\ref{prop5.5}.
Thus, within the range $\mu+\alpha>1$,
the condition $\vartheta_{\mu,\alpha,q}>0$ is sharp
for strong well-posedness, up to the critical case
$\vartheta_{\mu,\alpha,q}=0$.

\smallskip
The paper is organized as follows. Section~\ref{sec2}
establishes the abstract Picard principle and its
memory-dependent version. Section~\ref{sec3} collects
the analytic tools. Sections~\ref{sec4} and \ref{sec5}
give the SDE and Volterra applications, respectively,
with numerical illustrations for time-independent
and time-singular drifts. Section~\ref{sec5} also
contains the nonuniqueness counterexample.
Section~\ref{sec6} gives the conclusions.

\section{An abstract Picard principle for fractional-factorial convergence}
\label{sec2}\setcounter{equation}{0}
In this section, we establish an abstract Picard principle
that yields fractional-factorial convergence from suitable
local linear estimates. We also develop a version for
maps with memory.

\smallskip
Let $(\Omega,\mathcal F,\mathbb P)$ be a complete probability
space, $T>0$, $d\in\mathbb N$ and $m\in[1,\infty)$.
Let $\mathbb B_m$ be a linear subspace of
$L^m(\Omega;\mathcal C([0,T];\mathbb R^d))$
which is a Banach space under the norm
\[
\|\varphi\|_{\mathbb B_m}
=
\|\varphi\|_{L^m(\Omega;\mathcal C([0,T];\mathbb R^d))}
+
[\varphi]_{\mathbb B_m},
\]
where $[\cdot]_{\mathbb B_m}$ is a seminorm.
For each interval $I=[S_0,T_0]\subset[0,T]$, let
$[\cdot]_I$ be a local seminorm on $\mathbb B_m$ such that
\[
[\varphi]_{[0,T]}=[\varphi]_{\mathbb B_m},
\qquad
[\varphi]_I\le[\varphi]_{\mathbb B_m},
\qquad \varphi\in\mathbb B_m.
\]
In the applications, these seminorms are defined in terms
of increments and conditional fluctuations, and
$[\varphi]_I$ is obtained by restricting the time
variables to $S_0\le s<t\le T_0$.

\medskip
Let $\mathfrak A\subset\mathbb B_m$ be a nonempty closed
set and let $\mathcal T:\mathfrak A\to\mathfrak A$.
We impose the following assumptions. The numbered constants
$C_1,C_2,C_3,C_4$ are fixed and independent of the partition
size, the interval index, and the elements of $\mathfrak A$.

\medskip
{\rm($A_1$) (Common initial value).}
The Picard map $\mathcal T$ satisfies
\[
(\mathcal T\varphi)_0=(\mathcal T\psi)_0,
\qquad
\varphi,\psi\in\mathfrak A,
\quad \mathbb{P}{\rm-a.s.}
\]

\smallskip
{\rm($A_2$) (Local scale and oscillation control).}
There exist constants $\theta>0$, $C_1\ge1$ and $C_2\ge1$
such that, for every integer $N\ge1$, one can choose a partition
$0=t_0<t_1<\cdots<t_N=T$
and positive numbers $\lambda_i$, $i=0,\ldots,N-1$, satisfying
\begin{equation}\label{2.1}
\lambda_i
\le
C_1 N^{-\theta}
\end{equation}
and
\begin{equation}\label{2.2}
\Big\|
\sup_{t_i\le t\le t_{i+1}}
|(\varphi_t-\psi_t)
-(\varphi_{t_i}-\psi_{t_i})|
\Big\|_{L^m(\Omega)}
\le
C_2\lambda_i[\varphi-\psi]_{I_i},
\quad
\forall\,\varphi,\psi\in\mathfrak A,
\end{equation}
where $I_i=[t_i,t_{i+1}]$.
For each $N$, this partition and these local scales are
chosen independently of $\varphi$ and $\psi$ and are used
throughout the remaining assumptions.

\medskip
{\rm($A_3$) (Local linearization).}
There exists $C_3\ge1$ such that, for every $N\ge1$,
$\varphi,\psi\in\mathfrak A$, and $i=0,\ldots,N-1$,
\begin{equation}\label{2.3}
[\mathcal T\varphi-\mathcal T\psi]_{I_i}
\le
C_3
\left(
\|\varphi_{t_i}-\psi_{t_i}\|_{L^m(\Omega)}
+
\lambda_i[\varphi-\psi]_{I_i}
\right).
\end{equation}

\smallskip
{\rm($A_4$) (Global estimate).} There exist constants $\beta\ge0$ and $C_4\ge1$ such that,
for every $N\ge1$, the partition chosen in {\rm($A_2$)}
satisfies, for every $\varphi\in\mathbb B_m$,
\begin{equation}\label{2.4}
[\varphi]_{\mathbb B_m}
\le
C_4N^\beta
\max_{0\le i\le N-1}[\varphi]_{I_i}.
\end{equation}

The exponent $\theta$ describes the decay of the local
scales as the partition is refined. Assumption {\rm($A_3$)}
uses these scales to estimate the Picard map, while
{\rm($A_2$)} and {\rm($A_4$)} convert the local bounds into
estimates in $\mathbb B_m$. The factor $N^\beta$ contributes
only a polynomial loss and does not change the factorial
exponent in the conclusion.

\begin{theorem}[Abstract Picard principle]
\label{thm2.1}
Assume {\rm($A_1$)--($A_4$)}. Then there exists a constant
$\Lambda>0$, depending only on
$m,\theta,\beta,C_1,C_2,C_3$ and $C_4$, such that, for every
$\varphi,\psi\in\mathfrak A$ and every $n\ge1$,
\begin{equation}\label{2.5}
\left\|
\mathcal T^n\varphi-\mathcal T^n\psi
\right\|_{\mathbb B_m}
\le
\frac{\Lambda^n}{(n!)^\theta}
\|\varphi-\psi\|_{\mathbb B_m}.
\end{equation}
\end{theorem}
\begin{proof}
Fix $\varphi,\psi\in\mathfrak A$ and $n\ge1$, and set
\[
D^{(k)}:=\mathcal T^k\varphi-\mathcal T^k\psi,
\qquad k\ge0.
\]
Since $\mathcal T(\mathfrak A)\subset\mathfrak A$, all the iterates
$\mathcal T^k\varphi$ and $\mathcal T^k\psi$ belong to $\mathfrak A$. For the $n$th iterate, choose the partition in {\rm($A_2$)} with $N=n$.
For $k\ge0$ and $i=0,\ldots,n-1$, define
\[
E_k^i
:=
\|D_{t_i}^{(k)}\|_{L^m(\Omega)},
\qquad
H_k^i
:=
[D^{(k)}]_{I_i}.
\]
Define
\begin{equation}\label{2.6}
Y_k^i
:=
E_k^i+C_2\lambda_iH_k^i.
\end{equation}

By the local linearization estimate \eqref{2.3}, for $k\ge1$,
\[
\begin{split}
H_k^i=[\mathcal T(\mathcal T^{k-1}\varphi)
-\mathcal T(\mathcal T^{k-1}\psi)]_{I_i}\le C_3\left(E_{k-1}^i+\lambda_iH_{k-1}^i\right)
\le C_3Y_{k-1}^i,
\end{split}
\]
where the last inequality uses $C_2\ge1$.
Hence, by \eqref{2.1},
\begin{equation}\label{2.7}
C_2\lambda_iH_k^i
\le
\rho_nY_{k-1}^i,
\qquad
\rho_n
:=
C_1C_2C_3n^{-\theta}.
\end{equation}

For $i\ge1$, the local oscillation estimate \eqref{2.2} on
$I_{i-1}$ gives
\begin{equation}\label{2.8}
\begin{split}
E_k^i
&\le E_k^{i-1}
+\|D_{t_i}^{(k)}-D_{t_{i-1}}^{(k)}\|_{L^m(\Omega)}\le E_k^{i-1}+C_2\lambda_{i-1}H_k^{i-1}
=Y_k^{i-1}.
\end{split}
\end{equation}
Combining \eqref{2.6}--\eqref{2.8}, it follows that
\begin{equation}\label{2.9}
Y_k^i
\le
Y_k^{i-1}
+
\rho_nY_{k-1}^i,
\qquad
k\ge1,\quad i\ge1.
\end{equation}

For $k\ge1$, since
$\mathcal T^{k-1}\varphi,\mathcal T^{k-1}\psi
\in\mathfrak A$, assumption {\rm($A_1$)} implies
\[
D_{t_0}^{(k)}
=
(\mathcal T^k\varphi)_0
-
(\mathcal T^k\psi)_0
=0.
\]
Consequently, $E_k^0=0$, and hence
\begin{equation}\label{2.10}
Y_k^0
=
C_2\lambda_0H_k^0
\le
\rho_nY_{k-1}^0.
\end{equation}

At level $k=0$, we have
\[
E_0^i
\le
\|\varphi-\psi\|_
{L^m(\Omega;\mathcal C([0,T];\mathbb R^d))}
\]
and, by the definition of the localized seminorm,
\[
H_0^i\le[\varphi-\psi]_{\mathbb B_m}.
\]
Since $\lambda_i\le C_1$, we obtain
\begin{equation}\label{2.11}
Y_0^i
\le
M_0
\|\varphi-\psi\|_{\mathbb B_m},
\qquad
M_0:=1+C_1C_2.
\end{equation}

We claim that
\begin{equation}\label{2.12}
Y_k^i
\le
M_0
\|\varphi-\psi\|_{\mathbb B_m}
\rho_n^k
\binom{k+i}{i},
\qquad
k\ge0,\quad i=0,\ldots,n-1.
\end{equation}

The boundary cases $k=0$ and $i=0$ follow from \eqref{2.11}
and iteration of \eqref{2.10}, respectively. For $k,i\ge1$,
induction on $k+i$ in \eqref{2.9} proves \eqref{2.12}, since
\[
\binom{k+i-1}{i-1}+\binom{k+i-1}{i}=\binom{k+i}{i}.
\]

Taking $k=n$ and using
\[
\binom{n+i}{i}\le\binom{2n}{n}\le4^n, \quad {\rm for} \quad 0\le i\le n-1,
\]
we obtain
\begin{equation}\label{2.13}
\max_{0\le i\le n-1}Y_n^i
\le
M_0
(4C_1C_2C_3)^n
n^{-\theta n}
\|\varphi-\psi\|_{\mathbb B_m}.
\end{equation}

On the other hand, by \eqref{2.2},
\[
\begin{split}
\Big\|
\sup_{t_i\le t\le t_{i+1}}
|D_t^{(n)}|
\Big\|_{L^m(\Omega)}
\le
E_n^i+
\Big\|
\sup_{t_i\le t\le t_{i+1}}
|D_t^{(n)}-D_{t_i}^{(n)}|
\Big\|_{L^m(\Omega)}\le
E_n^i+C_2\lambda_iH_n^i
\le
Y_n^i.
\end{split}
\]
Since the global supremum is the maximum of the suprema
over the partition intervals, the pointwise inequality
$\max_i z_i^m\le\sum_i z_i^m$ gives
\begin{equation}\label{2.14}
\begin{split}
\|D^{(n)}\|_
{L^m(\Omega;\mathcal C([0,T];\mathbb R^d))}
&\le
\left[
\sum_{i=0}^{n-1}
\Big\|
\sup_{t_i\le t\le t_{i+1}}
|D_t^{(n)}|
\Big\|_{L^m(\Omega)}^m
\right]^{\frac1m}\\ &\le
n^{\frac1m}\max_{0\le i\le n-1}Y_n^i\le
C\Lambda_0^n
n^{\frac1m-\theta n}
\|\varphi-\psi\|_{\mathbb B_m},
\end{split}
\end{equation}
where $\Lambda_0>0$ depends only on the constants appearing in the
assumptions.

\smallskip
It remains to estimate the global seminorm. By the global
estimate \eqref{2.4},
\begin{equation}\label{2.15}
[D^{(n)}]_{\mathbb B_m}
\le
C_4n^\beta
\max_{0\le i\le n-1}H_n^i.
\end{equation}
The local bound used in \eqref{2.7}, at $k=n$, reads
\begin{equation}\label{2.16}
H_n^i
\le
C_3Y_{n-1}^i.
\end{equation}
Hence \eqref{2.12}, with $k=n-1$, gives
\begin{equation}\label{2.17}
\begin{split}
\max_{0\le i\le n-1}H_n^i
&\le C_3M_0\rho_n^{n-1}
\max_{0\le i\le n-1}\binom{n-1+i}{i}
\|\varphi-\psi\|_{\mathbb B_m}\le C\Lambda_0^n n^{-\theta(n-1)}
\|\varphi-\psi\|_{\mathbb B_m}.
\end{split}
\end{equation}
By \eqref{2.15}--\eqref{2.17}, we obtain
\begin{equation}\label{2.18}
[D^{(n)}]_{\mathbb B_m}
\le
C\Lambda_0^n
n^{\beta+\theta-\theta n}
\|\varphi-\psi\|_{\mathbb B_m}.
\end{equation}

Combining the supremum estimate \eqref{2.14} and seminorm estimate \eqref{2.18},
\[
\|D^{(n)}\|_{\mathbb B_m}
\le
C\Lambda_0^n
\left(
n^{\frac1m}
+
n^{\beta+\theta}
\right)
n^{-\theta n}
\|\varphi-\psi\|_{\mathbb B_m}.
\]
Since $n^a\le2^{an}$ for $a\ge0$ and $n\ge1$,
both the constant prefactor and the polynomial factor
can be absorbed into $\Lambda^n$ by increasing
$\Lambda_0$ to a constant $\Lambda$ independent of $n$.
Finally, $n!\le n^n$ gives
$n^{-\theta n}\le(n!)^{-\theta}$ and proves \eqref{2.5}.
\end{proof}

For maps with memory, the local seminorm on $I_i$
may depend on the inputs over all intervals $I_j$ with
$j\le i$. We therefore replace {\rm($A_3$)} by the
following estimate involving maxima over the preceding
and current intervals.

\begin{theorem}[Memory-dependent version]
\label{thm2.2}
Assume {\rm($A_1$), ($A_2$), ($A_4$)}. Suppose that
there exists a constant $C_3\ge1$ such that, for every
$N\ge1$, the partition and positive numbers
$\lambda_i$ chosen in {\rm($A_2$)} satisfy
\begin{equation}\label{2.19}
\begin{split}
[\mathcal T\varphi-\mathcal T\psi]_{I_i}
\le C_3\Big[
\max_{0\le j\le i}
\|\varphi_{t_j}-\psi_{t_j}\|_{L^m(\Omega)}+
\max_{0\le j\le i}
\big(\lambda_j[\varphi-\psi]_{I_j}\big)
\Big]
\end{split}
\end{equation}
for all $\varphi,\psi\in\mathfrak A$ and
$i=0,\ldots,N-1$. Then the conclusion of
Theorem~\ref{thm2.1} remains valid.
\end{theorem}

\begin{proof}
Use the partition $N=n$ and the quantities $D^{(k)},E_k^i,H_k^i,Y_k^i$
from the proof of Theorem~\ref{thm2.1}. To account for memory, set
\[
\widehat Y_k^i:=\max_{0\le j\le i}Y_k^j.
\]
By \eqref{2.19} and $C_2\ge1$, each of the two maxima on the
right of \eqref{2.19} is bounded by $\widehat Y_{k-1}^i$.
Thus, for $k\ge1$,
\[
 H_k^i\le 2C_3\widehat Y_{k-1}^i,\qquad
 C_2\lambda_iH_k^i\le\rho_n\widehat Y_{k-1}^i,\qquad
 \rho_n:=2C_1C_2C_3 n^{-\theta}.
\]
For $i\ge1$, \eqref{2.8} gives
$E_k^i\le\widehat Y_k^{i-1}$ and hence
\[
Y_k^i\le\widehat Y_k^{i-1}
+\rho_n\widehat Y_{k-1}^i.
\]
Using $\widehat Y_k^i=\max\{\widehat Y_k^{i-1},Y_k^i\}$,
and $E_k^0=0$ from {\rm($A_1$)}, we obtain
\[
 \widehat Y_k^0\le\rho_n\widehat Y_{k-1}^0,\qquad
 \widehat Y_k^i\le\widehat Y_k^{i-1}+\rho_n\widehat Y_{k-1}^i
 \quad(i\ge1).
\]
The initial bound \eqref{2.11} is uniform in $i$, so the same
Pascal induction gives \eqref{2.12} for $\widehat Y_k^i$ with this
value of $\rho_n$. Finally, \eqref{2.2} and \eqref{2.4} give
\[
 \|D^{(n)}\|_{L^m(\Omega;\mathcal C([0,T];\mathbb R^d))}
 \le n^{\frac1m}\widehat Y_n^{n-1},\qquad
 [D^{(n)}]_{\mathbb B_m}
 \le 2C_4 C_3 n^\beta\widehat Y_{n-1}^{n-1}.
\]
The bounds for $k=n$ and $k=n-1$ now yield \eqref{2.5}
as in \eqref{2.13}--\eqref{2.18}.
\end{proof}

\begin{remark}\label{rem2.3}
For $\theta=1$, estimate \eqref{2.5} has the classical
factorial form $\Lambda^n/n!$. The applications in
Sections~\ref{sec4} and \ref{sec5} give $0<\theta<1$,
which leads to the fractional-factorial bounds considered
in this paper. The abstract results themselves hold
for every $\theta>0$.
\end{remark}

The iterate bounds in \eqref{2.5} are summable.
This gives the following fixed point and convergence
result.
\begin{corollary}[Fixed point and Picard convergence]
\label{cor2.4}
Assume either the hypotheses of Theorem~\ref{thm2.1}
or those of Theorem~\ref{thm2.2}. Then the following
statements hold.

\medskip
{\rm(i)} The map $\mathcal T$ admits a unique fixed point
$\varphi^*\in\mathfrak A$.

\medskip
{\rm(ii)} For every $\varphi^{(0)}\in\mathfrak A$, define
$\varphi^{(n)}:=\mathcal T^n\varphi^{(0)}$, $n\ge0$.
Then
\[
\varphi^{(n)}\to\varphi^* \quad  in \quad \mathbb B_m.
\]
Moreover, after increasing the constant $\Lambda$
in \eqref{2.5} if necessary, we have
\begin{equation}\label{2.20}
\|\varphi^{(n)}-\varphi^*\|_{\mathbb B_m}
\le
\frac{\Lambda^n}{(n!)^\theta}
\|\mathcal T\varphi^{(0)}-\varphi^{(0)}\|_{\mathbb B_m},
\qquad n\ge1.
\end{equation}
\end{corollary}

\begin{proof}
{\rm(i)} By Theorem~\ref{thm2.1} or Theorem~\ref{thm2.2},
as applicable, estimate \eqref{2.5} holds. Fix $\varphi^{(0)}\in\mathfrak A$. For $j\ge1$,
\[
\begin{split}
\|\varphi^{(j+1)}-\varphi^{(j)}\|_{\mathbb B_m}
=\|\mathcal T^j(\mathcal T\varphi^{(0)})
-\mathcal T^j\varphi^{(0)}\|_{\mathbb B_m}\le\frac{\Lambda^j}{(j!)^\theta}
\|\mathcal T\varphi^{(0)}-\varphi^{(0)}\|_{\mathbb B_m}.
\end{split}
\]
Since $\sum_{j=0}^\infty\Lambda^j/(j!)^\theta<\infty$,
the sequence $(\varphi^{(n)})$ is Cauchy in $\mathbb B_m$.
Completeness of $\mathbb B_m$ and closedness of
$\mathfrak A$ give a limit $\varphi^*\in\mathfrak A$.
Taking $n=1$ in \eqref{2.5} shows that $\mathcal T$ is
Lipschitz continuous on $\mathfrak A$. Consequently,
\[
\mathcal T\varphi^*
=\lim_{n\to\infty}\mathcal T\varphi^{(n)}
=\lim_{n\to\infty}\varphi^{(n+1)}
=\varphi^*.
\]
If $\psi^*\in\mathfrak A$ is another fixed point, then
\[
\|\varphi^*-\psi^*\|_{\mathbb B_m}
\le\frac{\Lambda^n}{(n!)^\theta}
\|\varphi^*-\psi^*\|_{\mathbb B_m},
\qquad n\ge1.
\]
Letting $n\to\infty$ proves uniqueness.

\medskip
{\rm(ii)} The preceding construction applies to every
$\varphi^{(0)}\in\mathfrak A$, so all Picard sequences
converge to the same fixed point. Summing the successive
differences gives, for $n\ge1$,
\[
\|\varphi^{(n)}-\varphi^*\|_{\mathbb B_m}
\le\left(\sum_{j=n}^\infty
\frac{\Lambda^j}{(j!)^\theta}\right)
\|\mathcal T\varphi^{(0)}-\varphi^{(0)}\|_{\mathbb B_m}.
\]
The inequality $(n+k)!\ge n!k!$ yields
\[
\begin{split}
\sum_{j=n}^\infty\frac{\Lambda^j}{(j!)^\theta}=\frac{\Lambda^n}{(n!)^\theta}
\sum_{k=0}^\infty\Lambda^k
\left(\frac{n!}{(n+k)!}\right)^\theta\le\frac{\Lambda^n}{(n!)^\theta}
\sum_{k=0}^\infty\frac{\Lambda^k}{(k!)^\theta}.
\end{split}
\]
The last series is finite and independent of $n$.
Since $n\ge1$, its value can be absorbed into
$\Lambda^n$ by increasing $\Lambda$ once more.
This enlargement preserves \eqref{2.5} and proves
\eqref{2.20}.
\end{proof}
\section{Notation and analytic tools}\label{sec3}\setcounter{equation}{0}
This section introduces the notation, the notions of solution,
and the analytic estimates used in both the SDE and the fractional stochastic Volterra equation.
The process spaces and Picard maps specific to each equation
will be introduced in their respective sections.
\subsection{H\"older spaces, controls and probabilistic notation}
\label{sec3.1}
We use the following notation and conventions throughout the paper.

\smallskip
$\bullet$ We write $\mathbb N:=\{1,2,\ldots\}$.
The symbol $\nabla$ denotes differentiation with respect
to the spatial variables.


\smallskip
$\bullet$ The letter $C$ denotes a positive constant
whose value may change from line to line.
To indicate dependence on parameters or functions
$\zeta_1,\ldots,\zeta_k$, we write
$C(\zeta_1,\ldots,\zeta_k)$ or
$C_{\zeta_1,\ldots,\zeta_k}$.
This dependence may be omitted when it is clear from the context.

\smallskip
$\bullet$ Let $d,k\in\mathbb N$ and $\alpha\in(0,1)$.
We denote by $\mathcal C^\alpha(\mathbb R^d;\mathbb R^k)$
the space of continuous functions $f:\mathbb R^d\to\mathbb R^k$
such that
\[
[f]_\alpha
:=
\sup_{x\neq y}
\frac{|f(x)-f(y)|}{|x-y|^\alpha}
<\infty,
\]
equipped with the norm
\[
\|f\|_{\mathcal C^\alpha(\mathbb R^d;\mathbb R^k)}:=|f(0)|+[f]_\alpha.
\]
This norm is equivalent to the weighted H\"older norm:
\[
\|f\|_{\mathcal C^\alpha(\mathbb R^d;\mathbb R^k)}
\le
\sup_{x\in\mathbb R^d}
\frac{|f(x)|}{1+|x|^\alpha}+[f]_\alpha
\le
2\|f\|_{\mathcal C^\alpha(\mathbb R^d;\mathbb R^k)}.
\]
In particular,
\[
|f(x)|\le\|f\|_{\mathcal C^\alpha(\mathbb R^d;\mathbb R^k)}(1+|x|^\alpha),
\qquad x\in\mathbb R^d.
\]
Thus functions in this space may be unbounded.
We write $\mathcal C_b^\alpha(\mathbb R^d;\mathbb R^k)$
for its bounded elements, equipped with the norm
$\|f\|_{\mathcal C_b^\alpha(\mathbb R^d;\mathbb R^k)}:=\|f\|_\infty+[f]_\alpha$.

\smallskip
$\bullet$ Let
$b\in L^q([0,T];\mathcal C^\alpha(\mathbb R^d;\mathbb R^d))$
be a Borel measurable drift, where $q\in(1,\infty]$.
For almost every $t\in[0,T]$, set
\[
\ell(t):=\|b(t,\cdot)\|_{\mathcal C^\alpha(\mathbb R^d;\mathbb R^d)},
\qquad
L_{\alpha,q}:=\|\ell\|_{L^q([0,T])}.
\]
Then, for almost every $t$ and every $x\in\mathbb R^d$,
\begin{equation}\label{3.1}
|b(t,x)|\le\ell(t)(1+|x|^\alpha).
\end{equation}
Throughout, $1/q=0$ when $q=\infty$.

\smallskip
$\bullet$ For $0\le S_0\le T_0\le T$, denote
\[
\begin{cases} [S_0,T_0]^2_{\le}:=\{(s,t):S_0\le s\le t\le T_0\},\\[1mm]
[S_0,T_0]^3_{\le}:=\{(s,u,t):S_0\le s\le u\le t\le T_0\}.
\end{cases}
\]
For each $(s,t)\in[S_0,T_0]^2_{\le}$, define the shifted time 
\[
\tau_{s,t}:=s-(t-s)=2s-t
\]
and the set of admissible shifted pairs
\[
\overline{[S_0,T_0]}^2_{\le}
:=
\{(s,t)\in[S_0,T_0]^2_{\le}:\tau_{s,t}\ge S_0\}.
\]
For a two-parameter map $A$ on $[S_0,T_0]^2_{\le}$, write
\[
\delta A_{s,u,t}:=A_{s,t}-A_{s,u}-A_{u,t},
\qquad (s,u,t)\in[S_0,T_0]^3_{\le}.
\]

\smallskip
$\bullet$ A continuous function
$w:[0,T]^2_{\le}\to[0,\infty)$ is called a
control if $w(s,s)=0$ and
\[
w(s,u)+w(u,t)\le w(s,t),
\qquad 0\le s\le u\le t\le T.
\]
It is called additive if equality holds.
Every control is nondecreasing with respect to inclusion
of time intervals:
\[
w(u,v)\le w(s,t),
\qquad 0\le s\le u\le v\le t\le T.
\]
If $w_1,w_2$ are controls and $\theta_1,\theta_2\ge0$
satisfy $\theta_1+\theta_2\ge1$, then
$w_1^{\theta_1}w_2^{\theta_2}$ is also a control;
see \cite[Exercises 1.8 and 1.9]{FV}.
Factors with exponent zero are interpreted as one.

\smallskip
$\bullet$ For the drift $b$, define the continuous additive control
\begin{equation}\label{3.2}
w_{b,\alpha,q}(s,t)
:=
\begin{cases}
\displaystyle
\int_s^t\bigl(1+\ell(r)^q\bigr)dr,
& q<\infty,\\[1mm]
\ t-s,
& q=\infty.
\end{cases}
\end{equation}
For $q<\infty$, this control records both elapsed time
and the local $L^q$ size of the drift. In particular,
\begin{equation}\label{3.3}
t-s\le w_{b,\alpha,q}(s,t),
\qquad
\int_s^t\ell(r)^qdr\le w_{b,\alpha,q}(s,t).
\end{equation}
When $q=\infty$, factors $w_{b,\alpha,q}(s,t)^{1/q}$
are omitted, and the size of the drift is recorded through
$L_{\alpha,\infty}$. For later use, we note that
\[
\int_s^t\ell(r)dr
\le
\begin{cases}
(t-s)^{1-\frac1q}w_{b,\alpha,q}(s,t)^{\frac1q},
&q<\infty,\\[1mm]
L_{\alpha,\infty}(t-s),&q=\infty.
\end{cases}
\]

\smallskip
$\bullet$ All filtered probability spaces
$(\Omega,\mathcal F,\{\mathcal F_t\}_{t\in[0,T]},\mathbb P)$
are assumed to satisfy the usual conditions.
Whenever $B$ is a Brownian motion on such a space,
it is understood to be Brownian with respect to
$\{\mathcal F_t\}_{t\in[0,T]}$.
We write
\[
\mathbb E^tY:=\mathbb E[Y\mid\mathcal F_t].
\]
For $p\in[1,\infty)$ and $Y\in L^p(\Omega)$, define
\[
\|Y\|_{L^p(\Omega)\mid\mathcal F_t}
:=
\bigl(\mathbb E[|Y|^p\mid\mathcal F_t]\bigr)^{\frac1p}.
\]
By the tower property,
\begin{equation}\label{3.4}
\|Y\|_{L^p(\Omega)}
=
\left\|
\|Y\|_{L^p(\Omega)\mid\mathcal F_t}
\right\|_{L^p(\Omega)}.
\end{equation}
If $Y_1,Y_2\in L^p(\Omega)$ and $Y_2$ is
$\mathcal F_t$-measurable, the conditional triangle
inequality and conditional Jensen inequality give
\begin{equation}\label{3.5}
\begin{split}
\|Y_1-\mathbb E^tY_1\|_{L^p(\Omega)\mid\mathcal F_t}
\le
\|Y_1-Y_2\|_{L^p(\Omega)\mid\mathcal F_t}
+
\|\mathbb E^t(Y_1-Y_2)\|_{L^p(\Omega)\mid\mathcal F_t}\le
2\|Y_1-Y_2\|_{L^p(\Omega)\mid\mathcal F_t}.
\end{split}
\end{equation}

\smallskip
$\bullet$ For the SDE application, set
\begin{equation}\label{3.6}
\gamma_{\alpha,q}:=\frac{1+\alpha}{2}-\frac1q.
\end{equation}
When $q>2/(1+\alpha)$, this exponent is positive.
For local maximal estimates, we choose $m\in[2,\infty)$
such that
\begin{equation}\label{3.7}
m\gamma_{\alpha,q}
=m\left(\frac{1+\alpha}{2}-\frac1q\right)>1.
\end{equation}
The corresponding choice for the Volterra equation
will be specified in Section~\ref{sec5}.

\smallskip
$\bullet$ Let $B$ be a $d$-dimensional standard Brownian
motion on the filtered probability space $(\Omega,\mathcal{F},\mathbb{P},$ $\{\mathcal{F}_t\}_{0\le t\le T})$. Let
$x\in\mathbb R^d$, and let
$b:[0,T]\times\mathbb R^d\to\mathbb R^d$ be Borel measurable.
For either equation below, a strong solution is a
continuous process $X$ with $X_0=x$, adapted to the filtration $\{\mathcal{F}_t\}_{0\le t\le T}$, satisfying
the corresponding requirements on a single event of
probability one:

\medskip
{\rm(i)} For the SDE \eqref{1.2},
\[
\int_0^T|b(r,X_r)|dr<\infty,
\]
and \eqref{1.2} holds for all $t\in[0,T]$.

\medskip
{\rm(ii)} For the fractional stochastic Volterra equation
\eqref{1.4}, with $\mu\in(0,1)$,
\[
\int_0^t(t-r)^{\mu-1}|b(r,X_r)|dr<\infty
\quad {\rm for \ all} \ t\in(0,T],
\]
and \eqref{1.4} holds for all $t\in[0,T]$.

\smallskip
For either equation, pathwise uniqueness means that
any two continuous $\{\mathcal{F}_t\}_{0\le t\le T}$-adapted processes
$X$ and $Y$ satisfying the corresponding integral equation
and integrability condition on the same filtered probability
space, with the same Brownian motion and initial value,
are indistinguishable:
\[
\mathbb P\bigl(X_t=Y_t \quad {\rm for \ all} \ t\in[0,T]\bigr)=1.
\]
We say that the equation is strongly well posed
if strong existence holds on every such stochastic basis
and pathwise uniqueness holds.

\subsection{Auxiliary analytic estimates}\label{sec3.2}
We first record two elementary estimates for the Brownian
heat semigroup and smooth functions. They will be used
to estimate drift differences after Brownian averaging.

\begin{lemma}\label{lem3.1}
Let $k\in\mathbb N$, $\alpha\in(0,1)$, and
$f\in\mathcal C^\alpha(\mathbb R^d;\mathbb R^k)$. Define
\[
P_t f(x)
=\int_{\mathbb R^d}p_t(y)f(x-y)dy,
\qquad
p_t(y)
=(2\pi t)^{-\frac d2}
\exp\left(-\frac{|y|^2}{2t}\right).
\]
Then, for $t>0$ and $i=1,2$,
\[
\|\nabla^iP_t f\|_\infty
\le C(d,\alpha)[f]_\alpha t^{\frac{\alpha-i}{2}}.
\]
\end{lemma}

\begin{lemma}\label{lem3.2}
Let $k\in\mathbb N$ and
$f\in\mathcal C^2(\mathbb R^d;\mathbb R^k)$ with
$\|\nabla f\|_\infty+\|\nabla^2f\|_\infty<\infty$.
Then, for $x_1,x_2,x_3,x_4\in\mathbb R^d$,
\begin{equation}\label{3.8}
\begin{split}
|f(x_1)-f(x_2)-f(x_3)+f(x_4)|
&\le
\|\nabla f\|_\infty
|(x_1-x_2)-(x_3-x_4)|\\
&\quad+
\frac12\|\nabla^2f\|_\infty
|x_1-x_2|
\bigl(|x_1-x_3|+|x_2-x_4|\bigr).
\end{split}
\end{equation}
\end{lemma}

The next lemma separates the time and control exponents
for use in both applications. It follows from the weighted
shifted stochastic sewing estimate in
\cite[Lemma 2.3]{WHLY}; see also \cite{BDG21,GG,Le20}.

\begin{lemma}[Weighted shifted stochastic sewing]
\label{lem3.3}
Let $p\in[2,\infty)$, $\gamma_1,\gamma_2>0$, and
$\kappa_1,\kappa_2\ge0$ satisfy
$\gamma_1+\kappa_1>1/2$ and
$\gamma_2+\kappa_2>1$.
Let $w$ be a continuous control on $[S_0,T_0]$.
Suppose that
\[
\{A_{s,t}:(s,t)\in[S_0,T_0]^2_{\le}\}
\]
is an $\mathbb R^d$-valued two-parameter process such that
$A_{s,t}\in L^p(\Omega)$ and $A_{s,t}$ is
$\mathcal F_t$-measurable.
Assume that there exist constants $\Gamma_1,\Gamma_2\ge0$
such that, for every
$(s,t)\in\overline{[S_0,T_0]}^2_{\le}$,
with $u=(s+t)/2$,
\begin{equation}\label{3.9}
\|A_{s,t}\|_{L^p(\Omega)}
\le
\Gamma_1(t-s)^{\gamma_1}
w(\tau_{s,t},t)^{\kappa_1}
\end{equation}
and
\begin{equation}\label{3.10}
\bigl\|\mathbb E^{\tau_{s,t}}\delta A_{s,u,t}
\bigr\|_{L^p(\Omega)}
\le
\Gamma_2(t-s)^{\gamma_2}
w(\tau_{s,t},t)^{\kappa_2}.
\end{equation}
Suppose further that an adapted process
$\mathcal A=\{\mathcal A_t\}_{t\in[S_0,T_0]}$
satisfies, for every $(s,t)\in[S_0,T_0]^2_{\le}$,
\[
\mathcal A_t-\mathcal A_s
=
\lim_{k\to\infty}
\sum_{j=1}^{k-1}
A_{s+j(t-s)/k,\;s+(j+1)(t-s)/k}
\quad{\rm in} \ \ L^1(\Omega).
\]
Then $\mathcal A_t-\mathcal A_s\in L^p(\Omega)$ and
\begin{equation}\label{3.11}
\begin{split}
\|\mathcal A_t-\mathcal A_s\|_{L^p(\Omega)}
\le C\Big[
\Gamma_1(t-s)^{\gamma_1}w(s,t)^{\kappa_1}
+\Gamma_2(t-s)^{\gamma_2}w(s,t)^{\kappa_2}
\Big]
\end{split}
\end{equation}
for every $(s,t)\in[S_0,T_0]^2_{\le}$, where $C$ depends
only on $d,p,\gamma_1,\gamma_2,\kappa_1,\kappa_2$.
\end{lemma}

\begin{proof}
Choose
\[
0<\varepsilon_1<\min\{\gamma_1,\gamma_1+\kappa_1-1/2\}\quad {\rm and} \quad
0<\varepsilon_2<\min\{\gamma_2,\gamma_2+\kappa_2-1\},
\]
and define
\[
w_1(s,t):=(t-s)^{2(\gamma_1-\varepsilon_1)}
w(s,t)^{2\kappa_1}
\quad {\rm and} \quad
w_2(s,t):=(t-s)^{\gamma_2-\varepsilon_2}
w(s,t)^{\kappa_2}.
\]
The product rule for controls shows that $w_1$ and $w_2$
are controls. Since $t-\tau_{s,t}=2(t-s)$,
\eqref{3.9} and \eqref{3.10} imply
\[
\|A_{s,t}\|_{L^p(\Omega)}
\le\Gamma_1(t-s)^{\varepsilon_1}
w_1(\tau_{s,t},t)^{\frac12}
\quad {\rm and} \quad
\|\mathbb E^{\tau_{s,t}}\delta A_{s,u,t}\|_{L^p(\Omega)}
\le\Gamma_2(t-s)^{\varepsilon_2}
w_2(\tau_{s,t},t).
\]
Applying \cite[Lemma 2.3]{WHLY} gives
\[
\|\mathcal A_t-\mathcal A_s\|_{L^p(\Omega)}
\le C\Big[
\Gamma_1(t-s)^{\varepsilon_1}w_1(s,t)^{\frac12}
+\Gamma_2(t-s)^{\varepsilon_2}w_2(s,t)
\Big].
\]
Substituting the definitions of $w_1$ and $w_2$
proves \eqref{3.11}.
\end{proof}

Finally, we use a weighted increment estimate to control
the supremum over a time interval.

\begin{lemma}[Weighted local maximal estimate]
\label{lem3.4}
Let $I=[S_0,T_0]\subset[0,T]$, $p\in[2,\infty)$,
$q\in(1,\infty]$, and $\beta>1/p$.
Suppose that $w$ is a continuous control and a continuous
process $Y$ satisfies
\[
\|Y_t-Y_s\|_{L^p(\Omega)}
\le C_0(t-s)^\beta w(s,t)^{\frac1q},
\qquad S_0\le s<t\le T_0.
\]
Then
\begin{equation}\label{3.12}
\Big\|\sup_{t\in I}|Y_t-Y_{S_0}|\Big\|_{L^p(\Omega)}
\le
C(p,\beta)C_0(T_0-S_0)^\beta
w(S_0,T_0)^{\frac1q}.
\end{equation}
\end{lemma}

\begin{proof}
The case $S_0=T_0$ is immediate, so assume $S_0<T_0$.
Fix $\eta\in(1/p,\min\{\beta,1\})$ depending only on $p,\beta$.
For every continuous deterministic function $f$ on $I$,
the fractional Sobolev--Morrey inequality gives
\[
\sup_{t\in I}|f(t)-f(S_0)|
\le
C(p,\eta)(T_0-S_0)^{\eta-\frac1p}
\left(
\int_I\int_I
\frac{|f(u)-f(v)|^p}{|u-v|^{1+\eta p}}dudv
\right)^{\frac1p}.
\]
Applying this inequality pathwise to $Y$, using
$w(u,v)\le w(S_0,T_0)$ for $S_0\le u<v\le T_0$,
and then applying Tonelli's theorem, we obtain
\[
\begin{split}
\mathbb E\sup_{t\in I}|Y_t-Y_{S_0}|^p
&\le
C(p,\eta)(T_0-S_0)^{p\eta-1}
\int_I\int_I
\frac{\mathbb E|Y_u-Y_v|^p}{|u-v|^{1+\eta p}}
dudv\\
&\le
C(p,\beta)C_0^p(T_0-S_0)^{p\eta-1}
w(S_0,T_0)^{\frac pq}
\int_{S_0}^{T_0}\int_u^{T_0}
(v-u)^{p(\beta-\eta)-1}dvdu\\
&\le
C(p,\beta)C_0^p
(T_0-S_0)^{p\beta}w(S_0,T_0)^{\frac pq}.
\end{split}
\]
Taking the $p$th root proves \eqref{3.12}.
\end{proof}

\section{SDEs with low-regularity growing drifts}\label{sec4}\setcounter{equation}{0}
We prove strong well-posedness and quantitative Picard convergence
for the SDE \eqref{1.2} with low-regularity growing drifts.
We then illustrate the convergence for time-independent and
time-singular drifts.

\subsection{Strong well-posedness and Picard convergence}
\label{sec4.1}
We apply the abstract Picard principle to the SDE \eqref{1.2} under
\begin{equation}\label{4.1}
b\in L^q\bigl([0,T];\mathcal C^\alpha(\mathbb R^d;\mathbb R^d)\bigr),
\qquad \alpha\in(0,1),\qquad
q\in\left(\tfrac{2}{1+\alpha},\infty\right].
\end{equation}
We use the notation $\ell$, $L_{\alpha,q}$, $w_{b,\alpha,q}$ and $\gamma_{\alpha,q}$
from Section~\ref{sec3.1}. Fix $m\in[2,\infty)$ satisfying
\eqref{3.7}. The drift may have the sublinear growth in \eqref{3.1}.

\smallskip
For a continuous adapted process $\varphi$, define
\[
[\varphi]_{b,\alpha,q;m}
:=
\sup_{0\le s<t\le T}
\frac{
\|\varphi_t-\varphi_s\|_{L^m(\Omega)}
}{
(t-s)^{\gamma_{\alpha,q}}
w_{b,\alpha,q}(s,t)^{\frac1q}
}.
\]
We introduce the normed space
\[
\mathbb X_m
:=
\left\{
\varphi\in
L^m\bigl(\Omega;\mathcal C([0,T];\mathbb R^d)\bigr):
\ \varphi \ {\rm  is \ adapted \ and} \
\|\varphi\|_{\mathbb X_m}<\infty
\right\},
\]
where
\[
\|\varphi\|_{\mathbb X_m}
:=
\|\varphi\|_{L^m(\Omega;\mathcal C([0,T];\mathbb R^d))}
+
[\varphi]_{b,\alpha,q;m}.
\]
For $I=[S_0,T_0]\subset[0,T]$, define the corresponding local
seminorm by
\[
[\varphi]_{b,\alpha,q;I,m}
:=
\sup_{S_0\le s<t\le T_0}
\frac{
\|\varphi_t-\varphi_s\|_{L^m(\Omega)}
}{
(t-s)^{\gamma_{\alpha,q}}
w_{b,\alpha,q}(s,t)^{\frac1q}
}.
\]

Define
\[
\mathcal K(\varphi)
:=
\sup_{0\le s<t\le T}
\frac{
\left\|
\mathbb E^s
\left|
\varphi_t-\mathbb E^s\varphi_t
\right|
\right\|_{L^\infty(\Omega)}
}{
(t-s)^{1+\frac{\alpha}{2}-\frac1q}
w_{b,\alpha,q}(s,t)^{\frac1q}
}.
\]
For $R>0$, set
\[
\mathfrak A_R^{(m)}
:=
\left\{
\varphi\in\mathbb X_m:
\|\varphi\|_{\mathbb X_m}\le R,
\quad
\mathcal K(\varphi)\le R
\right\}.
\]

For the SDE \eqref{1.2}, write $X=B+\varphi$. Then $\varphi$ satisfies
\[
\varphi_t
=
x+\int_0^t b(r,B_r+\varphi_r)dr,
\]
so the explicit Brownian term is removed from the iteration. Accordingly,
for $\varphi\in\mathbb X_m$, we define the reduced Picard map by
\begin{equation}\label{4.2}
(\mathcal P\varphi)_t
:=
x+
\int_0^t
b(r,B_r+\varphi_r)dr.
\end{equation}

We next verify that the reduced Picard map $\mathcal P$
satisfies the assumptions of the abstract Picard
principle on a suitable invariant class.
This leads to the following result.

\begin{theorem}[Strong well-posedness and Picard convergence]
\label{thm4.1}
Let $m\in[2,\infty)$ satisfy \eqref{3.7}.
Then the following statements hold.

\medskip
{\rm(i)} There exists
$R_0=R_0(d,\alpha,q,T,m,x,L_{\alpha,q})
\ge\max\{1,|x|\}$ such that $\mathbb X_m$ is a Banach space,
$\mathfrak A_{R_0}^{(m)}$ is a nonempty closed subset of
$\mathbb X_m$, and
\begin{equation}\label{4.3}
\mathcal P\bigl(\mathfrak A_{R_0}^{(m)}\bigr)
\subset
\mathfrak A_{R_0}^{(m)}.
\end{equation}
Moreover, there exists a constant $\Lambda>0$ such that, for every
$\varphi,\psi\in\mathfrak A_{R_0}^{(m)}$
and every $n\ge1$,
\begin{equation}\label{4.4}
\left\|
\mathcal P^n\varphi-\mathcal P^n\psi
\right\|_{\mathbb X_m}
\le
\frac{\Lambda^n}{(n!)^{\frac{1+\alpha}{2}}}
\|\varphi-\psi\|_{\mathbb X_m}.
\end{equation}

\smallskip
{\rm(ii)} The map $\mathcal P$ admits a unique fixed point
$\varphi^*\in\mathfrak A_{R_0}^{(m)}$. For every
$\varphi^{(0)}\in\mathfrak A_{R_0}^{(m)}$, the Picard sequence
$\varphi^{(n)}:=\mathcal P^n\varphi^{(0)}$ remains in
$\mathfrak A_{R_0}^{(m)}$ and converges to $\varphi^*$ in
$\mathbb X_m$. Moreover, the SDE \eqref{1.2} with drift $b$
satisfying \eqref{4.1} admits a unique strong solution $X$, with
\[
X-B=\varphi^*\in\mathfrak A_{R_0}^{(m)}.
\]

\smallskip
{\rm(iii)} Let $\widehat X_t^{(0)}=x+B_t$ and
define, for $n\ge1$,
\begin{equation}\label{4.5}
\widehat X_t^{(n)}
=x+\int_0^t b(r,\widehat X_r^{(n-1)})dr+B_t.
\end{equation}
For every $p\in[2,\infty)$, set
$m_p:=\max\left\{p,2+\gamma_{\alpha,q}^{-1}\right\}$
and let $R_{0,p}$ be the radius in {\rm(i)} corresponding to $m=m_p$.
Then
\[
X-B,\quad \widehat X^{(n)}-B\in\mathfrak A_{R_{0,p}}^{(m_p)},
\qquad n\ge0,
\]
and there exists a constant $\Lambda_p>0$, independent of $n$,
such that
\begin{equation}\label{4.6}
\begin{split}
\bigl\|X-\widehat X^{(n)}\bigr\|_{\mathbb X_{m_p}}
\le
\frac{\Lambda_p^n}{(n!)^{\frac{1+\alpha}{2}}}
\bigl\|\widehat X^{(1)}-\widehat X^{(0)}\bigr\|_{\mathbb X_{m_p}},
\qquad n\ge1,
\end{split}
\end{equation}
where
\[
\begin{split}
\bigl\|\widehat X^{(1)}-\widehat X^{(0)}\bigr\|_{
\mathbb X_{m_p}}&=\bigg\|\int_0^\cdot b(r,x+B_r)dr\bigg\|_
{\mathbb X_{m_p}}
\\ &\le
\left(1+|x|^\alpha+C(d,\alpha,m_p)T^{\frac{\alpha}{2}}\right)
\times\begin{cases}
L_{\alpha,q}T^{1-\frac1q}+T^{\frac{1-\alpha}{2}},&q<\infty,\\[1mm]
L_{\alpha,\infty}\left(T+T^{\frac{1-\alpha}{2}}\right),&q=\infty.
\end{cases}
\end{split}
\]

\smallskip
{\rm(iv)} The Picard sequence converges to $X$
uniformly on $[0,T]$ almost surely.
More precisely, for every
$\varepsilon\in(0,(1+\alpha)/2)$,
there exists an almost surely finite
random integer $N_\varepsilon$ such that
\begin{equation}\label{4.7}
\sup_{0\le t\le T}
|X_t-\widehat X_t^{(n)}|
\le
(n!)^{-\left(\frac{1+\alpha}{2}
-\varepsilon\right)},
\qquad n\ge N_\varepsilon.
\end{equation}
\end{theorem}

\begin{remark}[Comparison with the classical Picard principle]
\label{rem4.2}
{\rm(i)}
Consider the deterministic Picard map
\[
(\mathcal T f)(t)
=
x+\int_0^t b(r,f(r))dr,
\qquad t\in[0,T].
\]
Suppose that $b$ is continuous and globally Lipschitz
in space, uniformly in time, with Lipschitz constant $L$.
Writing
\[
\|f\|_{\mathrm{Lip}}
:=
\|f\|_\infty+
\sup_{0\le s<t\le T}
\frac{|f(t)-f(s)|}{t-s}.
\]
For $\varphi,\psi\in\operatorname{Lip}([0,T];\mathbb R^d)$,
repeated integration gives
\begin{equation}\label{4.8}
\|\mathcal T^n\varphi-\mathcal T^n\psi\|_{\mathrm{Lip}}\le \Big(1+\frac{n}{T}\Big)\frac{(L T)^n}{n!}
\|\varphi-\psi\|_{\mathrm{Lip}} \le
\frac{[L(T+1)]^n}{n!}
\|\varphi-\psi\|_{\mathrm{Lip}},
\qquad n\ge1.
\end{equation}

{\rm(ii)} Suppose that $b$ is measurable in time and, for some
$g\in L^1([0,T])$,
\[
|b(t,x)-b(t,y)|\le g(t)|x-y|,
\qquad
1+|b(t,0)|\le g(t),
\]
for almost every $t$ and all $x,y\in\mathbb R^d$.
Define
\[
w_g(s,t):=\int_s^t g(r)dr,
\qquad
\|f\|_g
:=
\|f\|_\infty+
\sup_{0\le s<t\le T}
\frac{|f(t)-f(s)|}{w_g(s,t)}.
\]
For continuous $\varphi$ and $\psi$ with finite
$\|\cdot\|_g$ norms, the same argument yields
\begin{equation}\label{4.9}
\|\mathcal T^n\varphi-\mathcal T^n\psi\|_g
\le
\frac{(1+w_g(0,T))^n}{n!}
\|\varphi-\psi\|_g,
\qquad n\ge1.
\end{equation}

{\rm(iii)}
Theorem~\ref{thm4.1} provides stochastic counterparts
of {\rm(i)} and {\rm(ii)} for spatially H\"older
continuous drifts. Brownian averaging supplies the
local linear estimates needed for the original
Picard iteration to satisfy the fractional-factorial
bound \eqref{4.4}.
The exponent $(1+\alpha)/2$ depends only on spatial
regularity and remains independent of $q$ within
the admissible range, while temporal integrability
affects the increment norm and the constants. As $\alpha\uparrow1$, this exponent approaches one,
recovering the classical factorial exponent.
At the level of regularity assumptions, the cases
in {\rm(i)} and {\rm(ii)} correspond to
$(\alpha,q)=(1,\infty)$ and $(1,1)$, respectively.
The latter is an endpoint of the critical boundary
$1+\alpha-2/q=0$.
These correspondences concern the factorial exponents;
Theorem~\ref{thm4.1} itself remains restricted
to the subcritical H\"older regime.
\end{remark}

The proof of Theorem \ref{thm4.1} is based on the following four lemmas.
\begin{lemma}[Admissible class and invariance]\label{lem4.3}
Let $m\in[2,\infty)$ satisfy \eqref{3.7}. Then $\mathbb X_m$ is a Banach space and
$\mathfrak A_R^{(m)}$ is closed in $\mathbb X_m$ for every $R>0$.
Moreover, $\mathfrak A_R^{(m)}$ is nonempty whenever $R\ge |x|$, and
there exists
$R_0=R_0(d,\alpha,q,T,m,x,L_{\alpha,q})\ge \max\{1,|x|\}$
such that \eqref{4.3} holds.
\end{lemma}
\begin{proof}
We first show that $(\mathbb X_m,\|\cdot\|_{\mathbb X_m})$ is a
Banach space. Let $\{\varphi^j\}_{j\ge1}$ be Cauchy in $\mathbb X_m$.
Then it is Cauchy in
$L^m(\Omega;\mathcal C([0,T];\mathbb R^d))$, which is complete.
Hence there exists an $\mathbb R^d$-valued continuous process
$\varphi$ such that
\[
\varphi^j\longrightarrow\varphi
\quad{\rm in} \quad
L^m(\Omega;\mathcal C([0,T];\mathbb R^d)), \quad {\rm as} \quad j\rightarrow\infty.
\]
After passing to a subsequence, the convergence is uniform on
$[0,T]$ almost surely. For each fixed $t$,
$\varphi_t^j\to\varphi_t$ in $L^m(\Omega)$, and every
$\varphi_t^j$ is $\mathcal F_t$-measurable. Therefore
$\varphi_t$ is $\mathcal F_t$-measurable, and hence $\varphi$ is
adapted.

\smallskip
It remains to verify convergence with respect to the weighted
H\"older seminorm. Given $\varepsilon>0$, choose $J$ such that
\[
[\varphi^j-\varphi^k]_{b,\alpha,q;m}<\varepsilon,
\qquad
j,k\ge J.
\]
Fix $j\ge J$ and $0\le s<t\le T$. Letting $k\to\infty$ and using
the $L^m(\Omega)$ convergence at the two time points, we obtain
\[
\|(\varphi_t^j-\varphi_t)-(\varphi_s^j-\varphi_s)\|_{L^m(\Omega)}
\le
\varepsilon
(t-s)^{\gamma_{\alpha,q}}
w_{b,\alpha,q}(s,t)^{\frac1q}.
\]
Taking the supremum over $0\le s<t\le T$ gives
\[
[\varphi^j-\varphi]_{b,\alpha,q;m}
\le
\varepsilon.
\]
Therefore $\varphi^j\to\varphi$ in $\mathbb X_m$, and
$\mathbb X_m$ is complete.

\smallskip
We next verify that the admissible class is nonempty and closed.
The constant process $\varphi_t\equiv x$ belongs to $\mathbb X_m$ and
satisfies
\[
\|\varphi\|_{\mathbb X_m}=|x| \quad {\rm and} \quad \mathcal K(\varphi)=0.
\]
Hence $\mathfrak A_R^{(m)}$ is nonempty whenever $R\ge|x|$.

\smallskip
Let $\varphi^j\in\mathfrak A_R^{(m)}$ and suppose that
$\varphi^j\to\varphi$ in $\mathbb X_m$. Then
$\varphi\in\mathbb X_m$ and
\[
\|\varphi\|_{\mathbb X_m}
=
\lim_{j\to\infty}
\|\varphi^j\|_{\mathbb X_m}
\le R.
\]
It remains to check the conditional fluctuation bound. Fix
$0\le s<t\le T$ and set
\[
Y_j:=\mathbb E^s\big|\varphi_t^j-\mathbb E^s\varphi_t^j\big|,
\qquad
Y:=\mathbb E^s\big|\varphi_t-\mathbb E^s\varphi_t\big|.
\]
By the contraction property of conditional expectation,
\[
\|Y_j-Y\|_{L^m(\Omega)}
\le
2\|\varphi_t^j-\varphi_t\|_{L^m(\Omega)}
\longrightarrow0, \quad {\rm as} \quad j\rightarrow\infty.
\]
Since
\[
Y_j
\le
R
(t-s)^{1+\frac{\alpha}{2}-\frac1q}
w_{b,\alpha,q}(s,t)^{\frac1q},
\qquad\mathbb P{\rm-a.s.},
\]
there exists a subsequence which converges almost surely to $Y$. Therefore
\[
Y
\le
R
(t-s)^{1+\frac{\alpha}{2}-\frac1q}
w_{b,\alpha,q}(s,t)^{\frac1q}
\qquad \mathbb P{\rm-a.s.}
\]
Thus $\mathcal K(\varphi)\le R$, and consequently
$\mathfrak A_R^{(m)}$ is closed in $\mathbb X_m$.

\smallskip
We now study the action of the Picard map. Let
$\varphi\in\mathbb X_m$. Since $\varphi$ and $B$ are continuous and
adapted, they are progressively measurable. Hence 
\[
(r,\omega)
\longmapsto
b(r,B_r(\omega)+\varphi_r(\omega))
\]
is progressively measurable. Moreover, $\ell\in L^1(0,T)$ and,
pathwise, $\sup_{r\le T}|B_r+\varphi_r|<\infty$.
It follows from \eqref{3.1} that
\[
\int_0^T
|b(r,B_r+\varphi_r)|dr
<\infty,
\qquad \mathbb P{\rm-a.s.}
\]
Therefore $\mathcal P\varphi$ is well defined and has continuous
adapted paths.

\smallskip
By \eqref{3.1}, Minkowski's inequality, and monotonicity of moments, it follows that
\begin{equation}\label{4.10}
\begin{split}
\|\mathcal P\varphi\|_
{L^m(\Omega;\mathcal C([0,T];\mathbb R^d))}
&\le |x|+\int_0^T\ell(r)\left[1+
\bigl(\mathbb E|B_r+\varphi_r|^{\alpha m}\bigr)^{\frac1m}
\right]dr\\&\le|x|+\int_0^T\ell(r)\left[1+
\|B_r+\varphi_r\|_{L^m(\Omega)}^{\alpha}
\right]dr \\
&\le C\left(1+\|\varphi\|_{L^m(\Omega;\mathcal C([0,T];\mathbb R^d))}^{\alpha}
\right).
\end{split}
\end{equation}

For $0\le s<t\le T$, the same argument gives
\[
\begin{split}
\|(\mathcal P\varphi)_t-(\mathcal P\varphi)_s\|_{L^m(\Omega)}
&\le
C
\left(
1+
\|\varphi\|_
{L^m(\Omega;\mathcal C([0,T];\mathbb R^d))}^{\alpha}
\right)
\int_s^t\ell(r)dr
\\
&\le
C
\left(
1+\|\varphi\|_{\mathbb X_m}^{\alpha}
\right)
(t-s)^{1-\frac1q}
w_{b,\alpha,q}(s,t)^{\frac1q}.
\end{split}
\]
Since $1-1/q-\gamma_{\alpha,q}
=(1-\alpha)/2$, we obtain
\begin{equation}\label{4.11}
[\mathcal P\varphi]_{b,\alpha,q;m}
\le
CT^{\frac{1-\alpha}{2}}
\left(
1+\|\varphi\|_{\mathbb X_m}^{\alpha}
\right).
\end{equation}
Combining \eqref{4.10} and \eqref{4.11}, we conclude that
$\mathcal P\varphi\in\mathbb X_m$ and
\begin{equation}\label{4.12}
\|\mathcal P\varphi\|_{\mathbb X_m}
\le
C
\left(
1+\|\varphi\|_{\mathbb X_m}^{\alpha}
\right).
\end{equation}

\smallskip
We next estimate the conditional fluctuation of
$\mathcal P\varphi$. Fix $0\le s<t\le T$ and define the
$\mathcal F_s$-measurable random variable
\[
\widetilde\varphi_t
:=
x
+
\int_0^s b(r,B_r+\varphi_r)dr
+
\int_s^t
b(r,B_s+\mathbb E^s\varphi_r)dr.
\]
For any process $\eta$ with an integrable path supremum, write
\[
F_s^\eta(r):=\mathbb E^s|\eta_r-\mathbb E^s\eta_r|
\quad  {\rm for} \quad r\ge s.
\]
The two integrals over $[0,s]$ cancel when subtracting
$\widetilde\varphi_t$ from $(\mathcal P\varphi)_t$. Using \eqref{3.5}
with $p=1$, spatial H\"older continuity and conditional Jensen's
inequality, we obtain
\begin{equation}\label{4.13}
\begin{split}
 F_s^{\mathcal P\varphi}(t)
 &\le 2\mathbb E^s\left|\int_s^t
 [b(r,B_r+\varphi_r)-b(r,B_s+\mathbb E^s\varphi_r)] dr\right|\\
 &\le C\int_s^t\ell(r)
       \left[(r-s)^{\frac\alpha2}+(F_s^\varphi(r))^\alpha\right] dr,
\end{split}
\end{equation}
where in the second inequality we have used
\[
\mathbb E^s|B_r-B_s|^\alpha=C(d,\alpha)(r-s)^{\frac\alpha2}\quad
{\rm and} \quad \mathbb E^s|\varphi_r-\mathbb E^s\varphi_r|^\alpha
\le(F_s^\varphi(r))^\alpha.
\]

The time integral in the first term is bounded by $(t-s)^{\alpha/2}
\int_s^t\ell(r) dr$. The estimate following \eqref{3.3} thus gives
\begin{equation}\label{4.14}
\int_s^t
\ell(r)(r-s)^{\frac\alpha2}dr
\le
C
(t-s)^{1+\frac\alpha2-\frac1q}
w_{b,\alpha,q}(s,t)^{\frac1q}.
\end{equation}
For $\mathcal K(\varphi)<\infty$, its definition and
$1+\alpha/2-1/q=1/2+\gamma_{\alpha,q}$ imply
\begin{equation}\label{4.15}
\begin{split}
 \int_s^t\ell(r)(F_s^\varphi(r))^\alpha dr
 &\le \mathcal K(\varphi)^\alpha
       T^{\alpha\gamma_{\alpha,q}}w_{b,\alpha,q}(0,T)^{\frac\alpha q}
       \int_s^t\ell(r)(r-s)^{\frac\alpha2} dr .
\end{split}
\end{equation}
Combining \eqref{4.13}--\eqref{4.15} and taking the essential
supremum and then the supremum over $s<t$ yields
\begin{equation}\label{4.16}
\mathcal K(\mathcal P\varphi)
\le
C
\left(
1+\mathcal K(\varphi)^\alpha
\right).
\end{equation}

We now choose an invariant admissible class.
Let $\varphi\in\mathfrak A_R^{(m)}$. By \eqref{4.12} and \eqref{4.16},
\[
\|\mathcal P\varphi\|_{\mathbb X_m}
\le
C_1(1+R^\alpha),
\qquad
\mathcal K(\mathcal P\varphi)
\le
C_2(1+R^\alpha).
\]
Since $\alpha<1$, there exists
$R_0=R_0(d,\alpha,q,T,m,x,L_{\alpha,q})
\ge \max\{1, |x|\}$ such that
\[
C_1(1+R_0^\alpha)\le R_0,
\qquad
C_2(1+R_0^\alpha)\le R_0.
\]
Thus \eqref{4.3} holds.
Since $\mathfrak A_{R_0}^{(m)}$ is nonempty and closed in
$\mathbb X_m$, the proof is complete.
\end{proof}

The preceding lemma provides an invariant admissible class on which
the reduced Picard map is well defined. To apply the abstract Picard
principle, it remains to establish a suitable local estimate for the
difference of two Picard trajectories. This is the content of the
next lemma.
\begin{lemma}[Local stochastic linearization]\label{lem4.4}
Let $I=[S_0,T_0]\subset[0,T]$, $R>0$, and let $\gamma_{\alpha,q}$ be given by \eqref{3.6}. Then there exists
$C_R=C_R(d,\alpha,q,T,m,L_{\alpha,q},R)\ge1$ such that, for all
$\varphi,\psi\in\mathfrak A_R^{(m)}$,
\begin{equation}\label{4.17}
[\mathcal P\varphi-\mathcal P\psi]_{b,\alpha,q;I,m}
\le
C_R
\left[
\|\varphi_{S_0}-\psi_{S_0}\|_{L^m(\Omega)}
+
(T_0-S_0)^{\gamma_{\alpha,q}}
 w_{b,\alpha,q}(S_0,T_0)^{\frac1q}
[\varphi-\psi]_{b,\alpha,q;I,m}
\right].
\end{equation}
\end{lemma}
\begin{proof}
For brevity in this proof, set
\begin{equation}\label{4.18}
M_I
:=
\|\varphi_{S_0}-\psi_{S_0}\|_{L^m(\Omega)}
+
(T_0-S_0)^{\gamma_{\alpha,q}}
w_{b,\alpha,q}(S_0,T_0)^{\frac1q}
[\varphi-\psi]_{b,\alpha,q;[S_0,T_0],m}.
\end{equation}
Then
\[
\sup_{r\in[S_0,T_0]}\|\varphi_r-\psi_r\|_{L^m(\Omega)}
\le M_I.
\]

For $(s,t)\in\overline{[S_0,T_0]}^2_\le$, set
$\tau_{s,t}:=s-(t-s)$. For $\varphi,\psi\in\mathfrak A_R^{(m)}$, define
\[
\begin{split}
A_{s,t}^{\varphi,\psi}
:=
\mathbb{E}^{\tau_{s,t}}\int_s^t
\Big[
b\bigl(r,B_r+\mathbb{E}^{\tau_{s,t}}\varphi_r\bigr)-
 b\bigl(r,B_r+\mathbb{E}^{\tau_{s,t}}\psi_r\bigr)
\Big]dr.
\end{split}
\]
Set $A_{s,t}^{\varphi,\psi}=0$ on the other ordered pairs; these
values are not used in the shifted sums.
Conditionally on $\mathcal{F}_{\tau_{s,t}}$, the random variables
$\mathbb{E}^{\tau_{s,t}}\varphi_r$ and $\mathbb{E}^{\tau_{s,t}}\psi_r$ are fixed, while the
remaining randomness comes from $B_r-B_{\tau_{s,t}}$. Hence the Markov property
of Brownian motion yields
\[
\begin{split}
A_{s,t}^{\varphi,\psi}
=
\int_s^t
\Big[
P_{r-\tau_{s,t}}b
\bigl(r,B_{\tau_{s,t}}+\mathbb{E}^{\tau_{s,t}}\varphi_r\bigr)
-
P_{r-\tau_{s,t}}b
\bigl(r,B_{\tau_{s,t}}+\mathbb{E}^{\tau_{s,t}}\psi_r\bigr)
\Big]dr.
\end{split}
\]
By the mean value theorem, Lemma~\ref{lem3.1} and conditional
Jensen's inequality,
\[
\begin{split}
\|A_{s,t}^{\varphi,\psi}\|_{L^m(\Omega)}
\le
\int_s^t
\|\nabla P_{r-\tau_{s,t}}b(r,\cdot)\|_\infty
\|\mathbb{E}^{\tau_{s,t}}(\varphi_r-\psi_r)\|_{L^m(\Omega)}dr
\le
C M_I\int_s^t
\ell(r)(r-\tau_{s,t})^{\frac{\alpha-1}{2}}dr.
\end{split}
\]
For $r\in[s,t]$ we have $t-s\le r-\tau_{s,t}\le2(t-s)$. Since
$(\alpha-1)/2<0$, we have
\[
(r-\tau_{s,t})^{\frac{\alpha-1}{2}}\le (t-s)^{\frac{\alpha-1}{2}}.
\]

Using the time-integral estimate following \eqref{3.3} and
$(\alpha-1)/2+1-1/q=\gamma_{\alpha,q}$, we obtain
\begin{equation}\label{4.19}
\|A_{s,t}^{\varphi,\psi}\|_{L^m(\Omega)}
\le
C M_I(t-s)^{\gamma_{\alpha,q}} w_{b,\alpha,q}(s,t)^{\frac1q}.
\end{equation}

We next estimate the three-point increment. Set $u=(s+t)/2$ and ${\bar\tau}_{s,t}=s-(t-s)/2$. Then
\[	\begin{split}
\mathbb{E}^{\tau_{s,t}}\delta A_{s,u,t}^{\varphi,\psi}
&={\mathbb E}^{\tau_{s,t}}\int_{s}^{u}[b(r,B_r+{\mathbb E}^{\tau_{s,t}}\varphi_r)-b(r,B_r+{\mathbb E}^{\tau_{s,t}}\psi_r)-b(r,B_r+{\mathbb E}^{{\bar\tau}_{s,t}}
		\varphi_r)\\&\quad +b(r,B_r+{\mathbb E}^{{\bar\tau}_{s,t}}\psi_r)]dr+
		{\mathbb E}^{\tau_{s,t}}\int_{u}^{t}[b(r,B_r+{\mathbb E}^{\tau_{s,t}}\varphi_r)-b(r,B_r+{\mathbb E}^{\tau_{s,t}}\psi_r)\\&\quad -b(r,B_r+{\mathbb E}^{s}
		\varphi_r)+b(r,B_r+{\mathbb E}^{s}\psi_r)]dr
		=: I_1+I_2.
	\end{split}\]
By the tower property, we have
\begin{equation}\label{4.20}
\begin{split}
I_1
&=
\mathbb{E}^{\tau_{s,t}}\int_s^u
\Big[P_{r-{\bar\tau}_{s,t}}b
\bigl(r,B_{{\bar\tau}_{s,t}}+\mathbb{E}^{\tau_{s,t}}\varphi_r\bigr)
-
P_{r-{\bar\tau}_{s,t}}b
\bigl(r,B_{{\bar\tau}_{s,t}}+\mathbb{E}^{\tau_{s,t}}\psi_r\bigr)
\\
&\qquad\quad-
P_{r-{\bar\tau}_{s,t}}b
\bigl(r,B_{{\bar\tau}_{s,t}}+\mathbb{E}^{{\bar\tau}_{s,t}}\varphi_r\bigr)
+
P_{r-{\bar\tau}_{s,t}}b
\bigl(r,B_{{\bar\tau}_{s,t}}+\mathbb{E}^{{\bar\tau}_{s,t}}\psi_r\bigr)
\Big]dr.
\end{split}
\end{equation}

Applying Lemma~\ref{lem3.2} to
$f=P_{r-{\bar\tau}_{s,t}}b(r,\cdot)$ in \eqref{4.20}, and with the help of Lemma~\ref{lem3.1}, one gets
\begin{equation}\label{4.21}
\begin{aligned}
\|I_1\|_{L^m(\Omega)}&\le C\int_s^u\ell(r)(r-{\bar\tau}_{s,t})^{\frac{\alpha-1}{2}}
\left\|\mathbb{E}^{\tau_{s,t}}(\varphi_r-\psi_r)-\mathbb{E}^{{\bar\tau}_{s,t}}(\varphi_r-\psi_r)
\right\|_{L^m(\Omega)}dr\\ &\quad+C\int_s^u\ell(r)(r-{\bar\tau}_{s,t})^{\frac{\alpha-2}{2}}
\|\mathbb{E}^{\tau_{s,t}}(\varphi_r-\psi_r)\|_{L^m(\Omega)}\\ &\qquad\times
\bigg(\left\|\mathbb{E}^{\tau_{s,t}}\left|\mathbb{E}^{{\bar\tau}_{s,t}}\varphi_r-\mathbb{E}^{\tau_{s,t}}\varphi_r\right|
\right\|_{L^\infty}+\|\mathbb{E}^{\tau_{s,t}}\left|\mathbb{E}^{{\bar\tau}_{s,t}}\psi_r-\mathbb{E}^{\tau_{s,t}}\psi_r
\right|\|_{L^\infty}\bigg)dr.
\end{aligned}
\end{equation}
Since $\varphi_{\tau_{s,t}}-\psi_{\tau_{s,t}}$ is $\mathcal{F}_{\tau_{s,t}}$-measurable and
$\mathcal{F}_{\tau_{s,t}}\subset\mathcal{F}_{{\bar\tau}_{s,t}}$,
\begin{equation}\label{4.22}
\begin{aligned}
\left\|
\mathbb{E}^{\tau_{s,t}}(\varphi_r-\psi_r)-\mathbb{E}^{{\bar\tau}_{s,t}}(\varphi_r-\psi_r)
\right\|_{L^m(\Omega)}
&\le
2\|(\varphi_r-\psi_r)-(\varphi_{\tau_{s,t}}-\psi_{\tau_{s,t}})\|_{L^m(\Omega)}
\\
&\le
2[\varphi-\psi]_{b,\alpha,q;[S_0,T_0],m}
(r-\tau_{s,t})^{\gamma_{\alpha,q}}
w_{b,\alpha,q}(\tau_{s,t},r)^{\frac1q}.
\end{aligned}
\end{equation}
Moreover,
\begin{equation}\label{4.23}
\|\mathbb{E}^{\tau_{s,t}}(\varphi_r-\psi_r)\|_{L^m(\Omega)}
\le M_I.
\end{equation}
For $\xi\in\{\varphi,\psi\}$, the tower property gives
\[
\mathbb{E}^{\tau_{s,t}}
\left|
\mathbb{E}^{{\bar\tau}_{s,t}}\xi_r-\mathbb{E}^{\tau_{s,t}}\xi_r
\right|
\le
\mathbb{E}^{\tau_{s,t}}
\left|
\xi_r-\mathbb{E}^{\tau_{s,t}}\xi_r
\right|.
\]
Since $\xi\in\mathfrak A_R^{(m)}$,
\begin{equation}\label{4.24}
\left\|
\mathbb{E}^{\tau_{s,t}}
\left|
\mathbb{E}^{{\bar\tau}_{s,t}}\xi_r-\mathbb{E}^{\tau_{s,t}}\xi_r
\right|
\right\|_{L^\infty}
\le
R(r-\tau_{s,t})^{1+\frac{\alpha}{2}-\frac1q} w_{b,\alpha,q}(\tau_{s,t},r)^{\frac1q}.
\end{equation}

For $r\in[s,u]$,
\[
t-s\le r-\tau_{s,t}\le\tfrac32(t-s),
\qquad
\tfrac12(t-s)\le r-{\bar\tau}_{s,t}\le t-s.
\]
Using \eqref{4.22} and H\"older's inequality in time, the
first term in the right-hand side of \eqref{4.21} is bounded by
\[
\begin{aligned}
& C[\varphi-\psi]_{b,\alpha,q;[S_0,T_0],m}
 (t-s)^{\frac{\alpha-1}{2}+\gamma_{\alpha,q}}w_{b,\alpha,q}(\tau_{s,t},t)^{\frac1q}
\int_s^u\ell(r)dr
\\
&\le
C[\varphi-\psi]_{b,\alpha,q;[S_0,T_0],m}
 (t-s)^{\frac{\alpha-1}{2}+\gamma_{\alpha,q}+1-\frac1q}w_{b,\alpha,q}(\tau_{s,t},t)^{\frac{2}{q}}
\\
&=
C[\varphi-\psi]_{b,\alpha,q;[S_0,T_0],m}
(t-s)^{2\gamma_{\alpha,q}}w_{b,\alpha,q}(\tau_{s,t},t)^{\frac{2}{q}}.
\end{aligned}
\]
Similarly, \eqref{4.23} and
\eqref{4.24} show that the second term is at most
\[
\begin{aligned}
& C_R M_I (t-s)^{\frac{\alpha-2}{2}+\left(1+\frac{\alpha}{2}-\frac1q\right)}w_{b,\alpha,q}(\tau_{s,t},t)^{\frac1q}
\int_s^u\ell(r)dr
\\
&\le
C_R M_I (t-s)^{\frac{\alpha-2}{2}+\left(1+\frac{\alpha}{2}-\frac1q\right)+1-\frac1q}w_{b,\alpha,q}(\tau_{s,t},t)^{\frac{2}{q}}
=
C_R M_I (t-s)^{2\gamma_{\alpha,q}}w_{b,\alpha,q}(\tau_{s,t},t)^{\frac{2}{q}}.
\end{aligned}
\]

For $q=\infty$, the same computations are read with
\[
w_{b,\alpha,q}(\tau_{s,t},t)^{\frac1q}=1\quad {\rm and} \quad \int_s^u\ell(r)dr\le L_{\alpha,\infty}(t-s).
\]
Hence
\[
\|I_1\|_{L^m(\Omega)}
\le
C_R\bigl(M_I+[\varphi-\psi]_{b,\alpha,q;[S_0,T_0],m}\bigr)
(t-s)^{2\gamma_{\alpha,q}}w_{b,\alpha,q}(\tau_{s,t},t)^{\frac{2}{q}}.
\]
The same estimate holds for $I_2$, and therefore
\begin{equation}\label{4.25}
\left\|
\mathbb{E}^{\tau_{s,t}}
\delta A_{s,u,t}^{\varphi,\psi}
\right\|_{L^m(\Omega)}
\le
C_R\bigl(M_I+[\varphi-\psi]_{b,\alpha,q;[S_0,T_0],m}\bigr)
(t-s)^{2\gamma_{\alpha,q}}w_{b,\alpha,q}(\tau_{s,t},t)^{\frac{2}{q}}.
\end{equation}

It remains to identify the sewn process. Set
\[
\mathcal A_t
:=
(\mathcal P\varphi)_t-(\mathcal P\psi)_t
=
\int_0^t
\big[
 b(r,B_r+\varphi_r)-b(r,B_r+\psi_r)
\big]dr.
\]
Fix $s<t$ and let
$t_i=s+i(t-s)/k$, $i=0,1,\ldots,k$. Set
\[
G_r
:=
 b(r,B_r+\varphi_r)-b(r,B_r+\psi_r)
\]
and, for $i\ge1$,
\[
\widetilde G_r^{i}
:=
 b\bigl(r,B_r+\mathbb{E}^{t_{i-1}}\varphi_r\bigr)
-
 b\bigl(r,B_r+\mathbb{E}^{t_{i-1}}\psi_r\bigr).
\]
Then
\[
A_{t_i,t_{i+1}}^{\varphi,\psi}
=
\mathbb{E}^{t_{i-1}}
\int_{t_i}^{t_{i+1}}\widetilde G_r^{i}dr.
\]
By the H\"older continuity of $b$, conditional Jensen's inequality, and
\[
\mathcal K(\varphi)+\mathcal K(\psi)\le2R,
\]
one gets
\[
\mathbb{E}|G_r-\widetilde G_r^{i}|
\le
C_R\ell(r)
(r-t_{i-1})^{\alpha\left(1+\frac{\alpha}{2}-\frac1q\right)}
 w_{b,\alpha,q}(t_{i-1},r)^{\frac{\alpha}{q}}.
\]
Thus
\[
\sum_{i=1}^{k-1}
\int_{t_i}^{t_{i+1}}
\mathbb{E}|G_r-\widetilde G_r^{i}|dr
\le
C_R\Big(\frac{t-s}{k}\Big)^{\alpha\left(1+\frac{\alpha}{2}-\frac1q\right)}
 w_{b,\alpha,q}(0,T)^{\frac{\alpha}{q}}
\int_s^t\ell(r)dr
\longrightarrow0, \quad {\rm as} \quad k\rightarrow \infty.
\]

Next define the $\mathcal{F}_{t_{i-1}}$-measurable random variable
\[
\overline G_r^{i}
:=
 b\bigl(r,B_{t_{i-1}}+\mathbb{E}^{t_{i-1}}\varphi_r\bigr)
-
 b\bigl(r,B_{t_{i-1}}+\mathbb{E}^{t_{i-1}}\psi_r\bigr).
\]
Then
\[
\mathbb{E}
\left|
\widetilde G_r^{i}
-\mathbb{E}^{t_{i-1}}\widetilde G_r^{i}
\right|
\le
2\mathbb{E}|\widetilde G_r^{i}-\overline G_r^{i}|
\le
C\ell(r)(r-t_{i-1})^{\frac{\alpha}{2}}.
\]
Hence
\[
\sum_{i=1}^{k-1}
\int_{t_i}^{t_{i+1}}
\mathbb{E}
\left|
\widetilde G_r^{i}
-\mathbb{E}^{t_{i-1}}\widetilde G_r^{i}
\right|dr
\le
C\Big(\frac{t-s}{k}\Big)^{\frac{\alpha}{2}}
\int_s^t\ell(r)dr
\longrightarrow0, \quad {\rm as} \quad k\rightarrow \infty.
\]

For the first omitted interval, the H\"older continuity of $b$ gives
\[
\mathbb{E}|G_r|
\le
\ell(r)\mathbb{E}|\varphi_r-\psi_r|^\alpha
\le
\ell(r)\|\varphi_r-\psi_r\|_{L^m(\Omega)}^{\alpha}
\le
C_R\ell(r).
\]
By absolute continuity of the Lebesgue integral, we obtain
\[
\mathbb{E}\int_s^{t_1}|G_r|dr
\le
C_R\int_s^{t_1}\ell(r)dr
\longrightarrow0,  \quad {\rm as} \quad k\rightarrow \infty.
\]
Consequently,
\begin{equation}\label{4.26}
\mathcal A_t-\mathcal A_s
-
\sum_{i=1}^{k-1}
A_{t_i,t_{i+1}}^{\varphi,\psi}
\longrightarrow0
\qquad{\rm in} \ \ L^1(\Omega),  \quad {\rm as} \quad k\rightarrow \infty.
\end{equation}

Taking
\[
\gamma_1=\gamma_{\alpha,q}, \quad \kappa_1=1/q, \quad
\gamma_2=2\gamma_{\alpha,q} \quad {\rm and} \quad \kappa_2=2/q
\]
in Lemma~\ref{lem3.3},
both strict exponent conditions follow from
$\gamma_{\alpha,q}+1/q=(1+\alpha)/2>1/2$, and
applying that lemma to
\eqref{4.19}, \eqref{4.25} and
\eqref{4.26}, for every $(s,t)\in [S_0,T_0]^2_{\le}$, we obtain
\[
\begin{aligned}
\|\mathcal A_t-\mathcal A_s\|_{L^m(\Omega)}
&\le
C M_I(t-s)^{\gamma_{\alpha,q}} w_{b,\alpha,q}(s,t)^{\frac1q}
\\
&\quad+
C_R\bigl(M_I+[\varphi-\psi]_{b,\alpha,q;[S_0,T_0],m}\bigr)
(t-s)^{2\gamma_{\alpha,q}}w_{b,\alpha,q}(s,t)^{\frac{2}{q}}.
\end{aligned}
\]
Dividing by $(t-s)^{\gamma_{\alpha,q}} w_{b,\alpha,q}(s,t)^{1/q}$ and using
\[
(t-s)^{\gamma_{\alpha,q}} w_{b,\alpha,q}(s,t)^{\frac1q}
\le
(T_0-S_0)^{\gamma_{\alpha,q}}
w_{b,\alpha,q}(S_0,T_0)^{\frac1q},
\]
we arrive at
\[
\begin{split}
[\mathcal P\varphi-\mathcal P\psi]_{b,\alpha,q;[S_0,T_0],m}
\le C M_I+C_R(T_0-S_0)^{\gamma_{\alpha,q}}
w_{b,\alpha,q}(S_0,T_0)^{\frac1q}
\bigl(M_I+[\varphi-\psi]_{b,\alpha,q;[S_0,T_0],m}\bigr).
\end{split}
\]
Recalling \eqref{4.18} and observing that
\[
(T_0-S_0)^{\gamma_{\alpha,q}} w_{b,\alpha,q}(S_0,T_0)^{\frac1q}
\le
T^{\gamma_{\alpha,q}} w_{b,\alpha,q}(0,T)^{\frac1q},
\]
we can absorb all fixed powers of $(T_0-S_0)^{\gamma_{\alpha,q}} w_{b,\alpha,q}(S_0,T_0)^{1/q}$ into the constant. This
proves \eqref{4.17}.
\end{proof}

The local estimate in Lemma~\ref{lem4.4} is formulated on a single
subinterval. To verify the abstract Picard principle, we also need to
recover the global seminorm from the corresponding local seminorms
along a partition. The following elementary estimate provides the
globalization.
\begin{lemma}[Globalization estimate]\label{lem4.5}
Let $0=t_0<t_1<\cdots<t_N=T$ be a partition. Then every continuous
process $\varphi$ satisfies
\begin{equation}\label{4.27}
[\varphi]_{b,\alpha,q;m}
\le
N^{\frac{1-\alpha}{2}}
\max_{0\le i\le N-1}
[\varphi]_{b,\alpha,q;[t_i,t_{i+1}],m}.
\end{equation}
\end{lemma}

\begin{proof}
Let
\[
H_*:=
\max_{0\le i\le N-1}
[\varphi]_{b,\alpha,q;[t_i,t_{i+1}],m}.
\]
Fix $0\le s<t\le T$. Split $[s,t]$ at the partition points it contains:
$s=a_0<a_1<\cdots<a_J=t$, $J\le N,$
so that each $[a_{j-1},a_j]$ is contained in one partition interval.
Then
\[
\|\varphi_t-\varphi_s\|_{L^m(\Omega)}
\le
H_*
\sum_{j=1}^J
(a_j-a_{j-1})^{\gamma_{\alpha,q}}
 w_{b,\alpha,q}(a_{j-1},a_j)^{\frac1q}.
\]
The generalized H\"older inequality yields
\[
\begin{split}
\sum_{j=1}^J
(a_j-a_{j-1})^{\gamma_{\alpha,q}}
 w_{b,\alpha,q}(a_{j-1},a_j)^{\frac1q} &\le
J^{1-\frac{1+\alpha}{2}}
\bigg(\sum_{j=1}^J(a_j-a_{j-1})\bigg)^{\gamma_{\alpha,q}}
\bigg(\sum_{j=1}^Jw_{b,\alpha,q}(a_{j-1},a_j)\bigg)^{\frac1q}
\\
&=
J^{\frac{1-\alpha}{2}}
(t-s)^{\gamma_{\alpha,q}} w_{b,\alpha,q}(s,t)^{\frac1q}.
\end{split}
\]
When $q=\infty$, the same argument reduces to
\[
\sum_j(a_j-a_{j-1})^{\frac{1+\alpha}{2}}
\le
J^{\frac{1-\alpha}{2}}
(t-s)^{\frac{1+\alpha}{2}}.
\]
Taking the supremum over $s<t$ proves \eqref{4.27}.
\end{proof}

The preceding lemmas provide the estimates needed for the Picard
construction on the admissible class. To establish uniqueness
among arbitrary strong solutions, we next show that the reduced
process associated with every solution belongs to a deterministic
admissible class.

\begin{lemma}[Admissibility of solutions]\label{lem4.6}
Assume \eqref{4.1}, and let $m\in[2,\infty)$ satisfy
\eqref{3.7}. There exists a deterministic constant
$R=R(d,\alpha,q,T,m,x,L_{\alpha,q})$ such that, for every
continuous adapted solution $X$ of \eqref{1.2}, the reduced
process $\varphi:=X-B$ belongs to $\mathfrak A_R^{(m)}$.
\end{lemma}

\begin{proof}
Let $X$ be such a solution and set $\varphi:=X-B$. Then
\begin{equation}\label{4.28}
\varphi_t
=
x+\int_0^t b(r,B_r+\varphi_r) dr.
\end{equation}
Write $B^*:=\sup_{0\le t\le T}|B_t|$ and
$S:=\sup_{0\le t\le T}|\varphi_t|$. By continuity, $S<\infty$
almost surely. The growth bound \eqref{3.1} gives
\[
S
\le
|x|+C\|\ell\|_{L^1(0,T)}
\bigl(1+(B^*)^\alpha+S^\alpha\bigr)
\le
C\bigl(1+(B^*)^\alpha\bigr)+CS^\alpha.
\]
For nonnegative $y,A,c$, the elementary implication
\begin{equation}\label{4.29}
y\le A+cy^\alpha
\quad\Longrightarrow\quad
y\le 2A+(2c)^{\frac1{1-\alpha}}
\end{equation}
and the Brownian maximal moment estimate yield
\begin{equation}\label{4.30}
S\le C\bigl(1+(B^*)^\alpha\bigr),
\qquad
\|S\|_{L^p(\Omega)}\le C_p,
\qquad p\in[1,\infty).
\end{equation}
These constants are independent of the choice of solution.

\smallskip
By \eqref{4.28}, the growth bound and \eqref{4.30},
\begin{equation}\label{4.31}
\begin{split}
\|\varphi_t-\varphi_s\|_{L^m(\Omega)}
\le C\int_s^t\ell(r)dr\le
C(t-s)^{1-\frac1q}
w_{b,\alpha,q}(s,t)^{\frac1q}.
\end{split}
\end{equation}
The last step uses the time-integral estimate following \eqref{3.3}.
Since
$1-1/q=\gamma_{\alpha,q}+(1-\alpha)/2$,
\eqref{4.30} and \eqref{4.31} imply
\begin{equation}\label{4.32}
\|\varphi\|_{\mathbb X_m}\le C_1,
\end{equation}
where $C_1$ is deterministic and depends only on
$d,\alpha,q,T,m,x$ and $L_{\alpha,q}$.

\smallskip
Fix $s\in[0,T)$ and write $F_s(t)=F_s^\varphi(t)$ as in \eqref{4.13}.
Since $\varphi$ has continuous paths and an integrable path supremum,
conditional dominated convergence allows us to choose continuous
versions of $t\mapsto\mathbb E^s\varphi_t$ and $t\mapsto F_s(t)$.
For these versions,
\[
 M_s(h):=\sup_{s\le t\le s+h}F_s(t)\le2\mathbb E^s S<\infty,\quad 0<h\le T-s, \quad\mathbb{P}{\rm-a.s.}
\]
By \eqref{4.28}, $\mathcal P\varphi=\varphi$, so \eqref{4.13} gives
\begin{equation}\label{4.33}
 F_s(t)\le C\int_s^t\ell(r)\left[(r-s)^{\alpha/2}+F_s(r)^\alpha\right] dr.
\end{equation}

Taking the supremum in \eqref{4.33} over
$t\in[s,s+h]$ and applying H\"older's inequality
in time gives
\begin{equation}\label{4.34}
M_s(h)
\le
C h^{1+\frac\alpha2-\frac1q}
w_{b,\alpha,q}(s,s+h)^{\frac1q}+
C h^{1-\frac1q}
w_{b,\alpha,q}(s,s+h)^{\frac1q}M_s(h)^\alpha,
\quad\mathbb{P}{\rm-a.s.}
\end{equation}
For $q=\infty$, the same estimate follows from the
$L^\infty$ bound on $\ell$.
Since $M_s(h)$ is finite almost surely, we may apply
\eqref{4.29} to \eqref{4.34} pathwise and obtain
\begin{equation}\label{4.35}
\begin{split}
M_s(h)
\le
C h^{1+\frac\alpha2-\frac1q}
w_{b,\alpha,q}(s,s+h)^{\frac1q}+
C h^{\frac{1-\frac1q}{1-\alpha}}
w_{b,\alpha,q}(s,s+h)^{\frac1{q(1-\alpha)}}.
\end{split}
\end{equation}
The condition \eqref{4.1} implies
\begin{equation}\label{4.36}
\frac{1-1/q}{1-\alpha}
-\left(1+\frac\alpha2-\frac1q\right)
=
\frac{\alpha\gamma_{\alpha,q}}{1-\alpha}>0.
\end{equation}
Moreover, for $q<\infty$,
\[
w_{b,\alpha,q}(s,s+h)^{\frac1{q(1-\alpha)}}
\le
w_{b,\alpha,q}(0,T)^{\frac{\alpha}{q(1-\alpha)}}
w_{b,\alpha,q}(s,s+h)^{\frac1q}.
\]
For $q=\infty$, both control factors in
\eqref{4.35} are interpreted as one.
Using $h\le T$ and \eqref{4.36}, the second term in
\eqref{4.35} is therefore bounded by a constant
multiple of the first. Consequently,
\begin{equation}\label{4.37}
M_s(h)
\le
C_2 h^{1+\frac\alpha2-\frac1q}
w_{b,\alpha,q}(s,s+h)^{\frac1q},
\qquad
\mathcal K(\varphi)\le C_2.
\end{equation}
The deterministic constant $C_2$ is independent of
$s$, $h$ and the choice of solution. By choosing
$R:=\max\{1,|x|,C_1,C_2\}$, we obtain $\varphi\in\mathfrak A_R^{(m)}$.
\end{proof}

We are now in a position to prove Theorem~\ref{thm4.1}.
\begin{proof}
{\rm(i)} By Lemma~\ref{lem4.3} and the bounds \eqref{4.12}
and \eqref{4.16}, $\mathfrak A_{R_0}^{(m)}$ is nonempty, closed and
invariant for every sufficiently large $R_0$. Choose such an
$R_0\ge \max\{1,|x|\}$ at least as large as the deterministic radius
in Lemma~\ref{lem4.6}. Apply Theorem~\ref{thm2.1} with
\[
\mathbb B_m=\mathbb X_m,
\qquad
\mathfrak A=\mathfrak A_{R_0}^{(m)},
\qquad
\mathcal T=\mathcal P.
\]
The global and local seminorms in the abstract theorem
are taken to be
\[
[\varphi]_{\mathbb B_m}
=
[\varphi]_{b,\alpha,q;m},
\qquad
[\varphi]_I
=
[\varphi]_{b,\alpha,q;I,m},
\]
respectively.
We verify assumptions {\rm($A_1$)--($A_4$)} below.

\smallskip
Recall from \eqref{4.2} that
\[
(\mathcal P\varphi)_t
=
x+\int_0^t b(r,B_r+\varphi_r)dr,
\qquad
\varphi\in\mathfrak A_{R_0}^{(m)}.
\]
In particular, $(\mathcal P\varphi)_0=x$ for every
$\varphi\in\mathfrak A_{R_0}^{(m)}$, which verifies
{\rm($A_1$)}.

\smallskip
To verify {\rm($A_2$)}, fix an integer $N\ge1$.
Since $t\mapsto w_{b,\alpha,q}(0,t)$ is continuous
and strictly increasing, there exists a partition
$0=t_0<t_1<\cdots<t_N=T$ such that
\[
w_{b,\alpha,q}(t_i,t_{i+1})
=
\frac{w_{b,\alpha,q}(0,T)}{N},
\qquad i=0,\ldots,N-1.
\]
Set $I_i=[t_i,t_{i+1}]$ and
\[
\lambda_i
:=
(t_{i+1}-t_i)^{\gamma_{\alpha,q}}
w_{b,\alpha,q}(t_i,t_{i+1})^{\frac1q}.
\]
Using
\[
t_{i+1}-t_i\le
w_{b,\alpha,q}(t_i,t_{i+1}), \quad
\gamma_{\alpha,q}>0 \quad {\rm and} \quad
\gamma_{\alpha,q}+1/q=(1+\alpha)/2,
\]
we obtain
\[
\begin{split}
\lambda_i\le
w_{b,\alpha,q}(t_i,t_{i+1})^{
\gamma_{\alpha,q}+\frac1q}=
\left(
\frac{w_{b,\alpha,q}(0,T)}{N}
\right)^{\frac{1+\alpha}{2}}.
\end{split}
\]
Thus the scale condition in {\rm($A_2$)} holds with
$\theta=(1+\alpha)/2$. Moreover, since $m\gamma_{\alpha,q}>1$,
Lemma~\ref{lem3.4}, applied with $p=m$ and
$\beta=\gamma_{\alpha,q}$, gives
\[
\Big\|
\sup_{t_i\le t\le t_{i+1}}
|(\varphi_t-\psi_t)-(\varphi_{t_i}-\psi_{t_i})|
\Big\|_{L^m(\Omega)}
\le
C\lambda_i
[\varphi-\psi]_{b,\alpha,q;I_i,m},
\quad \forall
\ \varphi,\psi\in\mathbb X_m.
\]
The constant $C$ is independent of $N$ and $i$.
This proves the local oscillation estimate required
in {\rm($A_2$)}.

\smallskip
For any $\varphi,\psi\in\mathfrak A_{R_0}^{(m)}$,
by Lemma~\ref{lem4.4}, one gains
\[
\begin{split}
[\mathcal P\varphi-\mathcal P\psi]_{b,\alpha,q;I_i,m}
\le
C_{R_0}\Big(
\|\varphi_{t_i}-\psi_{t_i}\|_{L^m(\Omega)}
+
\lambda_i[\varphi-\psi]_{b,\alpha,q;I_i,m}
\Big).
\end{split}
\]
Hence {\rm($A_3$)} holds.

\smallskip
Finally, with the help of Lemma~\ref{lem4.5}, it gives that
\[
[\varphi]_{b,\alpha,q;m}
\le
N^{\frac{1-\alpha}{2}}
\max_{0\le i\le N-1}
[\varphi]_{b,\alpha,q;I_i,m},
\qquad
\varphi\in\mathbb X_m.
\]
Therefore {\rm($A_4$)} holds with
$\beta=(1-\alpha)/2$.

\smallskip
All constants in these estimates are independent of
$N$. Theorem~\ref{thm2.1} therefore yields
\eqref{4.4}.

\medskip
{\rm(ii)} By (i) and Corollary~\ref{cor2.4}, the map $\mathcal P$ admits
a unique fixed point $\varphi^*\in\mathfrak A_{R_0}^{(m)}$.
For every $\varphi^{(0)}\in\mathfrak A_{R_0}^{(m)}$, invariance
and Corollary~\ref{cor2.4} give
\[
\varphi^{(n)}=\mathcal P^n\varphi^{(0)}\in\mathfrak A_{R_0}^{(m)},
\qquad \varphi^{(n)}\longrightarrow\varphi^*\quad{\rm in} \ \ \mathbb X_m, \quad {\rm as} \quad n\rightarrow \infty.
\]
Starting from $\varphi_t^{(0)}\equiv x$, every iterate is adapted
to the usual augmentation of the filtration generated by $B$.
The limit $\varphi^*$ has the same property. Consequently, $X_t:=B_t+\varphi_t^*$ is a
strong solution of \eqref{1.2}.

\smallskip
To prove pathwise uniqueness, let $X$ and $Y$ be
two continuous adapted solutions on the same
filtered probability space $(\Omega,\mathcal{F},\mathbb{P},\{\mathcal{F}_t\}_{0\le t\le T})$, driven by the same
Brownian motion and with the same initial value $x$.
Set 
\[
\varphi:=X-B \quad {\rm and} \quad \psi:=Y-B.
\]
By Lemma~\ref{lem4.6} and the choice of $R_0$ in {\rm(i)},
both reduced processes belong to $\mathfrak A_{R_0}^{(m)}$.
Their defining equations give
$\mathcal P\varphi=\varphi$ and $\mathcal P\psi=\psi$.
Hence \eqref{4.4} yields
\[
\begin{split}
\|\varphi-\psi\|_{\mathbb X_m}
=\|\mathcal P^n\varphi-\mathcal P^n\psi\|_{\mathbb X_m}
\le
\frac{\Lambda^n}{(n!)^{\frac{1+\alpha}{2}}}
\|\varphi-\psi\|_{\mathbb X_m},
\qquad n\ge1.
\end{split}
\]
Since $\Lambda^n/(n!)^{(1+\alpha)/2}\to0$,
we conclude that $\|\varphi-\psi\|_{\mathbb X_m}=0$.
Hence $X$ and $Y$ are indistinguishable.

\medskip
{\rm(iii)} Fix $p\in[2,\infty)$ and let $m_p$ be as in
the statement. Then $m_p\ge p$ and
$m_p\gamma_{\alpha,q}>1$.
Apply part {\rm(i)} and Corollary~\ref{cor2.4} in
$\mathbb X_{m_p}$, starting from
$\varphi_t^{(0)}\equiv x$.
Writing $\varphi^{(n)}:=\mathcal P^n\varphi^{(0)}$ and
$\varphi^*$ for the resulting fixed point, we obtain,
after increasing $\Lambda_p$ if necessary,
\[
\|\varphi^{(n)}-\varphi^*\|_{\mathbb X_{m_p}}
\le
\frac{\Lambda_p^n}{(n!)^{\frac{1+\alpha}{2}}}
\|\mathcal P\varphi^{(0)}-\varphi^{(0)}\|_{\mathbb X_{m_p}},
\qquad n\ge1.
\]
By {\rm(ii)}, $X=B+\varphi^*$, while
$\widehat X^{(n)}=B+\varphi^{(n)}$. By invariance and the
choice of $R_{0,p}$, we have
\[
X-B=\varphi^*\in\mathfrak A_{R_{0,p}}^{(m_p)},\qquad
\widehat X^{(n)}-B=\varphi^{(n)}\in\mathfrak A_{R_{0,p}}^{(m_p)},
\quad n\ge0.
\]
In particular,
\[
\mathcal P\varphi^{(0)}-\varphi^{(0)}
=
\widehat X^{(1)}-\widehat X^{(0)}.
\]

\smallskip
We now estimate this first Picard increment. By
\eqref{4.5},
\[
\widehat X_t^{(1)}-\widehat X_t^{(0)}
=
\int_0^t b(r,x+B_r)dr.
\]
The growth bound \eqref{3.1}, the inequality
$|x+B_r|^\alpha\le |x|^\alpha+|B_r|^\alpha$,
and the Brownian moment estimate give
\[
\begin{split}
\|b(r,x+B_r)\|_{L^{m_p}(\Omega)}
&\le
\ell(r)
\left(
1+|x|^\alpha+
\bigl(\mathbb E|B_r|^{\alpha m_p}\bigr)^{1/m_p}
\right)\\
&\le
\ell(r)
\left(
1+|x|^\alpha+C(d,\alpha,m_p)T^{\alpha/2}
\right).
\end{split}
\]
Consequently, Minkowski's inequality yields
\[
\begin{split}
\bigl\|\widehat X^{(1)}-\widehat X^{(0)}\bigr\|_
{L^{m_p}(\Omega;\mathcal C([0,T];\mathbb R^d))}
&\le
\int_0^T
\|b(r,x+B_r)\|_{L^{m_p}(\Omega)}dr\\
&\le
\left(
1+|x|^\alpha+C(d,\alpha,m_p)T^{\frac\alpha2}
\right)
L_{\alpha,q}T^{1-\frac1q},
\end{split}
\]
where $1/q=0$ when $q=\infty$.

\smallskip
For the increment seminorm, the same argument gives
\[
\begin{split}
\left\|
\bigl(\widehat X_t^{(1)}-\widehat X_t^{(0)}\bigr)
-
\bigl(\widehat X_s^{(1)}-\widehat X_s^{(0)}\bigr)
\right\|_{L^{m_p}(\Omega)}\le
\left(
1+|x|^\alpha+C(d,\alpha,m_p)T^{\frac\alpha2}
\right)
\int_s^t\ell(r)dr.
\end{split}
\]
If $q<\infty$, H\"older's inequality and the definition
of $w_{b,\alpha,q}$ imply
\[
\int_s^t\ell(r)dr
\le
(t-s)^{1-\frac1q}
\left(\int_s^t\ell(r)^qdr\right)^{\frac1q}
\le
(t-s)^{1-\frac1q}
w_{b,\alpha,q}(s,t)^{\frac1q}.
\]
Since
\[
1-\frac1q-\gamma_{\alpha,q}
=
\frac{1-\alpha}{2},
\]
division by
$(t-s)^{\gamma_{\alpha,q}}
w_{b,\alpha,q}(s,t)^{1/q}$
and passage to the supremum give
\[
\begin{split}
[\widehat X^{(1)}-\widehat X^{(0)}]_{b,\alpha,q;m_p}
\le
\left(
1+|x|^\alpha+C(d,\alpha,m_p)T^{\frac\alpha2}
\right)
T^{\frac{1-\alpha}{2}}.
\end{split}
\]
If $q=\infty$, using
$\int_s^t\ell(r)dr\le L_{\alpha,\infty}(t-s)$
and $\gamma_{\alpha,\infty}=(1+\alpha)/2$ instead yields
\[
\begin{split}
[\widehat X^{(1)}-\widehat X^{(0)}]_{b,\alpha,\infty;m_p}
\le
\left(
1+|x|^\alpha+C(d,\alpha,m_p)T^{\frac\alpha2}
\right)
L_{\alpha,\infty}T^{\frac{1-\alpha}{2}}.
\end{split}
\]

Combining the supremum and seminorm estimates, we obtain
\[
\begin{split}
\bigl\|\widehat X^{(1)}-\widehat X^{(0)}\bigr\|_
{\mathbb X_{m_p}}
\le
\left(
1+|x|^\alpha+C(d,\alpha,m_p)T^{\alpha/2}
\right)\times
\begin{cases}
L_{\alpha,q}T^{1-\frac1q}
+T^{\frac{1-\alpha}{2}},
& q<\infty,\\[1mm]
L_{\alpha,\infty}
\left(T+T^{\frac{1-\alpha}{2}}\right),
& q=\infty.
\end{cases}
\end{split}
\]
In particular,
$\widehat X^{(1)}-\widehat X^{(0)}
\in\mathbb X_{m_p}$.
The preceding estimate in $\mathbb X_{m_p}$ proves \eqref{4.6},
and the displayed bound gives the stated estimate for the first
Picard increment. Since $m_p\ge p$, monotonicity of moments
also yields the corresponding supremum and increment seminorm
estimate with moment order $p$.

\medskip
{\rm(iv)} Fix $p\ge2$ and
$\varepsilon\in(0,(1+\alpha)/2)$. By \eqref{4.6} and
Markov's inequality,
\[
\begin{split}
\mathbb P\bigg(\sup_{0\le t\le T}
|X_t-\widehat X_t^{(n)}|
>(n!)^{-(\frac{1+\alpha}{2}-\varepsilon)}\bigg)&\le (n!)^{p(\frac{1+\alpha}{2}-\varepsilon)}
\bigl\|X-\widehat X^{(n)}\bigr\|_
{L^p(\Omega;\mathcal C([0,T];\mathbb R^d))}^{p} \\ &\le
\frac{\Lambda_p^{np}}{(n!)^{p\varepsilon}}
\bigl\|\widehat X^{(1)}-\widehat X^{(0)}\bigr\|_{\mathbb X_{m_p}}^p.
\end{split}
\]
The norm on the right-hand side is finite and independent of $n$.
The bound is therefore summable in $n$, and the Borel--Cantelli
lemma gives \eqref{4.7}.
\end{proof}

\subsection{Numerical illustrations}\label{sec4.2}
We present two numerical experiments to illustrate
the convergence of the Picard iteration.
The first considers a time-independent drift, while the second concerns a
time-singular drift in the finite-$q$ regime.

\paragraph{A time-independent drift.}
We work in dimension one with $T=1$, $x=0$,
and $b(x)=\sqrt{x_+}$.
Here $\alpha=1/2$ and $q=\infty$, so the
fractional-factorial exponent in the convergence
estimate is $(1+\alpha)/2=3/4$.

\smallskip
Writing $X=B+\varphi$, we use the initial approximations
$\varphi^{(0),1}_t=0$ and
$\varphi^{(0),2}_t=t^2$.
For each Brownian sample, the two sequences are driven
by the same path at every iteration.
The continuous reduced Picard iterates satisfy
\[
\varphi^{(n+1),i}_t
=
\int_0^t
b\bigl(B_s+\varphi^{(n),i}_s\bigr)ds,
\qquad i\in\{1,2\}.
\]

On the uniform grid $t_j=jh$, $h=1/N$, we choose
$N=2^{15}=32768$, corresponding to
$h\approx3.05\times10^{-5}$.
This dyadic choice facilitates coupling Brownian samples
across nested grids by summing adjacent increments.
The grid size is a numerical parameter and is not
prescribed by the Picard convergence theorem.
We use the left-point approximation
\[
\varphi^{(n+1),i}_{h,j}
=
h\sum_{k=0}^{j-1}
b\bigl(B_{t_k}+\varphi^{(n),i}_{h,k}\bigr),
\qquad i\in\{1,2\},
\]
with $\varphi^{(0),1}_{h,j}=0$ and
$\varphi^{(0),2}_{h,j}=t_j^2$.
The grid approximation of the full Picard iterate is
\[
X^{(n),i}_{h,j}=B_{t_j}+\varphi^{(n),i}_{h,j}.
\]

For each $n$, define the random variable $D_{n,h}$
and its $L^p$ norm by
\begin{equation}\label{4.38}
\begin{split}
D_{n,h}:=
\max_{0\leq j\leq N}
\left|
\varphi^{(n),1}_{h,j}
-
\varphi^{(n),2}_{h,j}
\right|,\quad
e_{n,h}^{(p)}:=
\bigl(\mathbb E[D_{n,h}^p]\bigr)^{\frac1p},
\qquad p\in\{2,4\}.
\end{split}
\end{equation}
Since the Brownian terms cancel, $D_{n,h}$ is also the gridwise
maximum of $|X^{(n),1}_{h,j}-X^{(n),2}_{h,j}|$. It measures
the difference between the two iterates; it does not use the
unknown exact solution as a reference.

\smallskip
We generate $M=8192$ independent Brownian paths.
Writing $D_{n,h}^{(r)}$ for the value of $D_{n,h}$
along the $r$th path, we estimate $e_{n,h}^{(p)}$ by
\begin{equation}\label{4.39}
\widehat e_{n,h}^{(p)}
=
\left(
\frac1M\sum_{r=1}^M
\bigl(D_{n,h}^{(r)}\bigr)^p
\right)^{\frac1p},
\qquad p\in\{2,4\}.
\end{equation}
These quantities describe the dependence of the
iterates on the initial approximation.
We report $n=0,\ldots,12$, showing the initial
difference and its evolution over twelve Picard updates.
In particular, $D_{0,h}^{(r)}=1$ for every sample.

\begin{figure}[htbp]
\centering
\includegraphics[width=0.48\textwidth]{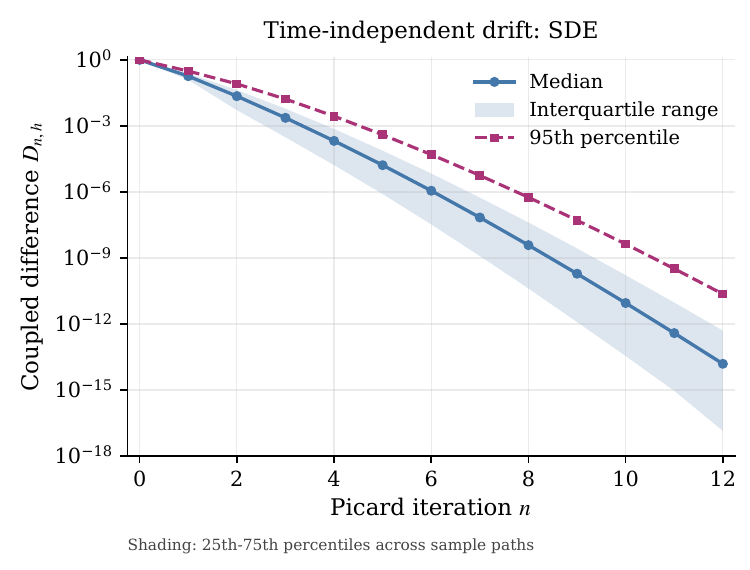}\hfill
\includegraphics[width=0.48\textwidth]{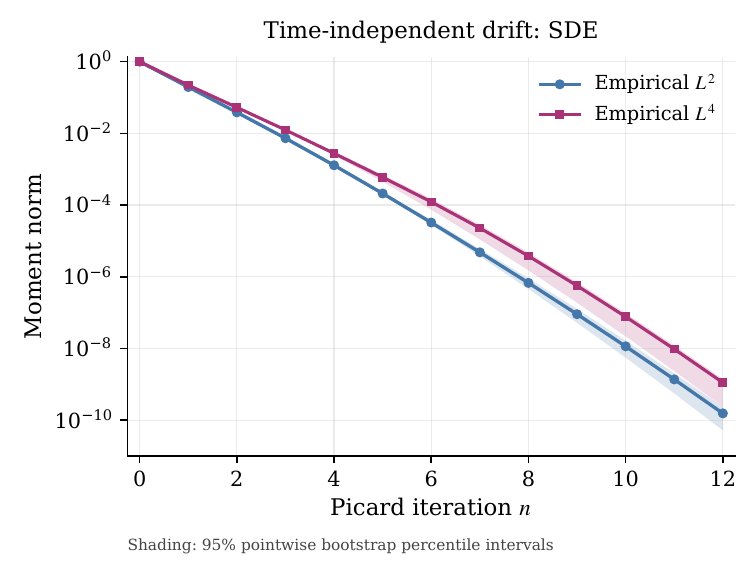}
\caption{Coupled Picard differences for the additive-noise
SDE with $b(x)=\sqrt{x_+}$ and initial approximations $0$ and $t^2$.
Left: median, interquartile range and $95$th percentile
of $D_{n,h}$.
Right: empirical $L^2$ and $L^4$ norms with pointwise
$95\%$ bootstrap percentile intervals.}
\label{fig:sde-numerical}
\caption*{\footnotesize\textbf{Note.}
The computation uses $N=32768$ time steps,
$M=8192$ independent Brownian paths, and
$n=0,\ldots,12$.
Each of the $1000$ bootstrap resamples draws $M$ paths
with replacement, keeping all iteration indices of
each sampled path together.
The left band describes variability across paths;
the right bands describe sampling uncertainty in
the moment estimates.
The bootstrap intervals do not account for
time-discretization error or tail events absent
from the sample.}
\end{figure}

\smallskip
Figure~\ref{fig:sde-numerical} shows rapid decay
of the displayed sample quantiles and empirical
moment norms as the Picard index increases.
These computations provide a qualitative illustration
of Picard convergence, without identifying the
fractional-factorial exponent.

\paragraph{A time-singular drift.}
Consider $b(t,x)=t^{-1/5}\sqrt{x_+}$ for $0<t\le1$, and set
$b(0,x)=0$. Since $\|\sqrt{x_+}\|_{\mathcal C^{1/2}(\mathbb R)}=1$,
we have $\|b(t,\cdot)\|_{\mathcal C^{1/2}(\mathbb R)}=t^{-1/5}$ for $t>0$.
Thus,
\[
\int_0^1 \|b(t,\cdot)\|_{\mathcal C^{\frac12}(\mathbb R)}^q dt
=\int_0^1 t^{-\frac{q}{5}}dt=\begin{cases}
\displaystyle\frac{5}{5-q}, & 1\le q<5,\\[2mm]
\ \infty, & 5\le q<\infty.
\end{cases}
\]
The case $q=\infty$ is also excluded, since the spatial norm is
unbounded as $t\downarrow0$. For $\alpha=1/2$, condition~\eqref{4.1}
requires $q>4/3$, so the admissible range for this drift is
$4/3<q<5$. Throughout this range, the fractional-factorial exponent
in the SDE estimate is $(1+\alpha)/2=3/4$.

\smallskip
We keep $T=1$, $x=0$, the initial approximations $0$ and $t^2$,
and the same coupling within each pair. The continuous iterates satisfy
\[
\varphi^{(n+1),i}_t
=
\int_0^t s^{-\frac15}
\sqrt{\bigl(B_s+\varphi^{(n),i}_s\bigr)_+}ds,
\qquad i\in\{1,2\}.
\]

On the uniform grid $t_j=jh$, $h=1/N$, define
the cell averages
\begin{equation}\label{4.40}
\eta_{h,k}
:=
\frac1h\int_{t_k}^{t_{k+1}}s^{-\frac15}ds
=
\frac{5}{4h}
\left(t_{k+1}^{\frac45}-t_k^{\frac45}\right),
\qquad k=0,\ldots,N-1.
\end{equation}
Integrating the time factor exactly over each cell
and evaluating the spatial factor at its left endpoint
using the preceding Picard iterate gives
\[
\varphi^{(n+1),i}_{h,j}
=
h\sum_{k=0}^{j-1}\eta_{h,k}
\sqrt{\bigl(B_{t_k}+\varphi^{(n),i}_{h,k}\bigr)_+},
\qquad i\in\{1,2\},
\]
with $\varphi^{(0),1}_{h,j}=0$ and
$\varphi^{(0),2}_{h,j}=t_j^2$.
We compute the statistics \eqref{4.38} and \eqref{4.39} from
this recursion with the same $N$, $M$ and iteration indices as above.

\begin{figure}[htbp]
\centering
\includegraphics[width=0.48\textwidth]{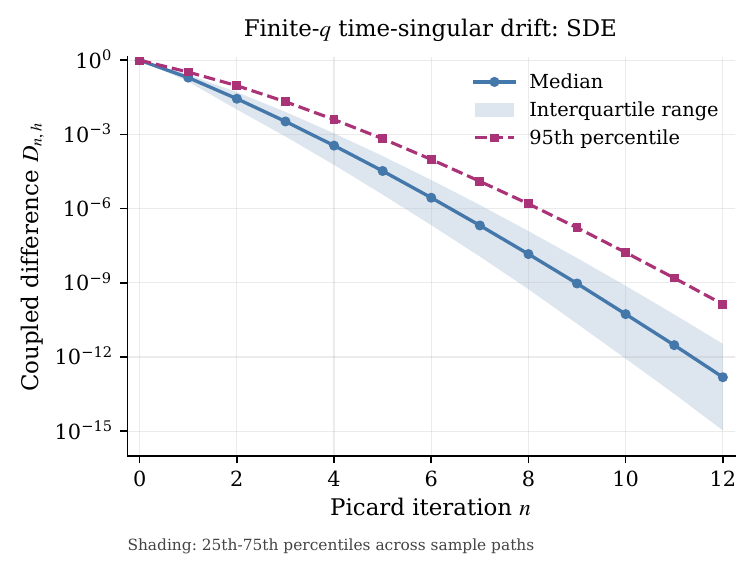}\hfill
\includegraphics[width=0.48\textwidth]{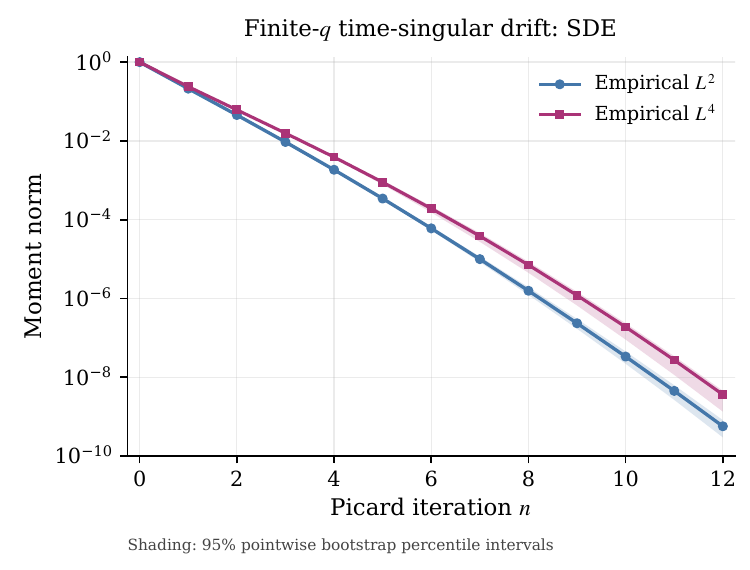}
\caption{Coupled Picard differences for the additive-noise
SDE with $b(t,x)=t^{-1/5}\sqrt{x_+}$ and initial approximations
$0$ and $t^2$.
Left: median, interquartile range, and $95$th percentile
of $D_{n,h}$.
Right: empirical $L^2$ and $L^4$ norms with pointwise
$95\%$ bootstrap percentile intervals.}
\label{fig:sde-singular}
\caption*{\footnotesize\textbf{Note.}
As in Figure~\ref{fig:sde-numerical}, $N=32768$, $M=8192$,
and the intervals use $1000$ bootstrap resamples of whole paths.}
\end{figure}

\smallskip
Figure~\ref{fig:sde-singular} shows how the coupled differences
evolve when the drift is unbounded as $t\downarrow0$ but belongs to $L^4$ in time.

\section{Fractional stochastic Volterra equations}
\label{sec5}\setcounter{equation}{0}
In this section, we prove the corresponding results for the fractional stochastic
Volterra equation \eqref{1.4}, compare its Picard iteration with the
deterministic one, and illustrate convergence for the same two drifts.
We also construct a nonuniqueness counterexample outside the
parameter range of the well-posedness theorem.

\subsection{Strong well-posedness and Picard convergence}
\label{sec5.1}
In \eqref{1.4}, the term fractional refers to the
Riemann--Liouville kernel $K_\mu(t)=t^{\mu-1}/\Gamma(\mu)$, $0<\mu<1$,
in the drift integral. The noise is additive Brownian motion.

\smallskip
Assume
\begin{equation}\label{5.1}
\begin{gathered}
b\in L^q\bigl([0,T];\mathcal C^\alpha(\mathbb R^d;\mathbb R^d)\bigr),
\ \ \mu,\alpha\in(0,1),\ \ q\in(1,\infty],\ \
\mu-\tfrac{1-\alpha}{2}-\tfrac1q>0,
\ \mu+\alpha>1.
\end{gathered}
\end{equation}
We retain $\ell$, $L_{\alpha,q}$, $\gamma_{\alpha,q}$ and
$w_{b,\alpha,q}$ from Section~\ref{sec3.1}, and set
\begin{equation}\label{5.2}
\begin{split}
\vartheta_{\mu,\alpha,q}:=\mu-\tfrac{1-\alpha}{2}-\tfrac1q
=\gamma_{\alpha,q}+\mu-1,\ \
\upsilon_{\mu,\alpha,q}:=\mu+\tfrac\alpha2-\tfrac1q
=\vartheta_{\mu,\alpha,q}+\tfrac12.
\end{split}
\end{equation}
The control in \eqref{3.2} satisfies
$w_{b,\alpha,q}(s,t)>0$ for $s<t$ and, for finite $q$,
$\|\ell\|_{L^q(s,t)}\le w_{b,\alpha,q}(s,t)^{1/q}$.
As in Section~\ref{sec3.1}, $1/q=0$ and factors with exponent
$1/q$ are omitted when $q=\infty$; the constants then record
the dependence on $L_{\alpha,\infty}$.
Condition \eqref{5.1} implies
\begin{equation}\label{5.3}
\mu>\tfrac1q,
\quad 0<\vartheta_{\mu,\alpha,q}<\gamma_{\alpha,q}<1.
\end{equation}
The two exponent conditions used in stochastic sewing are
\begin{equation}\label{5.4}
\begin{split}
\gamma_{\alpha,q}+\tfrac1q=\tfrac{1+\alpha}{2}>\tfrac12,\ \
\gamma_{\alpha,q}+\vartheta_{\mu,\alpha,q}+\tfrac2q=\mu+\alpha>1.
\end{split}
\end{equation}

Writing $X=B+\varphi$, define the reduced fractional Picard map by
\begin{equation}\label{5.5}
(\mathcal V\varphi)_t
:=x+\frac1{\Gamma(\mu)}
\int_0^t(t-r)^{\mu-1}b(r,B_r+\varphi_r)dr.
\end{equation}
For $m\in[2,\infty)$, a continuous adapted process $\varphi$,
and $I=[S_0,T_0]\subset[0,T]$, define
\begin{equation}\label{5.6}
\begin{split}
[\varphi]_{\mu,\alpha,q;I,m}
:=\sup_{S_0\le s<t\le T_0}
\frac{\|\varphi_t-\varphi_s\|_{L^m(\Omega)}}
{(t-s)^{\vartheta_{\mu,\alpha,q}}},\quad
\mathcal J_{I,m}(\varphi):=\sup_{S_0\le s<t\le T_0}
\frac{\|\varphi_t-\mathbb E^s\varphi_t\|_{L^m(\Omega)}}
{(t-s)^{\vartheta_{\mu,\alpha,q}}
w_{b,\alpha,q}(s,t)^{\frac1q}}.
\end{split}
\end{equation}
Write $[\varphi]_{\mu,\alpha,q;m}
=[\varphi]_{\mu,\alpha,q;[0,T],m}$ and
$\mathcal J_m(\varphi)=\mathcal J_{[0,T],m}(\varphi)$.
Both quantities are seminorms, since conditional centering is linear.
We use the process space
\begin{equation}\label{5.7}
\begin{split}
\mathbb Y_m:=\bigl\{\varphi\in
L^m(\Omega;\mathcal C([0,T];\mathbb R^d)):
\ \varphi \ {\rm is \ adapted}, \ [\varphi]_{\mu,\alpha,q;m}+\mathcal J_m(\varphi)<\infty\bigr\},
\end{split}
\end{equation}
equipped with the norm
\begin{equation}\label{5.8}
\|\varphi\|_{\mathbb Y_m}
:=\|\varphi\|_{L^m(\Omega;\mathcal C([0,T];\mathbb R^d))}
+[\varphi]_{\mu,\alpha,q;m}+\mathcal J_m(\varphi).
\end{equation}
The ordinary increment seminorm has no local control factor:
the contribution of the drift before $s$ can vary between $s$ and $t$
even when the drift vanishes on $[s,t]$.
By contrast, this history contribution is $\mathcal F_s$-measurable
and disappears under conditional centering. The seminorm
$\mathcal J_m$ therefore retains the local factor
$w_{b,\alpha,q}(s,t)^{1/q}$.
Lemma~\ref{lem5.2} below provides the corresponding two estimates.

\smallskip
To control the conditional fluctuations of individual processes, set
\begin{equation}\label{5.9}
\mathcal K_\mu(\varphi)
:=\sup_{0\le s<t\le T}
\frac{\bigl\|\mathbb E^s
|\varphi_t-\mathbb E^s\varphi_t|\bigr\|_{L^\infty(\Omega)}}
{(t-s)^{\upsilon_{\mu,\alpha,q}}
w_{b,\alpha,q}(s,t)^{\frac1q}}.
\end{equation}
For $R>0$, define
\begin{equation}\label{5.10}
\mathfrak V_R^{(m)}
:=\left\{\varphi\in\mathbb Y_m:
\|\varphi\|_{\mathbb Y_m}+\mathcal K_\mu(\varphi)\le R\right\}.
\end{equation}
The space is defined for every $m\ge2$; the additional condition
$m\vartheta_{\mu,\alpha,q}>1$ will be imposed when using the local
maximal estimate. We begin with two estimates for the fractional kernel.

\begin{lemma}[Fractional kernel estimate]\label{lem5.1}
Let $q\in(1,\infty]$ and $\mu\in(1/q,1)$, with $q'=q/(q-1)$ for $q<\infty$ and
$q'=1$ for $q=\infty$. Then, for every $0\le s<t\le T$,
\begin{equation}\label{5.11}
\begin{split}
\left(\int_0^s
\left|(t-r)^{\mu-1}-(s-r)^{\mu-1}\right|^{q'}dr
\right)^{\frac{1}{q'}}+
\left(\int_s^t(t-r)^{(\mu-1)q'}dr\right)^{\frac{1}{q'}}
\le C(\mu,q)(t-s)^{\mu-\frac{1}{q}}.
\end{split}
\end{equation}
\end{lemma}

\begin{proof}
Since $\mu>1/q$, we have $(\mu-1)q'+1>0$.
For $a\ge b\ge0$ and $q'\ge1$, the inequality
$(a-b)^{q'}\le a^{q'}-b^{q'}$ holds.
Moreover, $\mu<1$ implies
\[
(s-r)^{\mu-1}\ge(t-r)^{\mu-1} \quad {\rm for} \quad 0\le r<s.
\]
Consequently,
\begin{equation}\label{5.12}
\begin{split}
\int_0^s
\left|(t-r)^{\mu-1}-(s-r)^{\mu-1}\right|^{q'}dr
&\le\int_0^s\left[
(s-r)^{(\mu-1)q'}-(t-r)^{(\mu-1)q'}
\right]dr\\ &=\frac{s^{(\mu-1)q'+1}-t^{(\mu-1)q'+1}
+(t-s)^{(\mu-1)q'+1}}{(\mu-1)q'+1}\\
&\le \frac{(t-s)^{(\mu-1)q'+1}}
{(\mu-1)q'+1}.
\end{split}
\end{equation}
Here the last inequality follows from
$s^{(\mu-1)q'+1}\le t^{(\mu-1)q'+1}$.

\smallskip
For the second integral, direct computation gives
\[
\int_s^t(t-r)^{(\mu-1)q'}dr
=
\frac{(t-s)^{(\mu-1)q'+1}}
{(\mu-1)q'+1}.
\]
Taking the $q'$th root of both estimates and using
$\mu-1+1/q'=\mu-1/q$ proves \eqref{5.11}, with
\[
C(\mu,q)
=
2\bigl((\mu-1)q'+1\bigr)^{-\frac1{q'}}.
\]
In particular, this constant is independent of $s$ and $t$.
The argument also applies when $q=\infty$, for which $q'=1$.
\end{proof}

\begin{lemma}[Volterra transform]\label{lem5.2}
Let $m\in[1,\infty)$, $q\in(1,\infty]$, and let
$I_i=[t_i,t_{i+1}]$, $t_i=ih$, $h=T/N$, be a uniform partition.
Let $w$ be a continuous additive control with $w(s,t)>0$ for $s<t$.
Suppose that $A$ has almost surely absolutely continuous paths
and, for some $\zeta\in(0,1)$ and constants $K_i\ge0$,
\begin{equation}\label{5.13}
\|A_t-A_s\|_{L^m(\Omega)}
\le K_i(t-s)^\zeta w(s,t)^{\frac1q},
\qquad s<t,\quad s,t\in I_i.
\end{equation}
Let $0<\mu<1$ and $\zeta_\mu:=\zeta+\mu-1>0$.
Assume that
\[
F_t:=\Gamma(\mu)^{-1}\int_0^t(t-r)^{\mu-1}dA_r
\]
is well defined as an absolutely convergent integral almost surely
for every $t$. Then
\begin{equation}\label{5.14}
[F]_{\zeta_\mu;I_i,m}
:=\sup_{t_i\le s<t\le t_{i+1}}
\frac{\|F_t-F_s\|_{L^m(\Omega)}}{(t-s)^{\zeta_\mu}}
\le C w(0,T)^{\frac1q}\max_{0\le j\le i}K_j,
\end{equation}
where $C=C(\mu,\zeta,q)$ is independent of $N$ and $i$.
If, in addition, $A_t=A_0+\int_0^t \varrho_rdr$, where $\varrho$ is progressively measurable, $\int_0^T\|\varrho_r\|_{L^m(\Omega)}dr<\infty$ and
$\int_0^t(t-r)^{\mu-1}\|\varrho_r\|_{L^m(\Omega)}dr<\infty$ for every $t$,
then
\begin{equation}\label{5.15}
\|F_t-\mathbb E^sF_t\|_{L^m(\Omega)}
\le C K_i(t-s)^{\zeta_\mu}w(s,t)^{\frac1q},
\qquad t_i\le s<t\le t_{i+1}.
\end{equation}
Moreover, setting $\kappa:=\max\{1-\zeta-1/q,0\}$, we have
\begin{equation}\label{5.16}
\sup_{0\le s<t\le T}
\frac{\|F_t-\mathbb E^sF_t\|_{L^m(\Omega)}}
{(t-s)^{\zeta_\mu}w(s,t)^{\frac1q}}
\le C N^\kappa\max_{0\le j<N}K_j.
\end{equation}
The constants in both conditional estimates are independent of $N$ and $i$.
For $q=\infty$, all control factors are read as one.
\end{lemma}

\begin{proof} Fix $s<t$ in $I_i$, and set $K_i^*:=\max_{j\le i}K_j$.
Decompose the increment as
\begin{equation}\label{5.17}
\begin{split}
\Gamma(\mu)(F_t-F_s)&=L_{s,t}+H_{s,t},
\end{split}
\end{equation}
where
\[
L_{s,t}=\int_s^t(t-r)^{\mu-1}dA_r\quad {\rm and} \quad
H_{s,t}:=\int_0^s
\big[(t-r)^{\mu-1}-(s-r)^{\mu-1}\big]dA_r.
\]

For $0<\varepsilon<t-s$, integration by parts on $[s,t-\varepsilon]$
with $A_r-A_t$ gives
\begin{equation}\label{5.18}
\begin{split}
\int_s^{t-\varepsilon}(t-r)^{\mu-1}dA_r&=\varepsilon^{\mu-1}(A_{t-\varepsilon}-A_t)
+(t-s)^{\mu-1}(A_t-A_s)\\&\quad+(\mu-1)\int_s^{t-\varepsilon}
(A_r-A_t)(t-r)^{\mu-2}dr.
\end{split}
\end{equation}

By \eqref{5.13} and the monotonicity of the control,
\[
\begin{split}
\left\|
\varepsilon^{\mu-1}(A_{t-\varepsilon}-A_t)
\right\|_{L^m(\Omega)}\le
K_i\varepsilon^{\zeta_\mu}
w(t-\varepsilon,t)^{\frac1q}\le
K_iw(s,t)^{\frac1q}\varepsilon^{\zeta_\mu}
\longrightarrow0, \quad {\rm as} \quad \varepsilon\downarrow0.
\end{split}
\]
For the second term on the right-hand side of \eqref{5.18}, we have
\[
(t-s)^{\mu-1}\|A_t-A_s\|_{L^m(\Omega)}
\le
K_iw(s,t)^{\frac1q}(t-s)^{\zeta_\mu}.
\]

For the integral term, \eqref{5.13} gives
\[
\begin{split}
\int_s^t
(t-r)^{\mu-2}\|A_r-A_t\|_{L^m(\Omega)}dr
\le
K_iw(s,t)^{\frac1q}
\int_s^t(t-r)^{\zeta+\mu-2}dr=
K_iw(s,t)^{\frac1q}
\frac{(t-s)^{\zeta_\mu}}{\zeta_\mu}
<\infty.
\end{split}
\]
Hence the truncated integral on the right-hand side
of \eqref{5.18} converges in $L^m(\Omega)$.
Since the left-hand side converges almost surely to
$L_{s,t}$, passing to the limit in \eqref{5.18} yields
\[
L_{s,t}
=
(t-s)^{\mu-1}(A_t-A_s)
+
(\mu-1)\int_s^t
(A_r-A_t)(t-r)^{\mu-2}dr.
\]
Taking $L^m(\Omega)$ norms and applying Minkowski's
inequality, we conclude that
\begin{equation}\label{5.19}
\begin{split}
\|L_{s,t}\|_{L^m(\Omega)}
&\le
(t-s)^{\mu-1}\|A_t-A_s\|_{L^m(\Omega)}+
(1-\mu)\int_s^t
(t-r)^{\mu-2}\|A_r-A_t\|_{L^m(\Omega)}dr\\
&\le
\left(1+\frac{1-\mu}{\zeta_\mu}\right)
K_iw(s,t)^{\frac1q}(t-s)^{\zeta_\mu}\le
C K_iw(s,t)^{\frac1q}(t-s)^{\zeta_\mu}.
\end{split}
\end{equation}

For the history term $H_{s,t}$, let $a_i=0$ if $i=0$ and $a_i=t_{i-1}$
if $i\ge1$, and write
\[
H_{s,t}=H_{s,t}^{\rm near}+H_{s,t}^{\rm far},
\]
corresponding to $[a_i,s]$ and the intervals $I_j$, $j\le i-2$,
respectively. The far term is zero when $i=0$ or $i=1$.

\smallskip
For $a_i\le r\le s$, if $i=0$ or $r\ge t_i$,
the points $r$ and $s$ lie in $I_i$, so
\eqref{5.13} applies directly.
Otherwise, $i\ge1$ and $r<t_i\le s$.
Splitting the increment at $t_i$ and using
\eqref{5.13}, we obtain
\begin{equation}\label{5.20}
\begin{split}
\|A_s-A_r\|_{L^m(\Omega)}
&\le
\|A_s-A_{t_i}\|_{L^m(\Omega)}
+
\|A_{t_i}-A_r\|_{L^m(\Omega)}\\
&\le
K_i^*w(0,T)^{\frac1q}
\left[(s-t_i)^\zeta+(t_i-r)^\zeta\right]\le
2^{1-\zeta}K_i^*w(0,T)^{\frac1q}(s-r)^\zeta.
\end{split}
\end{equation}
The last inequality follows from
\[
a^\zeta+b^\zeta\le2^{1-\zeta}(a+b)^\zeta, \quad
{\rm for \ all} \ a,b\ge0.
\]
Thus \eqref{5.20} holds for all $a_i\le r\le s$.

\smallskip
If $s=a_i$, then $H_{s,t}^{\rm near}=0$.
We therefore assume $a_i<s$ and set
\[
g_{s,t}(r)=(t-r)^{\mu-1}-(s-r)^{\mu-1}.
\]
For $0<\varepsilon<s-a_i$, integration by parts gives
\[
\begin{split}
\int_{a_i}^{s-\varepsilon}g_{s,t}(r)dA_r=
g_{s,t}(s-\varepsilon)(A_{s-\varepsilon}-A_s)
-g_{s,t}(a_i)(A_{a_i}-A_s)-
\int_{a_i}^{s-\varepsilon}
g_{s,t}'(r)(A_r-A_s)dr.
\end{split}
\]
By \eqref{5.20}, the boundary term at $s-\varepsilon$
has $L^m(\Omega)$ norm bounded by
$CK_i^*w(0,T)^{1/q}\varepsilon^{\zeta_\mu}$
and hence tends to zero.
The integral also converges in $L^m(\Omega)$, since
$\zeta+\mu-2>-1$.
Taking $L^m(\Omega)$ norms, letting $\varepsilon\downarrow0$,
and changing variables $u=s-r$, we obtain
\begin{equation}\label{5.21}
\begin{split}
\|H_{s,t}^{\rm near}\|_{L^m(\Omega)}
&\le
C K_i^*w(0,T)^{\frac1q}
\bigg[
(s-a_i)^\zeta
\left|
(s-a_i+(t-s))^{\mu-1}-(s-a_i)^{\mu-1}
\right|\\
&\qquad+
\int_0^{s-a_i}
u^\zeta
\left|(u+t-s)^{\mu-2}-u^{\mu-2}\right|du
\bigg].
\end{split}
\end{equation}

The first term in brackets is bounded by
$(s-a_i)^{\zeta_\mu}$ when $s-a_i\le t-s$,
and by $C(t-s)(s-a_i)^{\zeta_\mu-1}$ when
$s-a_i\ge t-s$, using the mean value theorem.
Since $0<\zeta_\mu<1$, both bounds are at most
$C(t-s)^{\zeta_\mu}$.

\smallskip
For the second term in brackets, observe that
\[
v^\zeta
\left|(v+1)^{\mu-2}-v^{\mu-2}\right|
\le
\begin{cases}
v^{\zeta_\mu-1},
& 0<v\le1,\\[1mm]
(2-\mu)v^{\zeta_\mu-2},
& v\ge1.
\end{cases}
\]
Therefore, changing variables $u=(t-s) v$ gives
\[
\begin{split}
\int_0^{s-a_i}
u^\zeta
\left|(u+t-s)^{\mu-2}-u^{\mu-2}\right|du
&=
(t-s)^{\zeta_\mu}
\int_0^{(s-a_i)/(t-s)}
v^\zeta
\left|(v+1)^{\mu-2}-v^{\mu-2}\right|dv\\
&\le
(t-s)^{\zeta_\mu}
\left[
\int_0^1v^{\zeta_\mu-1}dv
+
(2-\mu)\int_1^\infty v^{\zeta_\mu-2}dv
\right]\\
&=
\left(
\frac1{\zeta_\mu}
+
\frac{2-\mu}{1-\zeta_\mu}
\right)(t-s)^{\zeta_\mu}.
\end{split}
\]
Here both integrals are finite because
$0<\zeta_\mu<1$. Substituting these two bounds into \eqref{5.21} yields
\begin{equation}\label{5.22}
\|H_{s,t}^{\rm near}\|_{L^m(\Omega)}
\le
C K_i^*w(0,T)^{\frac1q}(t-s)^{\zeta_\mu}.
\end{equation}

For the far term, fix $j\le i-2$ and set
$d_j=s-t_{j+1}$.
Since $s\ge t_i$, we have
$d_j\ge(i-j-1)h\ge h$.
The mean value theorem gives
\begin{equation}\label{5.23}
\sup_{r\in I_j}|g_{s,t}(r)|
\le C(t-s) d_j^{\mu-2},
\qquad
\sup_{r\in I_j}|g_{s,t}'(r)|
\le C(t-s) d_j^{\mu-3}.
\end{equation}
Integration by parts with $A_r-A_{t_j}$ yields
\[
\begin{split}
\int_{I_j}g_{s,t}(r)dA_r
=g_{s,t}(t_{j+1})(A_{t_{j+1}}-A_{t_j})-
\int_{t_j}^{t_{j+1}}
g_{s,t}'(r)(A_r-A_{t_j})dr.
\end{split}
\]
Using \eqref{5.13}, \eqref{5.23}, and
$w(t_j,r)\le w(t_j,t_{j+1})$ for $r\in I_j$,
we obtain
\begin{equation}\label{5.24}
\begin{split}
\bigg\|\int_{I_j}g_{s,t}(r)dA_r\bigg\|_{L^m(\Omega)}
&\le CK_jw(t_j,t_{j+1})^{\frac1q}(t-s)
\big(h^\zeta d_j^{\mu-2}+h^{\zeta+1}d_j^{\mu-3}\big)\\
&\le CK_jw(t_j,t_{j+1})^{\frac1q}
(t-s)^{\zeta_\mu}(i-j-1)^{\mu-2},
\end{split}
\end{equation}
where in the second inequality we have used $h\le d_j$ and
$(t-s)h^{\zeta_\mu-1}\le(t-s)^{\zeta_\mu}$, since $t-s\le h$.
As $\mu-2<-1$, summing \eqref{5.24} yields
\begin{equation}\label{5.25}
\|H_{s,t}^{\rm far}\|_{L^m(\Omega)}
\le CK_i^*w(0,T)^{\frac1q}(t-s)^{\zeta_\mu}
\sum_{k=1}^\infty k^{\mu-2}
\le CK_i^*w(0,T)^{\frac1q}(t-s)^{\zeta_\mu}.
\end{equation}
Combining \eqref{5.17}, \eqref{5.19},
\eqref{5.22} and \eqref{5.25} proves
\eqref{5.14}. In particular, the constant is uniform
in the number of partition intervals.
\smallskip
It remains to prove the conditional estimates. Fix $s<t$ in $I_i$.
The history integral is $\mathcal F_s$-measurable. Conditional Fubini gives
\begin{equation}\label{5.26}
\Gamma(\mu)(F_t-\mathbb E^sF_t)
=\int_s^t(t-r)^{\mu-1}(\varrho_r-\mathbb E^s\varrho_r)dr.
\end{equation}
For $r\in[s,t]$, set
$G_r^s:=A_r-A_s-\mathbb E^s(A_r-A_s)$.
Then 
\[
G_s^s=0 \quad {\rm and} \quad dG_r^s=(\varrho_r-\mathbb E^s\varrho_r)dr.
\]
By contraction of conditional expectation,
\begin{equation}\label{5.27}
\|G_v^s-G_u^s\|_{L^m(\Omega)}
\le2K_i(v-u)^\zeta w(u,v)^{\frac1q},
\qquad s\le u<v\le t.
\end{equation}
Apply the local convolution estimate \eqref{5.19} to $G^s$.
Together with \eqref{5.26}, it yields
\[
\Gamma(\mu)\|F_t-\mathbb E^sF_t\|_{L^m(\Omega)}
\le 2\left(1+\frac{1-\mu}{\zeta_\mu}\right)
K_iw(s,t)^{\frac1q}(t-s)^{\zeta_\mu},
\]
which proves \eqref{5.15}.

\smallskip
To prove \eqref{5.16}, fix arbitrary $0\le u<v\le T$ and split
$[u,v]$ at the partition points into $M\le N$ nonempty subintervals
$[r_l,r_{l+1}]$, $0\le l<M$. Set $K^*:=\max_{0\le j<N}K_j$.
By \eqref{5.13}, H\"older's inequality for finite sums, and the
additivity of $w$, we have
\begin{equation}\label{5.28}
\begin{split}
\|A_v-A_u\|_{L^m(\Omega)}
&\le K^*\sum_{l=0}^{M-1}(r_{l+1}-r_l)^\zeta
w(r_l,r_{l+1})^{\frac1q}\\
&\le K^*\left(\sum_{l=0}^{M-1}(r_{l+1}-r_l)^{\zeta q'}\right)^{\frac{1}{q'}}
w(u,v)^{\frac1q}\le N^\kappa K^*(v-u)^\zeta w(u,v)^{\frac1q},
\end{split}
\end{equation}
where $q'=q/(q-1)$ for $q<\infty$ and $q'=1$ for $q=\infty$.
In the last inequality we have used concavity when $\zeta q'\le1$
and $\sum_l a_l^{\zeta q'}\le(\sum_l a_l)^{\zeta q'}$ otherwise.
Thus \eqref{5.13} holds on the entire interval $[0,T]$ with
constant $N^\kappa K^*$. Applying the conditional estimate already
proved, now to the single interval $[0,T]$, yields \eqref{5.16}.
This completes the proof.
\end{proof}

The following theorem uses the memory-dependent Picard argument,
together with the conditional estimates in Lemma~\ref{lem5.2}.
\begin{theorem}[Strong well-posedness and Picard convergence]
\label{thm5.3}
Assume \eqref{5.1}. Then the following assertions hold.

\medskip
{\rm(i)} Let $m\ge2$ satisfy $m\vartheta_{\mu,\alpha,q}>1$.
There exists
$R=R(\mu,d,\alpha,q,T,m,x,L_{\alpha,q})\ge\max\{1,|x|\}$ such that
$\mathbb Y_m$ is a Banach space, $\mathfrak V_R^{(m)}$ is a
nonempty closed subset of $\mathbb Y_m$, and
\begin{equation}\label{5.29}
\mathcal V(\mathfrak V_R^{(m)})\subset\mathfrak V_R^{(m)}.
\end{equation}
Moreover, there exists a constant $\Lambda>0$ such that,
for every $\varphi,\psi\in\mathfrak V_R^{(m)}$ and $n\ge1$,
\begin{equation}\label{5.30}
\|\mathcal V^n\varphi-\mathcal V^n\psi\|_{\mathbb Y_m}
\le\frac{\Lambda^n}{(n!)^{\vartheta_{\mu,\alpha,q}}}
\|\varphi-\psi\|_{\mathbb Y_m}.
\end{equation}

{\rm(ii)} The map $\mathcal V$ admits a unique fixed point
$\varphi^*\in\mathfrak V_R^{(m)}$. For every
$\varphi^{(0)}\in\mathfrak V_R^{(m)}$, the Picard sequence
$\varphi^{(n)}:=\mathcal V^n\varphi^{(0)}$ remains in
$\mathfrak V_R^{(m)}$ and converges to $\varphi^*$ in
$\mathbb Y_m$. Moreover, equation~\eqref{1.4} admits a unique
strong solution $X$, with $X-B=\varphi^*\in\mathfrak V_R^{(m)}$.

\medskip
{\rm(iii)} Let $X_t^{(0)}=x+B_t$ and define
\begin{equation}\label{5.31}
X_t^{(n+1)}=x+\frac1{\Gamma(\mu)}
\int_0^t(t-r)^{\mu-1}b(r,X_r^{(n)})dr+B_t,
\qquad n\ge0.
\end{equation}
For every $p\in[2,\infty)$, set
$m_p:=\max\{p,2+\vartheta_{\mu,\alpha,q}^{-1}\}$
and let $R_p$ be the radius in {\rm(i)} corresponding to $m=m_p$.
Then
\[
X-B,\ X^{(n)}-B\in\mathfrak V_{R_p}^{(m_p)},\qquad n\ge0,
\]
and there exists a constant $\Lambda_p>0$, independent of $n$,
such that
\begin{equation}\label{5.32}
\|X-X^{(n)}\|_{\mathbb Y_{m_p}}
\le\frac{\Lambda_p^n}{(n!)^{\vartheta_{\mu,\alpha,q}}}
\bigl\|X^{(1)}-X^{(0)}\bigr\|_{\mathbb Y_{m_p}},
\qquad n\ge1,
\end{equation}
where the first Picard increment satisfies
\begin{equation}\label{5.33}
\begin{split}
\bigl\|X^{(1)}-X^{(0)}\bigr\|_{\mathbb Y_{m_p}}
\le{}&
\frac{L_{\alpha,q}}
{\Gamma(\mu)\bigl((\mu-1)q'+1\bigr)^{1/q'}}
\left(T^{\mu-\frac1q}+2T^{\frac{1-\alpha}{2}}\right)
\left(1+|x|^\alpha+C(d,\alpha,m_p)T^{\frac\alpha2}\right)\\
&+C(d,\mu,\alpha,q,m_p)T^{\frac12}\times
\begin{cases}
1,&q<\infty,\\
L_{\alpha,\infty},&q=\infty,
\end{cases}
\end{split}
\end{equation}
and $q'$ is as in Lemma~\ref{lem5.1}.

\medskip
{\rm(iv)} The iterates $X^{(n)}$ converge uniformly to $X$ almost surely.
More precisely, for every
$\varepsilon\in(0,\vartheta_{\mu,\alpha,q})$, there exists an
almost surely finite random integer $N_\varepsilon$ such that
\begin{equation}\label{5.34}
\sup_{0\le t\le T}|X_t-X_t^{(n)}|
\le(n!)^{-(\vartheta_{\mu,\alpha,q}-\varepsilon)},
\qquad n\ge N_\varepsilon.
\end{equation}
\end{theorem}

\begin{proof}
{\rm(i)} The completeness argument of Lemma~\ref{lem4.3}
also applies to $\mathbb Y_m$. Indeed, if $\{\eta_n\}_{n\ge 1}$ is Cauchy
in $\mathbb Y_m$, it converges in
$L^m(\Omega;\mathcal C([0,T];\mathbb R^d))$ to a continuous
adapted process $\eta$. Conditional centering is continuous in
$L^m(\Omega)$, so, for every fixed $n$,
\[
[\eta_n-\eta]_{\mu,\alpha,q;m}+\mathcal J_m(\eta_n-\eta)
\le\liminf_{k\to\infty}
\bigl([\eta_n-\eta_k]_{\mu,\alpha,q;m}
+\mathcal J_m(\eta_n-\eta_k)\bigr).
\]
Thus $\eta\in\mathbb Y_m$ and $\eta_n\to\eta$ in $\mathbb Y_m$.
For each fixed $s<t$, convergence in $L^m(\Omega)$ also implies
convergence of $\mathbb E^s|\eta_t-\mathbb E^s\eta_t|$ in
$L^1(\Omega)$. Lower semicontinuity of the $L^\infty$ norm
therefore shows that $\mathcal K_\mu$ is lower semicontinuous.
Consequently, $\mathfrak V_R^{(m)}$ is closed in $\mathbb Y_m$.
It contains the constant process $\varphi_t\equiv x$ whenever
$R\ge|x|$.

\smallskip
For a continuous adapted process $\varphi$, write
\[
S_\varphi:=\sup_{0\le r\le T}|\varphi_r|,
\qquad B^*:=\sup_{0\le r\le T}|B_r|,
\qquad Q_\varphi:=1+(B^*)^\alpha+S_\varphi^\alpha.
\]
The growth bound \eqref{3.1} gives
$|b(r,B_r+\varphi_r)|\le\ell(r)Q_\varphi$.
Splitting the convolution at $s$, applying H\"older's inequality
in time, and using Lemma~\ref{lem5.1}, we obtain
\begin{equation}\label{5.35}
\begin{split}
| (\mathcal V\varphi)_t-(\mathcal V\varphi)_s |
&\le\frac{Q_\varphi}{\Gamma(\mu)}
\left[\int_0^s
\big|(t-r)^{\mu-1}-(s-r)^{\mu-1}\big|\ell(r)dr
+\int_s^t(t-r)^{\mu-1}\ell(r)dr\right]\\
&\le C L_{\alpha,q}Q_\varphi(t-s)^{\mu-\frac1q}.
\end{split}
\end{equation}
Since $\mu>1/q$, the image has continuous paths; adaptedness
follows from \eqref{5.5}. For $\varphi\in\mathbb Y_m$, the
Brownian maximal moment bound gives
$\|Q_\varphi\|_{L^m}\le C(1+\|\varphi\|_{\mathbb Y_m}^\alpha)$.
Taking $L^m$ norms in \eqref{5.35}, and using
$(\mathcal V\varphi)_0=x$, yields
\begin{equation}\label{5.36}
\begin{cases}
\|\mathcal V\varphi\|_{L^m(\Omega;\mathcal C([0,T];\mathbb R^d))}
\le |x|+C L_{\alpha,q}T^{\mu-\frac1q}\|Q_\varphi\|_{L^m},\\[1mm]
\|(\mathcal V\varphi)_t-(\mathcal V\varphi)_s\|_{L^m(\Omega)}
\le C(1+\|\varphi\|_{\mathbb Y_m}^\alpha)
(t-s)^{\mu-\frac1q}.
\end{cases}
\end{equation}

For conditional centering, the history integral over $[0,s]$
is $\mathcal F_s$-measurable. The growth bound and H\"older's
inequality give
\begin{equation}\label{5.37}
\begin{split}
\|(\mathcal V\varphi)_t-\mathbb E^s(\mathcal V\varphi)_t\|_{L^m(\Omega)}
&\le C\|Q_\varphi\|_{L^m}
\int_s^t(t-r)^{\mu-1}\ell(r)dr\\
&\le C\|Q_\varphi\|_{L^m}
(t-s)^{\mu-\frac1q}w_{b,\alpha,q}(s,t)^{\frac1q}.
\end{split}
\end{equation}
Since $\mu-1/q-\vartheta_{\mu,\alpha,q}=(1-\alpha)/2>0$,
\eqref{5.36} and \eqref{5.37} imply
\begin{equation}\label{5.38}
\|\mathcal V\varphi\|_{\mathbb Y_m}
\le C(1+\|\varphi\|_{\mathbb Y_m}^\alpha).
\end{equation}
Here and below, the constants may depend on
$d,\mu,\alpha,q,T,m,x$ and $L_{\alpha,q}$, but not on $\varphi$.

\smallskip
We next estimate $\mathcal K_\mu(\mathcal V\varphi)$.
For every $a\ge0$, H\"older's inequality gives
\begin{equation}\label{5.39}
\int_s^t(t-r)^{\mu-1}\ell(r)(r-s)^a dr
\le C(t-s)^{\mu-\frac1q+a}w_{b,\alpha,q}(s,t)^{\frac1q}.
\end{equation}

As in \eqref{4.13}, write
$F_s^\eta(r)=\mathbb E^s|\eta_r-\mathbb E^s\eta_r|$.
Keep the history integral unchanged and replace
$B_r+\varphi_r$ by $B_s+\mathbb E^s\varphi_r$ on $[s,t]$.
This gives an $\mathcal F_s$-measurable comparison variable.
By \eqref{3.5}, spatial H\"older continuity and conditional Jensen's
inequality,
\begin{equation}\label{5.40}
\begin{split}
F_s^{\mathcal V\varphi}(t)
&\le\frac2{\Gamma(\mu)}\int_s^t(t-r)^{\mu-1}
\mathbb E^s\big|b(r,B_r+\varphi_r)
-b(r,B_s+\mathbb E^s\varphi_r)\big|dr\\
&\le C\int_s^t(t-r)^{\mu-1}\ell(r)
\big[(r-s)^{\frac\alpha2}+(F_s^\varphi(r))^\alpha\big]dr.
\end{split}
\end{equation}
If $\mathcal K_\mu(\varphi)<\infty$, then
\[
(F_s^\varphi(r))^\alpha\le
\mathcal K_\mu(\varphi)^\alpha
(r-s)^{\alpha\upsilon_{\mu,\alpha,q}}
w_{b,\alpha,q}(s,r)^{\frac{\alpha}{q}}.
\]
Applying \eqref{5.39} with $a=\alpha/2$ and
$a=\alpha\upsilon_{\mu,\alpha,q}$, and using
\[
\mu-\frac1q+\frac\alpha2=\upsilon_{\mu,\alpha,q},
\qquad
\mu-\frac1q+\alpha\upsilon_{\mu,\alpha,q}
=\upsilon_{\mu,\alpha,q}+\alpha\vartheta_{\mu,\alpha,q},
\]
we obtain
\begin{equation}\label{5.41}
\mathcal K_\mu(\mathcal V\varphi)
\le C\bigl(1+\mathcal K_\mu(\varphi)^\alpha\bigr).
\end{equation}
The fixed factors $T^{\alpha\vartheta_{\mu,\alpha,q}}$ and
$w_{b,\alpha,q}(0,T)^{\alpha/q}$ are included in $C$.
Since $\alpha<1$, \eqref{5.38} and \eqref{5.41} imply
invariance for every sufficiently large $R$. We choose $R$ large
enough also to dominate the deterministic bound for all reduced
solutions established in {\rm(ii)} below. This bound is independent
of the radius of the invariant class. Thus \eqref{5.29} holds
for this choice of $R$.

\smallskip
We next verify the memory-dependent local estimate.
Fix $R>0$ and $\varphi,\psi\in\mathfrak V_R^{(m)}$, and define
\begin{equation}\label{5.42}
\mathcal A_t^{\varphi,\psi}
:=\int_0^t
\big[b(r,B_r+\varphi_r)-b(r,B_r+\psi_r)\big]dr.
\end{equation}
On the uniform partition $I_i=[t_i,t_{i+1}]$,
$t_i=ih$, $h=T/N$, set
\begin{equation}\label{5.43}
\begin{cases}
E_i:=\|\varphi_{t_i}-\psi_{t_i}\|_{L^m(\Omega)},
\quad H_i:=[\varphi-\psi]_{\mu,\alpha,q;I_i,m},\\[1mm]
J_i:=\mathcal J_{I_i,m}(\varphi-\psi),
\qquad \ \ M_i:=E_i+h^{\vartheta_{\mu,\alpha,q}}H_i.
\end{cases}
\end{equation}
Then
\[
\sup_{r\in I_i}\|\varphi_r-\psi_r\|_{L^m(\Omega)}\le M_i.
\]
We use the shifted construction of Lemma~\ref{lem4.4}, retaining
the details affected by the exponents in \eqref{5.2}. For $t_i\le s<t\le t_{i+1}$ with $\tau_{s,t}=s-(t-s)\ge t_i$, define
\begin{equation}\label{5.44}
A_{s,t}^{\varphi,\psi}
:=
\mathbb E^{\tau_{s,t}}\int_s^t
\big[
b(r,B_r+\mathbb E^{\tau_{s,t}}\varphi_r)
-b(r,B_r+\mathbb E^{\tau_{s,t}}\psi_r)
\big]dr,
\end{equation}
and set $A_{s,t}^{\varphi,\psi}=0$ on the remaining ordered pairs.

\smallskip
Heat-semigroup smoothing applied to
\eqref{5.44} gives
\begin{equation}\label{5.45}
\|A_{s,t}^{\varphi,\psi}\|_{L^m(\Omega)}
\le CM_i(t-s)^{\gamma_{\alpha,q}} w_{b,\alpha,q}(\tau_{s,t},t)^{\frac1q}.
\end{equation}

To estimate the three-point increment, set $u=(s+t)/2$
and ${\bar\tau}_{s,t}=s-(t-s)/2$.
We use the same decomposition as in Lemma~\ref{lem4.4}.
For $r\in[s,u]$, arguing as in
\eqref{4.22}--\eqref{4.24} and using
\eqref{5.6} and \eqref{5.9}, we obtain
\begin{equation}\label{5.46}
\left\{\begin{aligned}
&\bigl\|\mathbb E^{\tau_{s,t}}(\varphi_r-\psi_r)
-\mathbb E^{\bar\tau_{s,t}}(\varphi_r-\psi_r)\bigr\|_{L^m(\Omega)}\le J_i(r-\tau_{s,t})^{\vartheta_{\mu,\alpha,q}}
w_{b,\alpha,q}(\tau_{s,t},r)^{\frac1q},\\[1mm]
&\bigl\|\mathbb E^{\tau_{s,t}}(\varphi_r-\psi_r)\bigr\|_{L^m(\Omega)}\le M_i,\\[1mm]
&\bigl\|\mathbb E^{\tau_{s,t}}
\bigl|\mathbb E^{\bar\tau_{s,t}}\xi_r-\mathbb E^{\tau_{s,t}}\xi_r\bigr|
\bigr\|_{L^\infty(\Omega)}\le R(r-\tau_{s,t})^{\upsilon_{\mu,\alpha,q}}
w_{b,\alpha,q}(\tau_{s,t},r)^{\frac1q},\quad \xi\in\{\varphi,\psi\}.
\end{aligned}\right.
\end{equation}
The first inequality follows by applying the $L^m$ contraction of
$\mathbb E^{\bar\tau_{s,t}}$ to the conditionally centered difference
at time $\tau_{s,t}$. The last inequality follows from the tower
property and conditional Jensen's inequality.
For $r\in[u,t]$, the same estimates hold with
${\bar\tau}_{s,t}$ replaced by $s$.

\smallskip
Since $r-{\bar\tau}_{s,t}$ on $[s,u]$ and $r-s$ on $[u,t]$
are comparable to $t-s$, applying
Lemmas~\ref{lem3.1} and \ref{lem3.2} together with
\eqref{5.46} gives
\[
\begin{split}
\bigl\|
\mathbb E^{\tau_{s,t}}\delta A_{s,u,t}^{\varphi,\psi}
\bigr\|_{L^m(\Omega)}
&\le
C_R\Big[
J_i(t-s)^{\frac{\alpha-1}{2}
+\vartheta_{\mu,\alpha,q}}
+
M_i(t-s)^{\frac{\alpha-2}{2}
+\upsilon_{\mu,\alpha,q}}
\Big]
w_{b,\alpha,q}(\tau_{s,t},t)^{\frac1q}\int_s^t\ell(r)dr.
\end{split}
\]
Here the two terms arise from the gradient and Hessian
estimates, respectively. In the Hessian term, the difference of
conditional means at time $\tau_{s,t}$ is $\mathcal F_{\tau_{s,t}}$-measurable;
thus its $L^m(\Omega)$ norm is multiplied by the conditional
$L^1$ bounds in \eqref{5.46}, without requiring higher moments
of the difference.
Using
$\upsilon_{\mu,\alpha,q}
=\vartheta_{\mu,\alpha,q}+1/2$
and H\"older's inequality in time, we conclude that
\begin{equation}\label{5.47}
\bigl\|
\mathbb E^{\tau_{s,t}}\delta A_{s,u,t}^{\varphi,\psi}
\bigr\|_{L^m(\Omega)}
\le
C_R(M_i+J_i)
(t-s)^{\gamma_{\alpha,q}
+\vartheta_{\mu,\alpha,q}}
w_{b,\alpha,q}(\tau_{s,t},t)^{\frac2q}.
\end{equation}
The identification of the sewn process follows as in
Lemma~\ref{lem4.4}. More explicitly, fix $s<t$ in $I_i$ and put
$r_j=s+j\delta$, $\delta=(t-s)/k$, $j=0,\ldots,k$.
The freezing error, the conditional projection error and the
first omitted interval give
\begin{equation}\label{5.48}
\begin{split}
&\left\|\mathcal A_t^{\varphi,\psi}-\mathcal A_s^{\varphi,\psi}
-\sum_{j=1}^{k-1}A_{r_j,r_{j+1}}^{\varphi,\psi}\right\|_{L^1(\Omega)}\\
&\le C_R\int_s^{s+\delta}\ell(r)dr
+C_R\left(\delta^{\frac\alpha2}
+\delta^{\alpha\upsilon_{\mu,\alpha,q}}
w_{b,\alpha,q}(0,T)^{\frac\alpha q}\right)
\int_s^t\ell(r)dr
\longrightarrow0, \quad {\rm as} \quad k\rightarrow \infty.
\end{split}
\end{equation}
Here the conditional fluctuation bound in
\eqref{5.9} controls the freezing error,
and Brownian increments control the projection error.
In view of \eqref{5.4}, Lemma~\ref{lem3.3} applies with
$(\gamma_1,\kappa_1)=(\gamma_{\alpha,q},1/q)$ and
$(\gamma_2,\kappa_2)=(\gamma_{\alpha,q}+\vartheta_{\mu,\alpha,q},2/q)$.
It follows from \eqref{5.45}, \eqref{5.47} and
\eqref{5.48} that
\begin{equation}\label{5.49}
\begin{split}
\|\mathcal A_t^{\varphi,\psi}-\mathcal A_s^{\varphi,\psi}\|_{L^m(\Omega)}
&\le CM_i(t-s)^{\gamma_{\alpha,q}}w_{b,\alpha,q}(s,t)^{\frac1q}\\
&\quad+C_R(M_i+J_i)(t-s)^{\gamma_{\alpha,q}+\vartheta_{\mu,\alpha,q}}
w_{b,\alpha,q}(s,t)^{\frac2q},
\qquad s<t,\quad s,t\in I_i.
\end{split}
\end{equation}

Dividing \eqref{5.49} by
$(t-s)^{\gamma_{\alpha,q}}w_{b,\alpha,q}(s,t)^{1/q}$,
using $t-s\le h\le T$ and
$w_{b,\alpha,q}(s,t)\le w_{b,\alpha,q}(0,T)$, and recalling
\eqref{5.43}, we obtain
\begin{equation}\label{5.50}
\sup_{t_i\le s<t\le t_{i+1}}
\frac{\|\mathcal A_t^{\varphi,\psi}-\mathcal A_s^{\varphi,\psi}\|_{L^m(\Omega)}}
{(t-s)^{\gamma_{\alpha,q}}w_{b,\alpha,q}(s,t)^{1/q}}
\le C_R\big[E_i+h^{\vartheta_{\mu,\alpha,q}}(H_i+J_i)\big].
\end{equation}
The density of the primitive in \eqref{5.42} belongs to $L^q([0,T])$
pathwise. Moreover, its $L^m(\Omega)$ norm is bounded by
$\ell(r)\|\varphi_r-\psi_r\|_{L^m(\Omega)}^\alpha$.
Since $\mu>1/q$, all integrability hypotheses of Lemma~\ref{lem5.2}
are satisfied, and the fractional convolution of the primitive equals
$\mathcal V\varphi-\mathcal V\psi$.
Apply \eqref{5.14} and \eqref{5.15} to \eqref{5.50}, with
$\zeta=\gamma_{\alpha,q}$ and $\zeta_\mu=\vartheta_{\mu,\alpha,q}$.
Absorbing the deterministic factor $w_{b,\alpha,q}(0,T)^{1/q}$
into $C_R$, we obtain
\begin{equation}\label{5.51}
\begin{cases}
[\mathcal V\varphi-\mathcal V\psi]_{\mu,\alpha,q;I_i,m}
\le C_R\max_{0\le j\le i}
\big[E_j+h^{\vartheta_{\mu,\alpha,q}}(H_j+J_j)\big],\\[1mm]
\mathcal J_{I_i,m}(\mathcal V\varphi-\mathcal V\psi)
\le C_R\big[E_i+h^{\vartheta_{\mu,\alpha,q}}(H_i+J_i)\big].
\end{cases}
\end{equation}

For every $\eta\in\mathbb Y_m$, Lemma~\ref{lem3.4}, with
$q=\infty$, $p=m$ and $\beta=\vartheta_{\mu,\alpha,q}$, gives
\begin{equation}\label{5.52}
\Big\|\sup_{t_i\le t\le t_{i+1}}
|\eta_t-\eta_{t_i}|\Big\|_{L^m(\Omega)}
\le C h^{\vartheta_{\mu,\alpha,q}}
[\eta]_{\mu,\alpha,q;I_i,m}.
\end{equation}
Splitting an increment at the partition points and using concavity
of $r\mapsto r^{\vartheta_{\mu,\alpha,q}}$ also gives
\begin{equation}\label{5.53}
[\eta]_{\mu,\alpha,q;m}
\le N^{1-\vartheta_{\mu,\alpha,q}}
\max_{0\le i<N}[\eta]_{\mu,\alpha,q;I_i,m}.
\end{equation}
The conditional seminorm does not have the same decomposition:
centering at a later partition point removes information that
can still be random at an earlier time. We therefore follow the
local iteration argument of Theorem~\ref{thm2.2} and recover
the global conditional seminorm from \eqref{5.16}.

\smallskip
Set $D^{(k)}:=\mathcal V^k\varphi-\mathcal V^k\psi$ and
\begin{equation}\label{5.54}
H_i^{(k)}:=[D^{(k)}]_{\mu,\alpha,q;I_i,m},
\qquad J_i^{(k)}:=\mathcal J_{I_i,m}(D^{(k)}),
\qquad L_i^{(k)}:=H_i^{(k)}+J_i^{(k)}.
\end{equation}
For $k\ge1$, the common initial value gives $D_0^{(k)}=0$, so
\begin{equation}\label{5.55}
\|D_{t_i}^{(k)}\|_{L^m(\Omega)}
\le h^{\vartheta_{\mu,\alpha,q}}
\sum_{j=0}^{i-1}H_j^{(k)}.
\end{equation}
Combining \eqref{5.51} and \eqref{5.55}, we obtain
\begin{equation}\label{5.56}
L_i^{(k+1)}
\le C_Rh^{\vartheta_{\mu,\alpha,q}}
\sum_{j=0}^i L_j^{(k)},
\qquad k\ge1,\quad 0\le i<N.
\end{equation}
The initial processes need not have the same value at zero.
Applying \eqref{5.51} first with the single interval $[0,T]$
and then restricting its two seminorms to $I_i$ gives
\begin{equation}\label{5.57}
\max_{0\le i<N}L_i^{(1)}
\le C_R\|\varphi-\psi\|_{\mathbb Y_m},
\end{equation}
with a constant independent of $N$.
Induction in \eqref{5.56}, using
$\sum_{j=0}^i\binom{k+j}{j}=\binom{k+i+1}{i}$, yields
\begin{equation}\label{5.58}
L_i^{(n)}
\le\bigl(C_Rh^{\vartheta_{\mu,\alpha,q}}\bigr)^{n-1}
\binom{n-1+i}{i}\max_{0\le j<N}L_j^{(1)},
\qquad n\ge1.
\end{equation}

Since $D_0^{(n)}=0$, \eqref{5.52} applied on $[0,T]$
and \eqref{5.53} imply
\begin{equation}\label{5.59}
\begin{split}
\|D^{(n)}\|_{L^m(\Omega;\mathcal C([0,T];\mathbb R^d))}
+[D^{(n)}]_{\mu,\alpha,q;m}
\le C\bigl(1+T^{\vartheta_{\mu,\alpha,q}}\bigr)
N^{1-\vartheta_{\mu,\alpha,q}}
\max_{0\le i<N}L_i^{(n)}.
\end{split}
\end{equation}
For the global conditional seminorm, let $n\ge2$ and apply
\eqref{5.50} to $\mathcal V^{n-1}\varphi$ and
$\mathcal V^{n-1}\psi$. The resulting local primitive constants,
denoted by $K_i^{(n-1)}$, satisfy
\begin{equation}\label{5.60}
\begin{split}
K_i^{(n-1)}\le C_Rh^{\vartheta_{\mu,\alpha,q}}
\sum_{j=0}^iL_j^{(n-1)}\le\bigl(C_Rh^{\vartheta_{\mu,\alpha,q}}\bigr)^{n-1}
\binom{n-1+i}{i}\max_{0\le j<N}L_j^{(1)}.
\end{split}
\end{equation}
Here the first inequality uses \eqref{5.55}, and
the second follows from \eqref{5.58} and the
same binomial identity. The global conditional estimate
\eqref{5.16}, with $\zeta=\gamma_{\alpha,q}$, gives
\begin{equation}\label{5.61}
\mathcal J_m(D^{(n)})
\le C N^{\frac{1-\alpha}{2}}
\max_{0\le i<N}K_i^{(n-1)},
\end{equation}
because $1-\gamma_{\alpha,q}-1/q=(1-\alpha)/2$.

\smallskip
For each $n\ge2$, take $N=n$ and $h=T/n$.
Then $\binom{n-1+i}{i}\le4^{n-1}$ for $i<n$ and
$(1-\alpha)/2<1-\vartheta_{\mu,\alpha,q}$.
Combining \eqref{5.57}--\eqref{5.61}
therefore yields
\begin{equation}\label{5.62}
\|D^{(n)}\|_{\mathbb Y_m}
\le C_R n
\bigl(4C_RT^{\vartheta_{\mu,\alpha,q}}\bigr)^{n-1}
n^{-n\vartheta_{\mu,\alpha,q}}
\|\varphi-\psi\|_{\mathbb Y_m}.
\end{equation}
Since $n!\le n^n$ and $n\le2^{n-1}$, the fixed constants
and the factor $n$ can be absorbed into $\Lambda^n$.
For $n=1$, the full norm estimate follows from \eqref{5.51}
on $[0,T]$ and \eqref{5.52}. Increasing $\Lambda$ if necessary
proves \eqref{5.30} for every $n\ge1$ and completes the proof of {\rm(i)}.

\medskip
{\rm(ii)} The fixed point argument is now the same as in the proof of
Corollary~\ref{cor2.4}. For $\varphi^{(0)}\in\mathfrak V_R^{(m)}$
and $\varphi^{(n+1)}=\mathcal V\varphi^{(n)}$, invariance and
\eqref{5.30} give summable bounds for the successive differences.
Completeness and closedness give a limit in $\mathfrak V_R^{(m)}$,
and \eqref{5.30} with $n=1$ identifies it as a fixed point.
Applying \eqref{5.30} to two fixed points proves uniqueness.
Summing the tail as in Corollary~\ref{cor2.4}, we obtain
\begin{equation}\label{5.63}
\|\mathcal V^n\varphi^{(0)}-\varphi^*\|_{\mathbb Y_m}
\le\frac{\Lambda^n}{(n!)^{\vartheta_{\mu,\alpha,q}}}
\|\mathcal V\varphi^{(0)}-\varphi^{(0)}\|_{\mathbb Y_m},
\qquad n\ge1,
\end{equation}
after increasing $\Lambda$ once more. In particular,
$\varphi^{(n)}\in\mathfrak V_R^{(m)}$ for all $n\ge0$ and
$\varphi^{(n)}\to\varphi^*\in\mathfrak V_R^{(m)}$ in $\mathbb Y_m$.

\smallskip
Starting from $\varphi_t^{(0)}\equiv x$, every
iterate is adapted to the usual augmentation of the filtration generated by $B$. The same holds for the limit $\varphi^*$,
so $X=B+\varphi^*$ is a strong solution of \eqref{1.4}.
To prove pathwise uniqueness, we show that the reduced
process associated with every continuous adapted solution
belongs to a common deterministic admissible class.

\smallskip
Let $X$ be any continuous adapted solution of \eqref{1.4}
and set $\varphi:=X-B$.
Write $S:=\sup_{0\le t\le T}|\varphi_t|$. By continuity, $S<\infty$
almost surely. Because $\mathcal V\varphi=\varphi$, the pathwise
estimate \eqref{5.35}, with $s=0$, yields
\[
 S\le C(1+(B^*)^\alpha)+CS^\alpha .
\]
Applying \eqref{4.29} and the Brownian maximal moment bound gives
\begin{equation}\label{5.64}
S\le C\bigl(1+(B^*)^\alpha\bigr),
\qquad
\|S\|_{L^p(\Omega)}\le C_p,
\qquad p\in[1,\infty).
\end{equation}
For $m$ as in {\rm(i)}, \eqref{5.64} now gives
$Q_\varphi\in L^m$ with a bound independent of the solution. The
estimates \eqref{5.35} and \eqref{5.37} apply directly to this
continuous adapted process with $Q_\varphi\in L^m$, without
assuming $\varphi\in\mathbb Y_m$. Using $\mathcal V\varphi=\varphi$,
together with
$\mu-1/q-\vartheta_{\mu,\alpha,q}=(1-\alpha)/2>0$, gives
\begin{equation}\label{5.65}
\|\varphi_t-\varphi_s\|_{L^m(\Omega)}
\le C(t-s)^{\mu-\frac1q},
\qquad
\|\varphi\|_{\mathbb Y_m}\le C_1.
\end{equation}

Fix $s\in[0,T)$ and write
\[
F_s(t):=\mathbb E^s|\varphi_t-\mathbb E^s\varphi_t|,
\qquad
M_s(h):=\sup_{s\le t\le s+h}F_s(t),
\qquad 0<h\le T-s.
\]
By \eqref{5.64} and the continuity of $\varphi$, we may
use continuous versions of the conditional processes, as in
Lemma~\ref{lem4.6}. In particular,
$M_s(h)\le 2\mathbb E^sS<\infty$ almost surely.

\smallskip
Applying \eqref{5.40} to
$\mathcal V\varphi=\varphi$, without assuming that
$\mathcal K_\mu(\varphi)$ is finite, gives
\begin{equation}\label{5.66}
F_s(t)
\le
C\int_s^t(t-r)^{\mu-1}\ell(r)
\left[(r-s)^{\frac\alpha2}+F_s(r)^\alpha\right] dr.
\end{equation}
For $t\in[s,s+h]$, applying \eqref{5.39} with
$a=\alpha/2$ to the first term and with $a=0$ to
the second yields, after taking the supremum over $t$,
\begin{equation}\label{5.67}
\begin{split}
M_s(h)
\le
C h^{\upsilon_{\mu,\alpha,q}}w_{b,\alpha,q}(s,s+h)^{\frac1q}+C h^{\mu-\frac1q}w_{b,\alpha,q}(s,s+h)^{\frac1q}M_s(h)^\alpha,
\quad\mathbb{P}{\rm-a.s.}
\end{split}
\end{equation}
By \eqref{4.29},
\begin{equation}\label{5.68}
M_s(h)
\le
C\left(
h^{\upsilon_{\mu,\alpha,q}}w_{b,\alpha,q}(s,s+h)^{\frac1q}
+
h^{\frac{\mu-1/q}{1-\alpha}}w_{b,\alpha,q}(s,s+h)^{\frac{1}{q(1-\alpha)}}
\right).
\end{equation}
The second exponent is larger than the first one, since
\begin{equation}\label{5.69}
\frac{\mu-1/q}{1-\alpha}-\upsilon_{\mu,\alpha,q}
=
\frac{\alpha\vartheta_{\mu,\alpha,q}}{1-\alpha}>0.
\end{equation}
Using $h\le T$, $w_{b,\alpha,q}(s,s+h)\le w_{b,\alpha,q}(0,T)$
and $F_s(s+h)\le M_s(h)$, we conclude that
\begin{equation}\label{5.70}
M_s(h)\le C_2 h^{\upsilon_{\mu,\alpha,q}}w_{b,\alpha,q}(s,s+h)^{\frac1q},
\qquad
\mathcal K_\mu(\varphi)\le C_2.
\end{equation}

\smallskip
The constants $C_1$ and $C_2$ in \eqref{5.65} and \eqref{5.70}
are independent of the choice of solution and of $R$.
By the choice of $R$ in {\rm(i)}, we have $R\ge C_1+C_2$.
Hence every reduced solution belongs to the same class
$\mathfrak V_R^{(m)}$ and, by \eqref{1.4}, is a fixed point
of $\mathcal V$. The uniqueness of the fixed point in this class
implies $X-B=\varphi^*\in\mathfrak V_R^{(m)}$.
Thus solutions with the same Brownian motion and the same initial
value are indistinguishable.

\medskip
{\rm(iii)} Fix $p\in[2,\infty)$ and let $m_p$ be as in
the statement. Then $m_p\ge p$ and
$m_p\vartheta_{\mu,\alpha,q}>1$.
Apply \eqref{5.63} in $\mathbb Y_{m_p}$ with
$\varphi_t^{(0)}\equiv x$. By {\rm(ii)} and \eqref{5.31},
\begin{equation}\label{5.71}
X=B+\varphi^*,
\qquad X^{(n)}=B+\mathcal V^n\varphi^{(0)},
\qquad
\mathcal V\varphi^{(0)}-\varphi^{(0)}=X^{(1)}-X^{(0)}.
\end{equation}
By invariance and the choice of $R_p$, we have
\[
X-B=\varphi^*\in\mathfrak V_{R_p}^{(m_p)},\qquad
X^{(n)}-B=\mathcal V^n\varphi^{(0)}\in\mathfrak V_{R_p}^{(m_p)},
\quad n\ge0.
\]
Substituting \eqref{5.71} into \eqref{5.63} proves \eqref{5.32}.
Since $m_p\ge p$, monotonicity of moments in all three components
of the norm also yields the same error bound in $\mathbb Y_p$.

\smallskip
It remains to verify \eqref{5.33}.
The first difference is
\begin{equation}\label{5.72}
X_t^{(1)}-X_t^{(0)}
=\frac1{\Gamma(\mu)}
\int_0^t(t-r)^{\mu-1}b(r,x+B_r)dr.
\end{equation}
The bound
$|b(r,x+B_r)|\le\ell(r)(1+|x|^\alpha+(B^*)^\alpha)$,
H\"older's inequality and the explicit constant in
Lemma~\ref{lem5.1} yield
\begin{equation}\label{5.73}
\begin{split}
&\bigl\|X^{(1)}-X^{(0)}\bigr\|_
{L^{m_p}(\Omega;\mathcal C([0,T];\mathbb R^d))}
+[X^{(1)}-X^{(0)}]_{\mu,\alpha,q;m_p}\\
&\le
\frac{L_{\alpha,q}}
{\Gamma(\mu)\bigl((\mu-1)q'+1\bigr)^{\frac{1}{q'}}}
\left(T^{\mu-\frac1q}+2T^{\frac{1-\alpha}{2}}\right)
\left(1+|x|^\alpha+\|(B^*)^\alpha\|_{L^{m_p}(\Omega)}\right).
\end{split}
\end{equation}
Here the first time power comes from the path supremum,
and the second from
$\mu-1/q-\vartheta_{\mu,\alpha,q}=(1-\alpha)/2$.

\smallskip
For the conditional component, the history integral disappears.
Comparing the integrand on $[s,t]$ with the
$\mathcal F_s$-measurable function $b(r,x+B_s)$ gives
\begin{equation}\label{5.74}
\begin{split}
&\bigl\|(X_t^{(1)}-X_t^{(0)})
-\mathbb E^s(X_t^{(1)}-X_t^{(0)})\bigr\|_{L^{m_p}(\Omega)}\\
&\le\frac{2}{\Gamma(\mu)}\int_s^t(t-r)^{\mu-1}\ell(r)
\bigl\||B_r-B_s|^\alpha\bigr\|_{L^{m_p}(\Omega)}dr\\
&\le C(d,\mu,\alpha,m_p)
\int_s^t(t-r)^{\mu-1}\ell(r)(r-s)^{\frac\alpha2}dr.
\end{split}
\end{equation}
For finite $q$, apply H\"older's inequality and \eqref{3.3}.
For $q=\infty$, use $\ell\le L_{\alpha,\infty}$.
Since $\upsilon_{\mu,\alpha,q}-\vartheta_{\mu,\alpha,q}=1/2$,
we obtain
\begin{equation}\label{5.75}
\mathcal J_{m_p}(X^{(1)}-X^{(0)})
\le C(d,\mu,\alpha,q,m_p)T^{\frac12}\times
\begin{cases}
1,&q<\infty,\\
L_{\alpha,\infty},&q=\infty.
\end{cases}
\end{equation}
Combining \eqref{5.73} and
\eqref{5.75} with the Brownian maximal moment
bound proves \eqref{5.33}.

\medskip
{\rm(iv)} As in Section~\ref{sec4}, Markov's inequality and
\eqref{5.32} imply, for $p\ge2$ and
$\varepsilon\in(0,\vartheta_{\mu,\alpha,q})$,
\begin{equation}\label{5.76}
\begin{split}
\sum_{n=1}^\infty
\mathbb P\left(\sup_{t\le T}|X_t-X_t^{(n)}|
>(n!)^{-(\vartheta_{\mu,\alpha,q}-\varepsilon)}\right)\le
\bigl\|X^{(1)}-X^{(0)}\bigr\|_{\mathbb Y_{m_p}}^p
\sum_{n=1}^\infty\frac{\Lambda_p^{np}}{(n!)^{p\varepsilon}}
<\infty.
\end{split}
\end{equation}
The Borel--Cantelli lemma proves \eqref{5.34}.
\end{proof}

\begin{remark}\label{rem5.4}
Consider the deterministic fractional Volterra equation
\[
f(t)=x+\frac1{\Gamma(\mu)}
\int_0^t(t-r)^{\mu-1}b(r,f(r))dr,
\qquad t\in[0,T].
\]
Suppose that $b$ is globally Lipschitz continuous in space
with a time-dependent Lipschitz coefficient
$g\in L^q([0,T])$, and that $b(\cdot,0)\in L^q([0,T])$.
The condition $\mu>1/q$ ensures well-posedness of
the equation. On the other hand, if $\mu<1/q$,
then, for any $\beta>0$, the linear drift
\[
b(t,z)=
\frac{\Gamma(1+\beta)}
{\Gamma(1+\beta-\mu)}t^{-\mu}z,
\qquad t>0,
\]
has a spatial Lipschitz coefficient in $L^q([0,T])$,
while both $f(t)\equiv0$ and $f(t)=t^\beta$ solve
the corresponding equation with zero initial value.
Thus $\mu=1/q$ is the critical threshold for
deterministic well-posedness.

\smallskip
For the stochastic equation \eqref{1.4},
the Brownian scaling
$X_t^\varepsilon=\varepsilon^{-1/2}X_{\varepsilon t}$,
with $\varepsilon\in(0,1]$,
leads to the rescaled drift
$b_\varepsilon(t,z)
=
\varepsilon^{\mu-\frac12}
b(\varepsilon t,\varepsilon^{\frac12}z)$.
Consequently,
\[
\big\|[b_\varepsilon(t,\cdot)]_\alpha\big\|_{L^q([0,T])}
=
\varepsilon^{\vartheta_{\mu,\alpha,q}}
\big\|[b(t,\cdot)]_\alpha\big\|_{L^q([0,\varepsilon T])}.
\]
In particular, as $\alpha\uparrow1$,
the stochastic scaling exponent
$\vartheta_{\mu,\alpha,q}$ approaches the deterministic
one $\mu-1/q$.
Thus the condition $\vartheta_{\mu,\alpha,q}>0$
in Theorem~\ref{thm5.3} is consistent with
Brownian scaling and recovers, in the limit
$\alpha\uparrow1$, the sharp deterministic
well-posedness threshold $\mu>1/q$.
\end{remark}

\subsection{Nonuniqueness of strong solutions}\label{sec5.2}
We next consider the regime $\vartheta_{\mu,\alpha,q}<0$,
which lies outside the parameter range of Theorem~\ref{thm5.3}.
The following construction gives two Picard sequences
that converge to different strong solutions with the
same initial value and the same driving Brownian motion.

\begin{proposition}[Nonuniqueness]
\label{prop5.5}
Let $\mu,\alpha\in(0,1)$ and $q\in(1,\infty]$ satisfy $\vartheta_{\mu,\alpha,q}<0$,
where $1/q=0$ when $q=\infty$.
There exists a deterministic drift $b\in L^q\bigl([0,1];\mathcal C_b^\alpha(\mathbb R)\bigr)$
such that \eqref{1.4}, with $T=1$, $d=1$ and initial value
$X_0=0$, admits two strong solutions $X^+$ and $X^-$
driven by the same one-dimensional standard Brownian motion $B$.
Moreover,
\begin{equation}\label{5.77}
\mathbb P\left(
\sup_{0\le t\le1}|X_t^+-X_t^-|>0
\right)=1.
\end{equation}
In particular, pathwise uniqueness fails.
\end{proposition}

\begin{proof}
For $q<\infty$, condition $\vartheta_{\mu,\alpha,q}<0$ allows us to choose
\begin{equation*}
\max\left\{0,\mu-\frac{1-\alpha}{2}\right\}
<\kappa<
\min\left\{\mu,\frac1q\right\}.
\end{equation*}
For $q=\infty$, take $\kappa=0$.
In both cases,
\begin{equation}\label{5.78}
0\le \kappa<\mu,
\qquad
\beta:=\frac{\mu-\kappa}{1-\alpha}\in(0,1/2).
\end{equation}
Define
\begin{equation*}
\rho_\alpha(x)
:=
\operatorname{sgn}(x)\min\{|x|^\alpha,1\},
\qquad \rho_\alpha(0):=0,
\end{equation*}
and set $b(t,x):=t^{-\kappa}\rho_\alpha(x)$ for $t\in(0,1]$,
with $b(0,x)=0$. The function $\rho_\alpha$ is bounded, odd
and nondecreasing, and satisfies
\[
|\rho_\alpha(x)-\rho_\alpha(y)|
\le 2^{1-\alpha}|x-y|^\alpha.
\]
Hence $\rho_\alpha\in\mathcal C_b^\alpha(\mathbb R)$ and
\[
\|b(t,\cdot)\|_{\mathcal C_b^\alpha(\mathbb R)}
=
t^{-\kappa}\|\rho_\alpha\|_{\mathcal C_b^\alpha(\mathbb R)}.
\]
For finite $q$, the choice $\kappa q<1$ implies
\[
\int_0^1
\|b(t,\cdot)\|_{\mathcal C_b^\alpha(\mathbb R)}^qdt
=
\|\rho_\alpha\|_{\mathcal C_b^\alpha(\mathbb R)}^q
\int_0^1t^{-\kappa q}dt
<\infty.
\]
For $q=\infty$, the required bound follows from $\kappa=0$.
Thus $b\in L^q\bigl([0,1];\mathcal C_b^\alpha(\mathbb R)\bigr)$.

\smallskip
We now construct the solutions by monotone Picard iteration.
By the beta-integral identity,
\begin{equation}\label{5.79}
h(t)
:=
\frac1{\Gamma(\mu)}
\int_0^t(t-r)^{\mu-1}r^{-\kappa}dr
=
\frac{\Gamma(1-\kappa)}{\Gamma(1+\mu-\kappa)}
t^{\mu-\kappa}.
\end{equation}
Since $\kappa<\mu$, the function $h$ is continuous and
nondecreasing, with $h(0)=0$.
Set
\[
X_t^{(0),\pm}:=B_t\pm h(t)
\]
and define
\begin{equation}\label{5.80}
X_t^{(n+1),\pm}
=\frac1{\Gamma(\mu)}
\int_0^t
(t-r)^{\mu-1}r^{-\kappa}
\rho_\alpha(X_r^{(n),\pm})dr+B_t,
\qquad n\ge0.
\end{equation}
These integrals are well defined by
\eqref{5.79}, and every iterate
is adapted to the usual augmentation of the filtration
generated by $B$.

\smallskip
The bound $|\rho_\alpha|\le1$ gives
\[
B_t-h(t)
\le X_t^{(n+1),\pm}
\le B_t+h(t).
\]
Since the kernel is nonnegative and $\rho_\alpha$
is nondecreasing, the iteration preserves pointwise
order. Induction therefore yields
\begin{equation}\label{5.81}
X^{(0),-}
\le X^{(n),-}
\le X^{(n+1),-}
\le X^{(n+1),+}
\le X^{(n),+}
\le X^{(0),+},
\qquad n\ge0.
\end{equation}
Consequently, the finite pointwise limits
\begin{equation*}
X_t^\pm:=\lim_{n\to\infty}X_t^{(n),\pm}
\end{equation*}
exist for every $t\in[0,1]$.

\smallskip
For $0\le s<t\le1$, the bound $|\rho_\alpha|\le1$
and the fact that $\mu<1$ give
\begin{equation*}
\begin{split}
&\left|
X_t^{(n+1),\pm}
-X_s^{(n+1),\pm}
\right|\\
&\le
\frac1{\Gamma(\mu)}
\int_0^s
\left[(s-r)^{\mu-1}-(t-r)^{\mu-1}\right]
r^{-\kappa}dr
+
\frac1{\Gamma(\mu)}
\int_s^t(t-r)^{\mu-1}r^{-\kappa}dr+|B_t-B_s|\\
&=
h(s)-h(t)
+
\frac2{\Gamma(\mu)}
\int_s^t(t-r)^{\mu-1}r^{-\kappa}dr+|B_t-B_s|\\
&\le
\frac2{\Gamma(\mu)}
\int_s^t(t-r)^{\mu-1}(r-s)^{-\kappa}dr+|B_t-B_s|=
\frac{2\Gamma(1-\kappa)}{\Gamma(1+\mu-\kappa)}
(t-s)^{\mu-\kappa}+|B_t-B_s|.
\end{split}
\end{equation*}
Thus the iterates have a common modulus of continuity
on every continuous Brownian path. Passing to their pointwise
limits shows that $X^\pm$ are continuous.
Combining \eqref{5.81} and
Dini's theorem, we obtain
\begin{equation}\label{5.82}
X^{(n),\pm}\longrightarrow X^\pm, \quad {\rm as} \quad n\rightarrow \infty,
\quad{\rm uniformly \ on} \ [0,1],
\quad \mathbb{P}{\rm-a.s.}
\end{equation}

For each $t>0$, the function
$(t-r)^{\mu-1}r^{-\kappa}$ is integrable on $(0,t)$.
Since $\rho_\alpha$ is continuous and bounded,
dominated convergence in
\eqref{5.80}, and in view of \eqref{5.82}, yield
\begin{equation}\label{5.83}
X_t^\pm
=\frac1{\Gamma(\mu)}
\int_0^t
(t-r)^{\mu-1}r^{-\kappa}\rho_\alpha(X_r^\pm)dr+B_t.
\end{equation}
The limits remain adapted to the
filtration $\{\mathcal F_t\}_{0\le t\le T}$. Hence $X^+$ and $X^-$ are
strong solutions of \eqref{1.4}, with $T=1$, $d=1$ and
initial value $X_0=0$.
Moreover, by \eqref{5.79} and \eqref{5.83}, it leads to
\[
|X_t^\pm|\le h(t)+|B_t|,
\]
and hence their path suprema have moments of every
finite order. It remains to show that the two solutions are distinct.
Recall $\beta$ from \eqref{5.78} and set
\begin{equation*}
c:=
\left(
\frac{\Gamma(1-\kappa+\alpha\beta)}
     {2\Gamma(1+\beta)}
\right)^{\frac1{1-\alpha}}.
\end{equation*}
Since $\mu-\kappa+\alpha\beta=\beta$, whenever
$ct^\beta\le1$, the beta-integral identity gives
\begin{equation}\label{5.84}
\begin{split}
\frac1{\Gamma(\mu)}
\int_0^t
(t-r)^{\mu-1}r^{-\kappa}\rho_\alpha(cr^\beta)dr=
\frac{c^\alpha}{\Gamma(\mu)}
\int_0^t
(t-r)^{\mu-1}r^{-\kappa+\alpha\beta}dr=
2ct^\beta.
\end{split}
\end{equation}
By oddness of $\rho_\alpha$, replacing $cr^\beta$
by $-cr^\beta$ changes the sign of this expression.

\smallskip
Since $\beta<1/2$, Khinchin's law of the iterated
logarithm for Brownian motion
(see \cite[Theorem 13.18]{Kall}) implies that
\[
\lim_{t\downarrow0}\frac{|B_t|}{t^\beta}=0,
\quad \mathbb{P}{\rm-a.s.}
\]
Define
\[
\Omega_0
:=
\left\{
\omega\in\Omega: \
\lim_{t\downarrow0}
\frac{|B_t(\omega)|}{t^\beta}=0
\right\}.
\]
Then $\mathbb P(\Omega_0)=1$.
For every $\omega\in\Omega_0$, there exists
$\tau(\omega)\in(0,1]$ such that
\begin{equation}\label{5.85}
|B_t(\omega)|\le\frac c2t^\beta,
\qquad
ct^\beta\le1,
\qquad 0<t\le\tau(\omega).
\end{equation}

Fix $\omega\in\Omega_0$ and write $\tau=\tau(\omega)$,
suppressing $\omega$ in the notation below.
By \eqref{5.84} and $|\rho_\alpha|\le1$,
we also have $2ct^\beta\le h(t)$ for $0\le t\le\tau$.
Consequently,
\[
X_t^{(0),+}\ge ct^\beta,
\qquad
X_t^{(0),-}\le-ct^\beta,
\qquad 0\le t\le\tau.
\]

These bounds propagate through the iteration.
Indeed, if they hold at step $n$, monotonicity of
$\rho_\alpha$, \eqref{5.84}
and \eqref{5.85} imply
\[
\begin{split}
X_t^{(n+1),+}\ge B_t+2ct^\beta
\ge ct^\beta,\quad
X_t^{(n+1),-}\le B_t-2ct^\beta
\le-ct^\beta,
\qquad 0\le t\le\tau.
\end{split}
\]
Induction and passage to the limits therefore give
\begin{equation*}
X_t^-\le-ct^\beta<ct^\beta\le X_t^+,
\qquad 0<t\le\tau.
\end{equation*}
Since $\tau>0$ almost surely, this proves
\eqref{5.77}.
\end{proof}

The construction also shows that the reduced Picard
iterations starting from the deterministic initial
approximations $h$ and $-h$ have different limits.
Both initial approximations vanish at $t=0$.

\begin{example}[A time-dependent drift]
\label{exa5.6}
Take $\mu=3/5$, $\alpha=1/2$, $q=2$ and $\kappa=2/5$,
and define
\[
b(t,x):=
t^{-\frac25}\operatorname{sgn}(x)
\min\{\sqrt{|x|},1\},
\qquad t\in(0,1],
\]
with $b(0,x)=0$. Then, $b\in L^2\bigl([0,1];\mathcal C_b^{1/2}(\mathbb R)\bigr)$.
Moreover, $\mu+\alpha=11/10>1$ and $\vartheta_{\mu,\alpha,q}
=-3/20<0$. The choice of $\kappa$ satisfies
\[
\mu-\frac{1-\alpha}{2}
=\frac7{20}<\kappa=\frac25
<\min\left\{\mu,\frac1q\right\}=\frac12.
\]
Proposition~\ref{prop5.5} therefore applies to
\begin{equation*}
\begin{split}
X_t
&=\frac1{\Gamma(\frac35)}
\int_0^t(t-r)^{-\frac25}r^{-\frac25}
\operatorname{sgn}(X_r)
\min\{\sqrt{|X_r|},1\}dr+B_t,
\qquad t\in[0,1],
\end{split}
\end{equation*}
with $X_0=0$.
The two solutions are obtained from
\eqref{5.82} with initial approximations
\[
X_t^{(0),\pm}
=
B_t\pm
\frac{\Gamma(\frac35)}{\Gamma(\frac65)}
t^{\frac15}.
\]
The sequence $X^{(n),+}$ decreases and $X^{(n),-}$
increases, both converging uniformly on
$[0,1]$ almost surely.
In this case, $\beta=2/5$ and
$c=\Gamma(\frac45)^2/[4\Gamma(\frac75)^2]$.
Almost surely, there exists $\tau>0$ such that
\[
X_t^-\le-ct^{\frac25}<ct^{\frac25}\le X_t^+,
\qquad 0<t\le\tau.
\]
Thus pathwise uniqueness can fail even under
the additional condition $\mu+\alpha>1$,
provided that $\vartheta_{\mu,\alpha,q}<0$.
\end{example}

\begin{remark}\label{rem5.7}
Theorem~\ref{thm5.3} establishes strong well-posedness
and Picard convergence under the conditions
$\vartheta_{\mu,\alpha,q}>0$ and $\mu+\alpha>1$.
On the other hand, Proposition~\ref{prop5.5} shows that
pathwise uniqueness can fail when
$\vartheta_{\mu,\alpha,q}<0$, even if $\mu+\alpha>1$,
as illustrated in Example~\ref{exa5.6}.
Thus, within the range $\mu+\alpha>1$, the strict threshold
$\vartheta_{\mu,\alpha,q}>0$ is sharp for a well-posedness
result covering all drifts in the stated class, apart from the
critical case $\vartheta_{\mu,\alpha,q}=0$, which is not resolved here.
\end{remark}

\subsection{Deterministic comparison and numerical illustrations}
\label{sec5.3}
\paragraph{Deterministic comparison.}
Before illustrating the stochastic equation, we examine its
deterministic counterpart with the same drift
$b(x)=\sqrt{x_+}$:
\begin{equation}\label{5.86}
x_t
=
\frac{1}{\Gamma(\mu)}
\int_0^t
(t-s)^{\mu-1}\sqrt{(x_s)_+}ds,
\qquad t\in[0,T],\quad \mu\in(0,1].
\end{equation}
Every solution satisfies the same initial condition $x_0=0$.
Nevertheless, the equation has multiple solutions, and its
Picard limit can depend on the initial approximation.
For every $a\in[0,T]$, define
\[
x^{[a]}_t=c_\mu(t-a)_+^{2\mu}, \quad  c_\mu=[\Gamma(\mu+1)/\Gamma(2\mu+1)]^2.
\]
Then $x^{[a]}$ solves
\eqref{5.86}, with $a$ representing
the waiting time before the solution leaves zero.
Figure~\ref{fig:det-volterra} illustrates this nonuniqueness.
When $\mu=1$, this family reduces to
$x^{[a]}_t=(t-a)_+^2/4$, recovering the ODE example
in the introduction.

\begin{figure}[htbp]
\centering
\begin{tikzpicture}[
    x=4.3cm,
    y=7.2cm,
    >=stealth,
    every node/.style={font=\scriptsize}
]
  \draw[->]
    (0,0) -- (1.12,0)
    node[right] {$t$};
  \draw[->]
    (0,0) -- (0,0.49)
    node[above] {$x_t$};


  \draw[very thick,blue]
    plot[domain=0:1,samples=150,variable=\u]
    ({(\u)^5},{0.4244370939*(\u)^8});

  \draw[thick,teal!75!black]
    plot[domain=0:1,samples=150,variable=\u]
    ({0.25+0.75*(\u)^5},{0.2678621520*(\u)^8});

  \draw[thick,orange!90!black]
    plot[domain=0:1,samples=150,variable=\u]
    ({0.55+0.45*(\u)^5},{0.1182914497*(\u)^8});

  \node[blue,right]
    at (1.02,0.424437) {$a=0$};
  \node[teal!75!black,right]
    at (1.02,0.2678621520) {$a=0.25$};
  \node[orange!90!black,right]
    at (1.02,0.1182914497) {$a=0.55$};

  \node[below=3pt]
    at (0.50,0) {$x\equiv0$};
  \node[below left]
    at (0,0) {$0$};
  \draw (1,0) -- (1,-0.008)
    node[below] {$1$};
\end{tikzpicture}

\caption{Different solutions of the deterministic fractional
Volterra equation \eqref{5.86}
with the same initial value $x_0=0$.}
\label{fig:det-volterra}

\caption*{\footnotesize\textbf{Note.}
For $\mu=0.8$ and $T=1$, the nonzero curves are
$x^{[a]}_t=c_\mu(t-a)_+^{2\mu}$,
with $c_\mu\approx0.424437$ and $a=0,\,0.25,\,0.55$.
The parameter $a$ is the waiting time before the solution
leaves zero. The zero solution coincides with the
horizontal axis.}
\end{figure}

\smallskip
Define the deterministic Picard map by
\[
(\mathcal V_\mu f)(t)
=
\frac{1}{\Gamma(\mu)}
\int_0^t
(t-s)^{\mu-1}\sqrt{(f(s))_+}ds.
\]
Consider $f^{(n+1)}=\mathcal V_\mu f^{(n)}$ with either
$f^{(0)}\equiv0$ or $f^{(0)}(t)=t^2$.

\smallskip
For the zero initial approximation,
$f^{(n)}\equiv0$ for every $n\ge0$.
For the second, the beta-integral identity shows inductively
that $f^{(n)}(t)=C_n t^{r_n}$, where
\[
C_0=1,\quad r_0=2,\quad
r_{n+1}=\mu+\frac{r_n}{2},
\quad
C_{n+1}
=\sqrt{C_n}
\frac{\Gamma(1+r_n/2)}
     {\Gamma(1+\mu+r_n/2)}.
\]

The exponent recursion gives
\[
r_n=2\mu+2(1-\mu)2^{-n}\longrightarrow 2\mu, \quad {\rm as} \quad n\rightarrow \infty.
\]
To identify the limiting coefficient, write
$u_n=\log C_n$ and
\[
g(r)=\log\Gamma(1+r/2)-\log\Gamma(1+\mu+r/2).
\]
Then $u_{n+1}=u_n/2+g(r_n)$. Set
\[
u_*=2g(2\mu)=\log c_\mu \quad {\rm and}
\quad \varepsilon_n=g(r_n)-g(2\mu)\longrightarrow 0, \quad {\rm as} \quad n\rightarrow \infty.
\]
Iteration of the recursion gives
\[
u_n-u_*
=
2^{-n}(u_0-u_*)
+
\sum_{j=0}^{n-1}
2^{-(n-1-j)}\varepsilon_j
\longrightarrow0, \quad {\rm as} \quad n\rightarrow \infty.
\]
For the sum, the contribution of any fixed finite set of
indices tends to zero, while the remaining contribution
is bounded by twice the supremum of the corresponding
$|\varepsilon_j|$.
Hence $C_n\to c_\mu$.

\smallskip
Since $r_n\in[2\mu,2]$, joint continuity of
$(t,r)\mapsto t^r$ on
$[0,T]\times[2\mu,2]$, with $0^r=0$, implies uniform
convergence of $t^{r_n}$ to $t^{2\mu}$.
Consequently,
\[
f^{(n)}\longrightarrow c_\mu t^{2\mu}
\quad{\rm uniformly \ on}\ [0,T].
\]
Thus, the same equation with the same initial
condition admits two distinct Picard limits,
arising from two different initial approximations; see Figure~\ref{fig:det-volterra-picard}.

\begin{figure}[htbp]
\centering
\begin{tikzpicture}[
    x=4.2cm,
    y=2.93cm,
    >=stealth,
    every node/.style={font=\scriptsize}
]
  \begin{scope}
    \draw[->]
      (0,0) -- (1.16,0)
      node[right] {$t$};
    \draw[->]
      (0,0) -- (0,1.20)
      node[above] {$f^{(n)}(t)$};

    \draw[very thick,red!75!black]
      (0,0) -- (1,0);

    \node[red!75!black,above=3pt]
      at (0.50,0) {$f^{(n)}\equiv0$};

    \node[align=center]
      at (0.50,1.10) {$f^{(0)}\equiv0$};

    \node[below left]
      at (0,0) {$0$};
    \draw (1,0) -- (1,-0.0175)
      node[below] {$1$};
  \end{scope}

  \begin{scope}[shift={(6.5cm,0)}]
    \draw[->]
      (0,0) -- (1.16,0)
      node[right] {$t$};
    \draw[->]
      (0,0) -- (0,1.20)
      node[above] {$f^{(n)}(t)$};

    \pgfmathsetmacro{\Cone}{1/1.6764907878}
    \pgfmathsetmacro{\Ctwo}{
      sqrt(\Cone)*0.9617658319/1.5446858459
    }

    \draw[
        gray!70!black,
        densely dotted,
        thick,
        domain=0:1,
        samples=100
    ]
      plot (\x,{(\x)^2});


    \draw[thick,orange!85!black]
      plot[domain=0:1,samples=150,variable=\u]
      ({(\u)^5},{\Cone*(\u)^9});

    \draw[thick,teal!75!black]
      plot[domain=0:1,samples=180,variable=\u]
      ({(\u)^10},{\Ctwo*(\u)^17});

    \draw[very thick,blue]
      plot[domain=0:1,samples=150,variable=\u]
      ({(\u)^5},{0.4244370939*(\u)^8});

    \node[gray!70!black,right]
      at (1.02,1) {$n=0$};
    \node[orange!85!black,right]
      at (1.02,\Cone) {$n=1$};
    \node[teal!75!black,right]
      at (1.02,\Ctwo) {$n=2$};

    \draw[thin,blue]
      (1,0.4244370939) -- (1.06,0.34);
    \node[blue,right,align=left]
      at (1.06,0.34)
      {$n\to\infty:$\\$c_\mu t^{2\mu}$};

    \node[align=center]
      at (0.50,1.10) {$f^{(0)}(t)=t^2$};

    \node[below left]
      at (0,0) {$0$};
    \draw (1,0) -- (1,-0.0175)
      node[below] {$1$};
  \end{scope}
\end{tikzpicture}

\caption{Picard iteration for the deterministic fractional
Volterra equation \eqref{5.86} from two initial approximations.}
\label{fig:det-volterra-picard}

\caption*{\footnotesize\textbf{Note.}
Here $\mu=0.8$ and $T=1$.
Left: starting from $f^{(0)}\equiv0$, every iterate is zero.
Right: starting from $f^{(0)}(t)=t^2$, the curves show
$n=0,1,2$ and the uniform limit $c_\mu t^{2\mu}$.
Both Picard limits satisfy the same initial condition
$x_0=0$.
The curves are evaluated from the analytic formulas above,
without discretizing the Picard integral.}
\end{figure}

\smallskip
We now present two numerical experiments to illustrate
the convergence of the Picard iteration for the
fractional stochastic Volterra equation.
The first considers a time-independent drift, while the second concerns a
time-singular drift in the finite-$q$ regime.

\paragraph{A time-independent drift.}
We consider the autonomous drift $b(x)=\sqrt{x_+}$
used in the SDE experiment.
Let $T=1$, $x=0$, and $\mu=0.8$.
Here $\alpha=1/2$ and $q=\infty$, so the
fractional-factorial exponent is
\[
\vartheta_{\mu,\alpha,q}
=\mu-\frac{1-\alpha}{2}-\frac1q=0.55.
\]

\smallskip
We use the initial approximations
$\varphi^{(0),1}_t=0$ and
$\varphi^{(0),2}_t=t^2$.
For each Brownian sample, the two sequences are driven
by the same path at every iteration.
The continuous reduced Picard iterates satisfy
\[
\varphi^{(n+1),i}_t
=
\frac1{\Gamma(\mu)}
\int_0^t
(t-s)^{\mu-1}
b\bigl(B_s+\varphi^{(n),i}_s\bigr)ds,
\qquad i\in\{1,2\}.
\]

On the uniform grid $t_j=jh$, $h=1/N$, we use the
product-integration approximation
\[
\varphi^{(n+1),i}_{h,j}
=
\frac{h^\mu}{\Gamma(\mu+1)}
\sum_{k=0}^{j-1}
\bigl[(j-k)^\mu-(j-k-1)^\mu\bigr]
b\bigl(B_{t_k}+\varphi^{(n),i}_{h,k}\bigr),
\qquad i\in\{1,2\},
\]
with $\varphi^{(0),1}_{h,j}=0$ and
$\varphi^{(0),2}_{h,j}=t_j^2$.
The fractional kernel is integrated exactly over each
grid cell, while the drift is evaluated at the left
endpoint using the preceding Picard iterate.

\smallskip
For both Volterra experiments, we use the grid, sample size,
iteration indices and bootstrap procedure of Section~\ref{sec4.2}.
We evaluate $D_{n,h}^{(r)}$ and $\widehat e_{n,h}^{(p)}$ by
\eqref{4.38} and \eqref{4.39} with the Volterra iterates.
In particular, $D_{0,h}^{(r)}=1$ for every path.

\begin{figure}[htbp]
\centering
\includegraphics[width=0.48\textwidth]{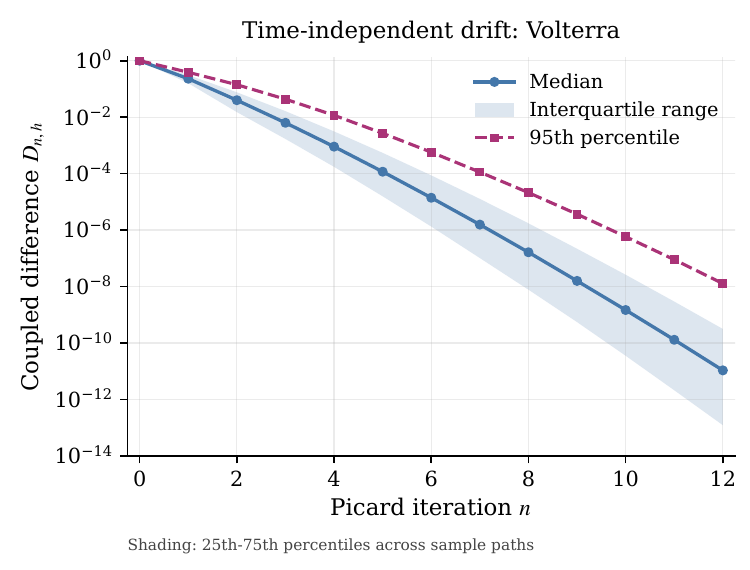}\hfill
\includegraphics[width=0.48\textwidth]{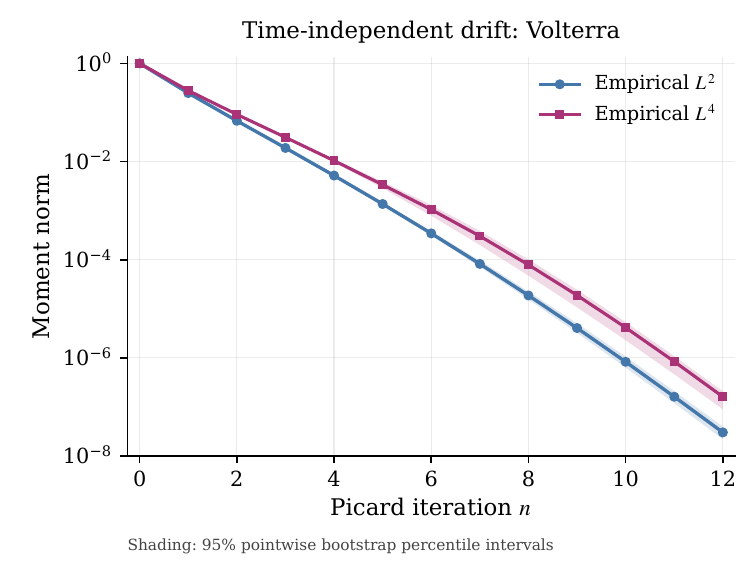}
\caption{Coupled Picard differences for the fractional
stochastic Volterra equation with $\mu=0.8$,
$b(x)=\sqrt{x_+}$, and initial approximations $0$ and $t^2$.
Left: median, interquartile range, and $95$th percentile
of $D_{n,h}$.
Right: empirical $L^2$ and $L^4$ norms with pointwise
$95\%$ bootstrap percentile intervals.}
\label{fig:volterra-numerical}
\caption*{\footnotesize\textbf{Note.}
As in Figure~\ref{fig:sde-numerical}, $N=32768$, $M=8192$,
and the intervals use $1000$ bootstrap resamples of whole paths.}
\end{figure}

\smallskip
Figure~\ref{fig:volterra-numerical} shows rapid decay
of the displayed sample quantiles and empirical
moment norms as the Picard index increases.
As in the SDE experiment, these computations illustrate
Picard convergence without identifying its fractional-factorial exponent.

\paragraph{A time-singular drift.}
We next consider the same time-singular drift as in
the finite-$q$ SDE experiment,
\[
b(t,x):=t^{-1/5}\sqrt{x_+}, \quad t\in(0,1], \quad  b(0,x):=0.
\]
Its membership in $L^q([0,1];\mathcal C^{1/2}(\mathbb{R}))$ for all $q\in [1,5)$
and failure to belong to $L^\infty([0,1];\mathcal C^{1/2}(\mathbb{R}))$ were
verified in Section~\ref{sec4.2}.
For $\mu=0.8$ and $\alpha=1/2$, the admissible choices
for this drift are $q\in(20/11,5)$. We take $q=4$, for which
condition \eqref{5.1} is satisfied since
\[
\mu-\frac{1-\alpha}{2}-\frac1q
=0.8-0.25-0.25=0.30>0,
\qquad \mu+\alpha=1.30>1.
\]
For this choice of $q$, the fractional-factorial
exponent in the Volterra estimate is
\[
\vartheta_{\mu,\alpha,q}
=
\mu-\frac{1-\alpha}{2}-\frac1q
=
0.30,
\]
compared with
$\vartheta_{\mu,\alpha,\infty}=0.55$
in the preceding autonomous experiment.
Thus the temporal integrability index enters the
exponent in the theoretical Volterra estimate.

\smallskip
We retain the initial approximations $0$ and $t^2$ and drive
both sequences with the same Brownian path at each iteration.
Let $\eta_{h,k}$ be the cell averages of $t^{-1/5}$
defined in \eqref{4.40}.
Combining these averages with the
product-integration weights gives
\[
\varphi^{(n+1),i}_{h,j}
=
\frac{h^\mu}{\Gamma(\mu+1)}
\sum_{k=0}^{j-1}
\bigl[(j-k)^\mu-(j-k-1)^\mu\bigr]
\eta_{h,k}
\sqrt{\bigl(B_{t_k}+\varphi^{(n),i}_{h,k}\bigr)_+},
\qquad i\in\{1,2\},
\]
with $\varphi^{(0),1}_{h,j}=0$ and
$\varphi^{(0),2}_{h,j}=t_j^2$.
Here the time coefficient is replaced by its cell
average and the spatial factor is evaluated at the
left endpoint using the preceding Picard iterate.
The fractional kernel is integrated exactly over
each grid cell after this replacement; the product of
the kernel and $t^{-1/5}$ is not integrated exactly.

\smallskip
We evaluate the same pathwise differences and moment norms,
\eqref{4.38} and \eqref{4.39}, using this recursion.

\begin{figure}[htbp]
\centering
\includegraphics[width=0.48\textwidth]{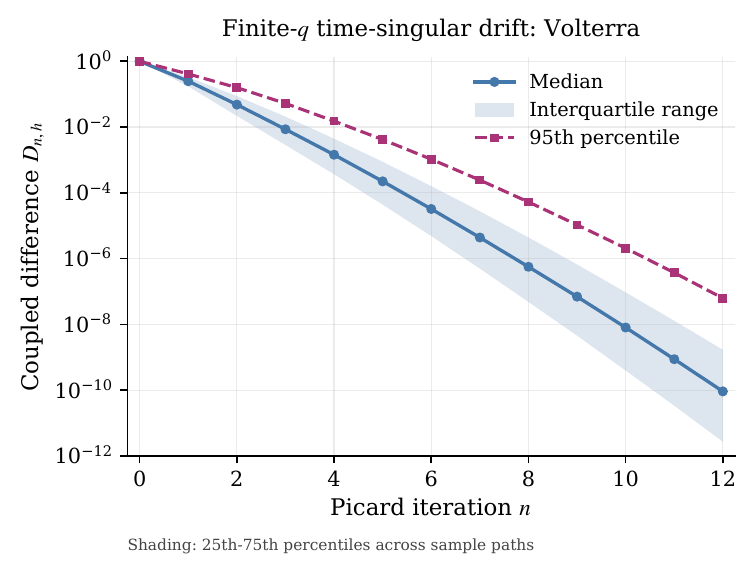}\hfill
\includegraphics[width=0.48\textwidth]{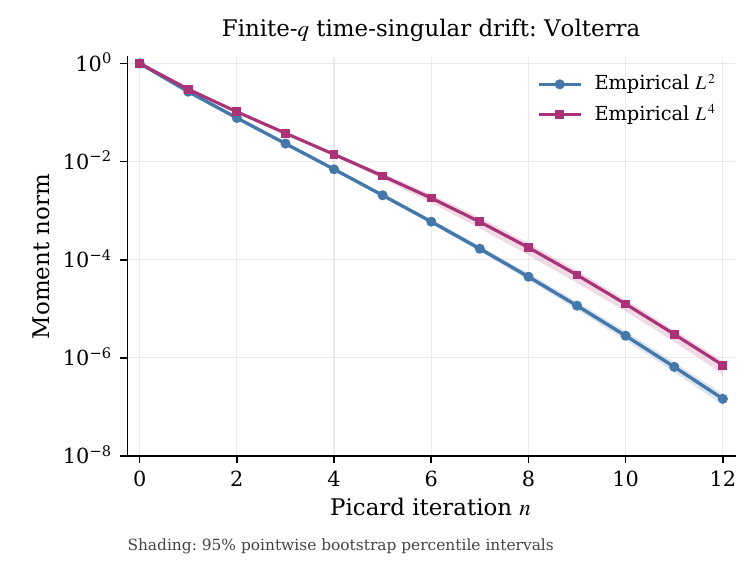}
\caption{Coupled Picard differences for the fractional
stochastic Volterra equation with $\mu=0.8$,
$b(t,x)=t^{-1/5}\sqrt{x_+}$, and initial approximations
$0$ and $t^2$.
Left: median, interquartile range, and $95$th percentile
of $D_{n,h}$.
Right: empirical $L^2$ and $L^4$ norms with pointwise
$95\%$ bootstrap percentile intervals.}
\label{fig:volterra-time-singular}
\caption*{\footnotesize\textbf{Note.}
As in Figure~\ref{fig:sde-numerical}, $N=32768$, $M=8192$,
and the intervals use $1000$ bootstrap resamples of whole paths.}
\end{figure}

Figure~\ref{fig:volterra-time-singular} illustrates the coupled
differences when the fractional memory kernel and the singular
time coefficient are both present. As in Section~\ref{sec4.2},
the plots do not estimate the exponent in the continuous-time bound.

\section{Conclusions}\label{sec6}\setcounter{equation}{0}
In recent years, strong well-posedness of SDEs
with non-Lipschitz drifts has been extensively studied.
Consider the SDE
\begin{equation}\label{6.1}
X_t=x+\int_0^t b(s,X_s)ds+B_t,
\qquad t\in[0,T],
\end{equation}
where $B$ is a $d$-dimensional Brownian motion and
$x\in\mathbb R^d$. The results of Galeati and
Gerencs\'er~\cite{GG}, obtained through stochastic sewing
for SDEs driven by fractional Brownian motion, imply
strong well-posedness of \eqref{6.1} for
$b\in L^q([0,T];\mathcal C_b^\alpha(\mathbb R^d;\mathbb R^d))$
in the subcritical regime
$\alpha\in(0,1)$ and $q\in(2/(1+\alpha),\infty]$.
Wei, Hu and Yuan~\cite{WHY} used the It\^o--Tanaka trick
to obtain strong well-posedness for growing drifts
in the same subcritical range.
For drifts bounded in space, convergence of the direct
Picard iteration starting from $x+B$ was established in
\cite[Theorem~1.5]{WHLY}.
In the present paper, we give a constructive proof of
strong well-posedness for possibly unbounded drifts in
$L^q([0,T];\mathcal C^\alpha(\mathbb R^d;\mathbb R^d))$,
with $\alpha\in(0,1)$ and $q\in(2/(1+\alpha),\infty]$.
The construction uses direct Picard iteration and provides
quantitative error estimates from every admissible
initial approximation.

\smallskip
The key ingredient is an abstract Picard principle for
fractional-factorial convergence. Let $\mathcal T$ act
on a nonempty closed invariant subset $\mathfrak A$ of
a Banach space $\mathbb B_m$ of continuous stochastic
processes. Under suitable local linear estimates on
time partitions, we prove that
\begin{equation}\label{6.2}
\|\mathcal T^n\varphi-\mathcal T^n\psi\|_{\mathbb B_m}
\le
\frac{\Lambda^n}{(n!)^\theta}
\|\varphi-\psi\|_{\mathbb B_m},
\qquad
\varphi,\psi\in\mathfrak A,\quad n\ge1,
\end{equation}
where $\theta>0$ is determined by the local estimates
and $\Lambda>0$ is independent of $n$.
The summability of these bounds yields a unique fixed
point and quantitative convergence from every initial
approximation in $\mathfrak A$, with error estimates
in terms of the first Picard increment.
For \eqref{6.1}, Brownian averaging and stochastic
sewing provide the required local estimates with
$\theta=(1+\alpha)/2$.
Thus the classical factorial bounds for Lipschitz
drifts have a fractional-factorial counterpart under
spatial H\"older regularity. The exponent is independent
of $q$ within the admissible range and approaches the
classical value one as $\alpha\uparrow1$.

\smallskip
The memory-dependent Picard argument, combined with the
conditional Volterra estimates, applies to the fractional
stochastic Volterra equation
\begin{equation}\label{6.3}
X_t=x+
\frac{1}{\Gamma(\mu)}
\int_0^t(t-s)^{\mu-1}b(s,X_s)ds+B_t,
\qquad t\in[0,T],\quad \mu\in(0,1).
\end{equation}
For $b\in L^q([0,T];\mathcal C^\alpha(\mathbb R^d;\mathbb R^d))$,
where $\alpha\in(0,1)$, $q\in(1,\infty]$ and
$\mu-(1-\alpha)/2-1/q>0$ and $\mu+\alpha>1$,
we construct the unique strong
solution by Picard iteration and obtain quantitative
error estimates with the factor
$\Lambda^n/(n!)^{\vartheta_{\mu,\alpha,q}}$, where
$\vartheta_{\mu,\alpha,q}=\mu-(1-\alpha)/2-1/q$
and $1/q=0$ when $q=\infty$.
In both applications, the Picard limit is independent
of the initial approximation within the corresponding
invariant class, and the iterates converge uniformly
in time almost surely.
We also construct, in dimension one, drifts bounded
in space for which \eqref{6.3} admits two distinct
strong solutions with the same initial value and
Brownian motion when $\vartheta_{\mu,\alpha,q}<0$.
Within the range $\mu+\alpha>1$, the strict threshold
$\vartheta_{\mu,\alpha,q}>0$ is therefore sharp for a
well-posedness theorem for the stated drift class, apart from
the critical case $\vartheta_{\mu,\alpha,q}=0$.

\bigskip\noindent
\textbf{Acknowledgements}

\medskip\noindent
Guangying Lv was partially supported by the National Natural Science Foundation of China grant 12171247. Junhao Hu was partially supported by the National Natural Science Foundation of China grant 62373383 and the Fundamental Research Funds for the Central Universities of South-Central Minzu University grants KTZ20051 and CZT20020.

\bigskip\noindent
\textbf{Conflicts of Interest}

\medskip\noindent
The authors declare that they have no competing interests.

\bigskip\noindent
\textbf{Data Availability Statement}

\medskip\noindent
Data will be made available upon request.

\phantomsection

\end{document}